\pdfoutput=1
\documentclass[12pt]{article}
\usepackage{amsmath,amssymb,amsthm}
\usepackage[margin=1in]{geometry}
\usepackage{enumitem}
\usepackage{tikz-cd}
\usepackage[pdfusetitle]{hyperref}
\hypersetup{hidelinks}

\theoremstyle{plain}
\newtheorem{theorem}{Theorem}[section]
\newtheorem{proposition}[theorem]{Proposition}
\newtheorem{lemma}[theorem]{Lemma}
\newtheorem{corollary}[theorem]{Corollary}
\newtheorem*{theoremA}{Theorem A}
\newtheorem*{theoremB}{Theorem B}
\theoremstyle{definition}
\newtheorem{definition}[theorem]{Definition}
\newtheorem{example}[theorem]{Example}
\newtheorem{construction}[theorem]{Construction}
\theoremstyle{remark}
\newtheorem{remark}[theorem]{Remark}

\DeclareMathOperator{\Spec}{Spec}
\DeclareMathOperator{\pd}{pd}
\DeclareMathOperator{\coker}{coker}
\DeclareMathOperator{\im}{im}
\DeclareMathOperator{\height}{ht}
\newcommand{\reduced}[1]{{#1}^{\natural}} 
\newcommand{\reduction}{(-)^{\natural}}    

\makeatletter
\newenvironment{diagrampair}
  {\par\setlength{\topsep}{\abovedisplayskip}\setlength{\partopsep}{\z@}%
   \@beginparpenalty\predisplaypenalty \@endparpenalty\postdisplaypenalty
   \begin{center}}
  {\end{center}}
\makeatother

\title{Spline-shaped diagrams and the spline site}
\author{Kyle Stoltz}
\date{}

\begin{document}
\maketitle

\begin{abstract}
We introduce the \emph{spline site} and the \emph{Yoneda spline, vertex, and
edge sheaves} to study the homological structure---specifically depth,
projective dimension, projectivity, and freeness---of generalized splines and
extending generalized splines. In this categorical formulation, splines are
limits of \emph{spline-shaped diagrams}, and the Yoneda spline sheaf accounts
for their vertex-labeling semantics. On this site, the three Yoneda sheaves
form a short exact sequence whose cohomology sequence recovers the left exact
sequence $0\to S\to V\to E$ of classical spline theory and identifies the
cokernel of $V\to E$ as $H^1$, while derived functor cohomology vanishes above
degree one. Because neither the
site nor the local homological arguments depend on spline shape or an affine
base, we develop the framework for finite $J$-shaped diagrams of coherent
$\mathcal O_X$-modules over a locally ringed space $X$ with Noetherian stalks.
In this setting, the first cohomology of the spline sheaf controls the local
projective dimension and local freeness of the limit. For copies of a scheme
glued along effective Cartier divisors, this identifies where the gluing
morphism fails to be flat. Specializing to modules gives projectivity and
freeness criteria for extending generalized splines and multivariate
generalized splines, explicit cycle-ideal tests for diagrams locally
determined by cactus forests, and a new proof of freeness over $k[x,y]$ for
arbitrary finite graphs with principal edge ideals.
\end{abstract}

\tableofcontents

\section{Introduction}\label{sec:intro}

Around the time of the fall of the Berlin Wall, Billera~\cite{billera1988homology} and then Billera and Rose~\cite{billera1991dimension,billera1992modules} introduced homological algebra into the study of splines. Billera studied spaces of splines of bounded degree, and Billera and Rose studied the module of splines of all degrees over the polynomial ring. The classical move was to realize the splines as the kernel in an exact sequence, as follows.

For a triangulated polygonal disk, we want polynomial functions on the triangles that agree along each shared interior edge $\tau$. If $\ell_\tau$ is a nonzero affine form vanishing on $\tau$, then two polynomials agree along $\tau$ precisely when their difference is divisible by $\ell_\tau$, that is, when they are congruent modulo $\ell_\tau$. Let $V$ consist of the families of polynomials, one on each triangle, and $E$ of the families of residue classes modulo $\ell_\tau$, one at each interior edge $\tau$. Fixing an order on the two triangles at each $\tau$, we define $V \rightarrow E$ by taking the difference of the two adjacent polynomials and reducing modulo $\ell_\tau$ at each edge. The resulting residue class vanishes at every $\tau$ if and only if adjacent polynomials are congruent modulo $\ell_\tau$, so the splines form the kernel. Writing $S$ for the module of splines, this gives the left exact sequence
\[
  0 \rightarrow S \rightarrow V \rightarrow E.
\]
Smoothness of order $r$ is imposed in the same way, working modulo $\ell_\tau^{r+1}$.

And the rest is history. Since then, spline theory has diversified, and so have the associated homological techniques.
Schenck and Stillman refined Billera's complex, related its homology to local cohomology, and studied the Hilbert series of spline modules~\cite{schenck1997local,schenck1997family}, and Rose expressed the spline module of a hereditary polyhedral complex as the direct sum of the polynomial ring and a syzygy module on the dual graph~\cite{rose1995invariants}. More recently, generalized splines have carried these ideas to arbitrary graphs. Gilbert, Tymoczko, and Viel defined them over any commutative ring $R$, in a framework that contains both the splines above and the description of equivariant cohomology by Goresky, Kottwitz, and MacPherson~\cite{gilbert2016generalized,goresky1998equivariant}: each edge $e$ of a graph carries an ideal $I_e$ of $R$, and a generalized spline assigns $s_v\in R$ to each vertex $v$ so that $s_u-s_v\in I_e$ at every edge $e=uv$. Here we also allow loops, parallel edges, and zero edge ideals. DiPasquale constructed a cochain complex on the cliques of the graph whose cohomology controls the projective dimension of generalized splines~\cite{dipasquale2017generalized}, and Sar{\i}o{\u{g}}lan and Alt{\i}nok studied their freeness over polynomial rings through the syzygies of the edge labels~\cite{altinok2024multivariate}. Building on a proposal of Gilbert, Tymoczko, and Viel~\cite[\S1 and Question~7.7]{gilbert2016generalized}, Dilaver and Alt{\i}nok developed the theory of extending generalized splines, which place modules at the vertices and edges, with specified incidence homomorphisms from each vertex module to the modules on its edges~\cite{dilaver2025extending,dilaver2026modules,dilaver2026basis}. In every case above, the module of splines is the limit of a diagram of one shape, which we call a \emph{spline-shaped diagram} (Proposition~\ref{prop:egs-dictionary}). A spline-shaped diagram is the categorical semantics of a piecewise interpolation: a vertex object for each piece, an edge object for each constraint, and two incidence morphisms into each edge object from the vertex objects it relates.

The present paper continues this line of work by developing a categorical and sheaf-theoretic framework for spline-shaped diagrams, with extending generalized splines and multivariate generalized splines as our primary targets. Two observations guide the construction. First, the edge-labeled view of splines is a category-level phenomenon: ``splines as vertex labels'' is fundamentally about the joint monicity of cone projections and the functor of points (Corollary~\ref{cor:element-labelings}), so it makes sense in categories where objects do not even have underlying elements. Second, the conventional left exact sequence $0 \rightarrow S \rightarrow V \rightarrow E$ is also a category-level phenomenon, arising on a Grothendieck site attached to a diagram, which we call the \emph{spline site} (Definition~\ref{def:site}; Theorem~A). Neither the construction of the site nor the stalkwise homological arguments require the diagram to be spline-shaped or the coefficients to be affine modules. We therefore establish the framework in its natural generality---for finite $J$-shaped diagrams $D\colon J\to C$ and coherent $\mathcal O_X$-modules over locally ringed spaces with Noetherian stalks (Theorem~B)---before bringing it to bear on spline-shaped diagrams, extending generalized splines, and multivariate generalized splines.

\subsection*{A projective gluing example}

To see the theory at work---and why sheaf coefficients are already natural for
spline-shaped diagrams---consider a projective gluing example. Over a field
$k$, glue three copies of $X=\mathbb P^3_k$ pairwise along planes: the first
and second along $H_{12}$, the second and third along $H_{23}$, and the third
and first along $H_{31}$. The glued scheme, the colimit of the three copies
along the planes in affine $X$-schemes
(Corollary~\ref{cor:spline-structure-flatness}\ref{cor:spline-structure-flatness:gluing}),
maps finitely onto $X$ (a morphism
that is flat precisely when the pushforward of its structure sheaf is locally
free), and locally on $X$ the scheme-theoretic description of generalized
splines~\cite{stoltz2025scheme} identifies that pushforward with the limit
$\mathbb S_D(D)$ of the algebraic spline-shaped diagram $D$ of coherent sheaves
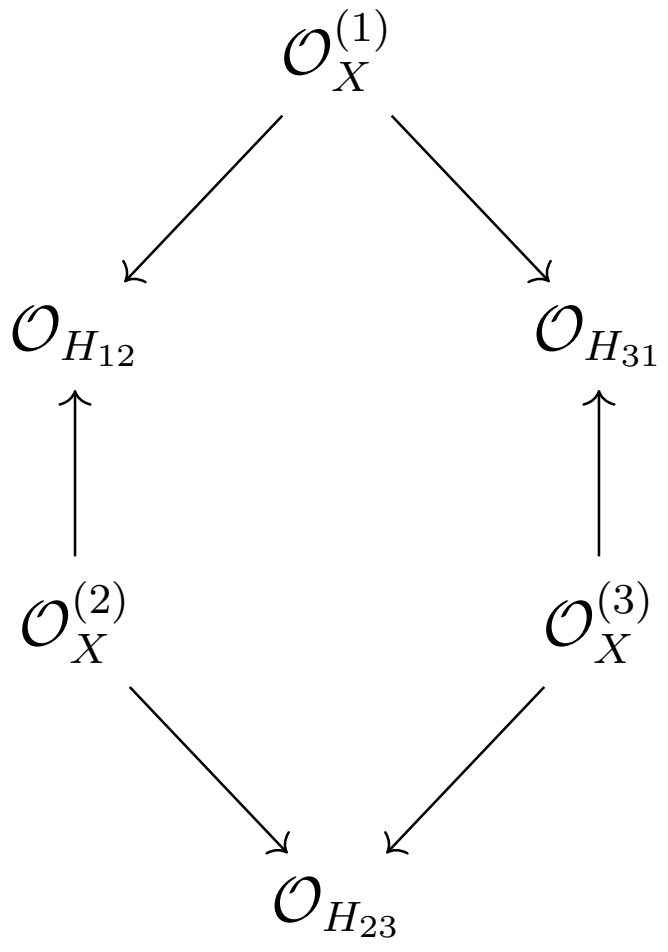
\[
\begin{tikzcd}[column sep=small,row sep=large]
 & \mathcal O_X^{(1)} \arrow[dl] \arrow[dr] & \\
 \mathcal O_{H_{12}} && \mathcal O_{H_{31}}\\
 \mathcal O_X^{(2)} \arrow[u] \arrow[dr] && \mathcal O_X^{(3)} \arrow[u] \arrow[dl]\\
 & \mathcal O_{H_{23}} &
\end{tikzcd}
\]
in which every arrow is restriction to a plane. Since the pieces are
projective rather than affine, the natural language is that of coherent
sheaves on $X$. If the three planes meet in a line, $\mathbb S_D(D)$ is locally free
everywhere. If they meet in a single point, $\mathbb S_D(D)$ is locally free off that
point and its stalk there has projective dimension one.

The results of this paper prove both claims from two facts. First,
because the triangle is a single cycle, the first cohomology $H^1(D)$ of
its spline site is the cycle quotient, the structure sheaf of the
scheme-theoretic intersection $Z=H_{12}\cap H_{23}\cap H_{31}$
(Proposition~\ref{prop:cycle-cohomology}). Second, the vertex sheaves
are locally free and each $\mathcal O_{H_{ij}}$, the structure sheaf of a
Cartier divisor, has stalkwise projective dimension at most one, so
Theorem~B below gives
\[
 \pd_{\mathcal O_{X,x}}\mathbb S_D(D)_x=\max\{0,\pd_{\mathcal O_{X,x}}H^1(D)_x-2\}
\]
at every point $x$, where $\mathbb S_D(D)_x\ne0$ because $\mathbb S_D(D)$ contains the constant
triples. The structure sheaf of a linear subspace has projective
dimension equal to its codimension at each of its points, so at a point
$x\in Z$, with $A=\mathcal O_{X,x}$, the two facts read
\[
\begin{array}{lll}
 & \pd_A H^1(D)_x & \pd_A \mathbb S_D(D)_x\\[3pt]
 Z\text{ a line:}\quad & \operatorname{codim}Z=2,\qquad & \max\{0,2-2\}=0,\\[2pt]
 Z\text{ a point:}\quad & \operatorname{codim}Z=3,\qquad & \max\{0,3-2\}=1.
\end{array}
\]
Off $Z$ the cycle quotient vanishes and $\mathbb S_D(D)$ is locally free, since with the
convention $\pd_A0=-\infty$ the same formula gives
$\pd_A\mathbb S_D(D)_x=\max\{0,-\infty\}=0$. No resolution of $\mathbb S_D(D)$
is ever computed: the answer is read off from how the planes meet.
Thus the gluing morphism is flat when the planes meet in a line, and when
they meet in a point it fails to be flat over precisely that point.
Corollary~\ref{cor:spline-structure-flatness} gives the corresponding
flatness criterion for gluings prescribed by any finite graph.

\subsection*{Main constructions and results}

We now outline the constructions behind these results. The spline site is
built directly from a $J$-shaped diagram $D\colon J\to C$: we complete each
nonidentity arrow $\alpha\colon i\to k$ to an edge
$D(i)\xrightarrow{D(\alpha)}D(k)\xleftarrow{\mathrm{id}}D(k)$, subdividing
the resulting loop when $i=k$, to obtain a completed diagram $X_D$
projecting onto $D$. As in the \'etale site and Milne's sites of morphisms over
a base~\cite[Chapter~II, \S1]{milne1980etale}, the opens are not subdiagrams of
$D$ but objects equipped with a map to $D$. They are given by restricting this
projection to the subdiagrams of $X_D$ that retain both incidence morphisms
and both endpoints of every edge they contain
(Definition~\ref{def:site}).

When $C$ is locally small, the Yoneda spline sheaf assigns to each open and
each test object $Y$ the cones from $Y$ over that open; its global sections
are naturally isomorphic to the functor of cones over
$D$~\cite[Definition~3.1.5]{riehlcontext}, which the limit
represents when it exists (Section~\ref{sec:vertex-labelings}). For a
spline-shaped diagram of $R$-modules, taking $Y=R$ recovers its generalized
or extending generalized splines, recorded by their vertex labels
(Corollary~\ref{cor:element-labelings}). Ignoring the arrows of each open
gives two companion cone functors, the Yoneda vertex and edge sheaves, whose
sections are arbitrary labelings of the vertices and of the completed edges
of that open, respectively. Composing vertex labels with the two incidence
morphisms of each completed edge defines two incidence maps from the vertex
sheaf to the edge sheaf, and the cones over an open are precisely the vertex
labelings on which those two maps agree (Definition~\ref{def:sheaves} and
Proposition~\ref{prop:incidence-maps}). When $C$
is abelian and $D$ is finite, all three sheaves take values in $C$, and the
Yoneda spline sheaf is the kernel of the difference of the incidence maps
(Proposition~\ref{prop:representability}\ref{cor:spline-equalizer}).

Theorem~A makes the second observation precise: on the spline site, a
sequence of the form $0\to S\to V\to E$ is the beginning of the
cohomology sequence of a short exact sequence of sheaves.

\begin{theoremA}
Let $D$ be a finite $J$-shaped diagram in an abelian category. On the
spline site there is a short exact sequence of sheaves
\[
 0\longrightarrow\mathbb S_D\longrightarrow\mathbb V_D
 \longrightarrow\mathbb E_D\longrightarrow0.
\]
Writing $\mathbb S_D(D)$, $\mathbb V_D(D)$, and $\mathbb E_D(D)$ for their
global sections (using $D$ to denote its completed open $X_D$) and $H^i(D)$ for
the cohomology of $\mathbb S_D$, the associated cohomology sequence reduces to
the exact sequence
\[
 0\longrightarrow\mathbb S_D(D)\longrightarrow\mathbb V_D(D)
 \longrightarrow\mathbb E_D(D)\longrightarrow H^1(D)
 \longrightarrow0,
\]
with $H^i(D)=0$ for $i>1$.
\end{theoremA}

Theorems~\ref{thm:sheaf-sequence} and~\ref{thm:cohomology} prove Theorem~A.
Because the completion $X_D$ adds redundant labels, canceling those
redundant coordinates defines a reduction quasi-isomorphism $\reduction$ onto
a smaller reduced complex:
\[
\begin{tikzcd}[column sep=large]
 0 \arrow[r] & \mathbb S_D(D) \arrow[r] \arrow[d,"\reduction"',"\wr"]
   & \mathbb V_D(D) \arrow[r] \arrow[d,"\reduction"'] & \mathbb E_D(D) \arrow[d,"\reduction"]\\
 0 \arrow[r] & \reduced{\mathbb S_D(D)} \arrow[r] & \reduced{\mathbb V_D(D)} \arrow[r] & \reduced{\mathbb E_D(D)}
\end{tikzcd}
\]
It restricts to an isomorphism $\mathbb S_D(D)\xrightarrow{\sim}\reduced{\mathbb S_D(D)}$
on kernels and induces an isomorphism on cokernels
(Theorem~\ref{prop:reduced-complex}). For classical, generalized, and
extending generalized splines---and for any spline-shaped diagram---the
reduced terms $\reduced{\mathbb S_D(D)}=S$, $\reduced{\mathbb V_D(D)}=V$, and
$\reduced{\mathbb E_D(D)}=E$ recover the conventional sequence
$0\to S\to V\to E$ from the opening of the paper, with cokernel $H^1(D)$.

For coherent sheaf coefficients, taking stalks commutes with these finite
complexes and their cohomology, so $H^1(D)$ is a coherent sheaf whose
stalk at $x$ is the first cohomology of the diagram of stalks $D_x$
(Proposition~\ref{prop:localization}). Call an object of $J$ an \emph{edge object} if it receives at least one
nonidentity arrow and emits none, and a \emph{vertex object} otherwise, and
apply the same terms to the corresponding values of a diagram
$D\colon J\to C$ (or, according to the category $C$, its edge and vertex
modules, $\mathcal O_X$-modules, rings, and so on); in a spline-shaped
diagram these correspond to the edges and vertices of the graph. The local
projective dimension of the limit can then be read from $H^1(D)$ one point
at a time.

\begin{theoremB}
Let $X$ be a locally ringed space with Noetherian stalks, and let $D$
be a finite $J$-shaped diagram of coherent $\mathcal O_X$-modules with limit
$\mathbb S_D(D)$. Suppose
the vertex objects of $D$ are locally free and the edge objects of $D$ have
stalks of projective dimension at most one.
At each $x\in X$ with $\mathbb S_D(D)_x\ne0$,
\[
 \pd_{\mathcal O_{X,x}}\mathbb S_D(D)_x=\max\{0,\ \pd_{\mathcal O_{X,x}}H^1(D)_x-2\}.
\]
Globally, $\mathbb S_D(D)$ is locally free if and only if
$\pd_{\mathcal O_{X,x}}H^1(D)_x\le2$ for every $x\in X$.
\end{theoremB}

Theorem~B applies on locally Noetherian schemes and on complex analytic
spaces, including at singular points, where projective dimensions can be
infinite. Its proof is local: over a Noetherian local ring, the formula is a
standard shift of projective dimension along the two short exact sequences
obtained by factoring the reduced complex through its image
(Theorem~\ref{thm:free-vertex-pd}), and taking stalks
transfers it to coherent sheaves (Proposition~\ref{prop:localization} and
Theorem~\ref{thm:extending-generalized-splines}). The work therefore shifts
to computing $H^1(D)$, where the spline site provides two general tools: its
basic opens form a single finite Leray cover, read off from the diagram
itself, so $H^1(D)$ is the \v{C}ech cohomology of that cover with no
refinement needed (Theorem~\ref{thm:cech}), and the site supports
Mayer--Vietoris arguments assembling the cohomology of the whole from its
parts (Lemma~\ref{lem:cut-vertex} and Theorem~\ref{thm:block-decomposition}).

Sections~\ref{sec:spline-shaped-quotients}
and~\ref{sec:extending-generalized-splines} use these tools to compute
$H^1(D)$ explicitly for spline-shaped diagrams with common quotient
coefficients and to deliver our main applications to extending generalized
splines and multivariate generalized splines. For extending generalized splines
with projective vertex modules and edge modules of projective dimension at most
one, Theorem~B gives a local cohomological criterion for projectivity and, over
$R=k[x_1,\ldots,x_n]$, for freeness
(Corollaries~\ref{cor:egs-projective} and~\ref{cor:multivariate}); over
$k[x,y]$ this immediately gives a new proof of freeness for every finite
graph with principal edge ideals (Corollary~\ref{cor:two-variables}), first
proved in~\cite[Corollary~4.2]{stoltz2025local}. In more variables,
localizing deletes trivial edge constraints and splits the diagram into local
determining subgraphs (Lemma~\ref{prop:determining-summands}); when these are
cactus forests, freeness reduces to testing
$\pd_{R_{\mathfrak m}}(R/I_C)_{\mathfrak m}\le2$ on the surviving cycle
ideals $I_C$ (Corollary~\ref{cor:multivariate-cactus}). The diamond in
Example~\ref{ex:local-diamond} illustrates what localization adds: its two
triangles share an edge that fails the removal test of Sar{\i}o{\u{g}}lan and
Alt{\i}nok~\cite{altinok2024multivariate}, yet after localization at any
maximal ideal at most one triangle survives, and the cycle criterion proves
freeness. Example~\ref{ex:embedded-prime} isolates the obstruction posed by
embedded primes.

\subsection*{Related work}

This work sits among several related lines of research. For generalized
splines, the closest work we know is
DiPasquale's~\cite{dipasquale2017generalized}. His complex begins with the same
vertex-to-edge map and adds a direct summand for each triangle and each larger
clique, placed in the corresponding cohomological degree.
Building on a spectral-sequence argument of
Schenck~\cite[Lemma~4.11]{schenck1997spectral}, he uses the higher cohomology
of this complex to bound the projective dimension of the spline module under
Cohen--Macaulay and codimension hypotheses on the
cliques~\cite[Theorem~3.1 of the arXiv version]{dipasquale2017generalized}. On
a simple triangle-free graph the two complexes agree. When triangles are
present, our reduced complex still uses only the vertex-to-edge map, and under
the hypotheses of Theorem~B its first cohomology determines the local
projective dimension; Remark~\ref{rem:dipasquale} compares the two
constructions explicitly on the projective gluing example above, where the
intersection quotient of the three planes plays different roles in the two
complexes.

Beyond generalized splines, Yuzvinsky~\cite{yuzvinsky1987cohen} studied when
the ring of global sections of a sheaf on a finite poset is Cohen--Macaulay,
and Brun, Bruns, and R\"omer~\cite[Theorem~1.1]{brun2007cohomology} gave a
formula for the local cohomology of such rings under hypotheses that include
vanishing of the higher sheaf cohomology. Theorem~B instead asks when the
limit $\mathbb S_D(D)$ is locally free, without requiring $H^1(D)$ to vanish:
in the opening example, three planes meeting in a line give a locally free
limit even though $H^1(D)$ is nonzero along that line.

A cellular sheaf on a regular cell complex, as developed in Shepard's
thesis~\cite{shepard1985cellular} (see~\cite[Definition~4.1.6]{curry2014sheaves}
for a modern treatment), is a diagram on its face poset. Its global sections are the limit of that diagram, so the associated
Yoneda spline sheaf recovers them. On a graph without loops the agreement
goes further: both theories compute cohomology from the same vertex-to-edge
map. Beyond loopless graphs, the spline site accommodates loops and nonidentity
endomorphisms directly, while in higher dimensions (once
composites appear) the two cohomology theories can differ
(Remark~\ref{rem:cellular}). That Yoneda sheaves accommodate cellular sheaves
in this way should not be mistaken for an outright advantage: both frameworks
are built from limits, and Yoneda sheaves are as general as they are simply
because \textit{cones are everywhere}.

\subsection*{Origins of the framework}

A remark on how we arrived here is in order. The scheme-theoretic viewpoint
actually came first, before the author encountered generalized splines: around
2015--2016, while considering perfect numbers, the author noticed a geometric
reading of their divisor-sum congruences across finite fields. Write
$Q_d(X)=1+X+\cdots+X^d$, so that the
divisor sum $\sigma(p^d)$ equals $Q_d(p)$. If $N$ is perfect, then
$\prod_{p^d\parallel N}Q_d(p)=2N$, so the prime divisors of each $Q_d(p)$
are tied to those of $N$, and they differ from $p$ since
$Q_d(p)\equiv1\pmod p$. Viewed scheme-theoretically across finite fields, each
divisibility $q\mid Q_d(p)$ says that $Q_d(p)=0$ in $\mathbb F_q$, so the zero
locus of $Q_d$ contains the point $X=p$ in $\Spec\mathbb F_q[X]$.

Only later, on learning about generalized splines, did the author recognize
that passing from these finite-field congruences to a single base ring
$\mathbb Z[X]$ represents them as a generalized spline, building the bridge
from the scheme side to the spline side. In $\Spec\mathbb Z[X]$, the condition
$q\mid Q_d(p)$ says that the zero locus of $Q_d$ contains the point with ideal
$(q,X-p)$, whose residue map sends $f(X)$ to $f(p)\bmod q$.
Let $F_p(X)=pQ_d(X)$ be the label at the vertex for $p^d\parallel N$.
Whenever $q^e\parallel N$ and $q\mid Q_d(p)$, join the vertices for
$p$ and $q$ by an edge labeled $(q,X-p)$. Both $F_p$ and $F_q$ vanish
at the corresponding point, so the vertex labels form a generalized
spline over $\mathbb Z[X]$. For an even perfect number
$N=2^{r-1}m$ with $m=2^r-1$ prime, the identities
$Q_{r-1}(2)=m$ and $Q_1(m)=2^r$ give exactly two vertices joined by
two edges, labeled $(m,X-2)$ and $(2,X-m)$:
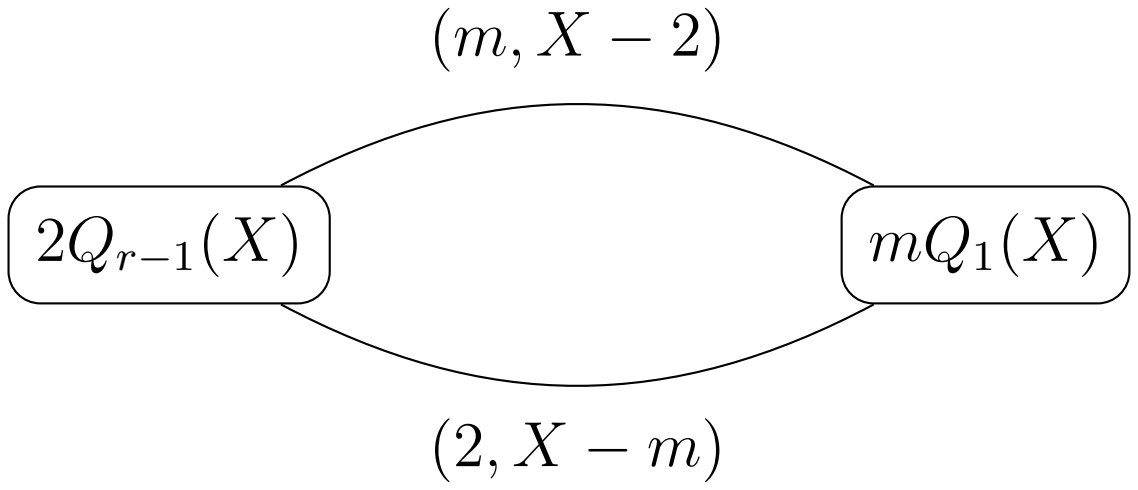
\[
\begin{tikzpicture}[
  vtx/.style={rectangle,rounded corners=6pt,draw=black,fill=white,inner sep=5pt}
]
  \node[vtx] (p2) at (-2.7,0) {$2Q_{r-1}(X)$};
  \node[vtx] (pm) at (2.7,0)  {$mQ_1(X)$};
  \draw (p2) to[bend left=28]  node[above=2pt] {$(m,X-2)$} (pm);
  \draw (p2) to[bend right=28] node[below=2pt] {$(2,X-m)$} (pm);
\end{tikzpicture}
\]

This recognition led to the gluing description of the spectrum of a
generalized spline ring~\cite{stoltz2025scheme}. The gluing already
looked like a site: the copies of the vertex schemes resemble a closed
covering of the glued scheme. A naive site of closed coverings, however,
had major deficiencies
(Section~\ref{sec:spline-diagrams}, Remark~\ref{rem:transitive-gluing}),
and that paper was written without sites.
Ultimately, the spline site and its applications were developed for
multivariate generalized splines, with the aim of isolating
the hypotheses each proof needs: the work began in as much generality as
possible and added a hypothesis only when a proof called for one. Several
core proofs turned out not to use hypotheses the author had assumed they
would need. The construction of the site and the proof of Theorem~A
never used that the diagram was spline-shaped: the spline opens are
constructed one arrow at a time, rather than one edge object at a time,
so the construction does not depend on the shape of the diagram.
Likewise, the projective-dimension argument used only
that the vertex module was free and the edge module had projective
dimension at most one. Both conditions are local, so the argument runs
one stalk at a time, which is what carries it from modules to the
coherent sheaves of Theorem~B.

\section{\texorpdfstring{$J$}{J}-shaped diagrams and the spline site}\label{sec:spline-diagrams}
Throughout, $J$ is a small category and $C$ is a category. A \textbf{$J$-shaped diagram} in $C$ is a functor $D\colon J\to C$. In any small category $J$ (in the algebraic orientation below), we call an object an \textbf{edge object} if it receives at least one nonidentity arrow and emits none, and a \textbf{vertex object} otherwise---that is, if it is isolated or has at least one outgoing nonidentity arrow. We write $\operatorname{Vert}(J)$ and $\operatorname{Edge}(J)$ for the sets of vertex and edge objects of $J$ (rather than the usual graph-theoretic $V$ and $E$, to avoid collision with the vertex and edge sheaves $\mathbb V_D,\mathbb E_D$ and their section objects). For a diagram $D\colon J\to C$, we also refer to the values $D(v)$ ($v\in\operatorname{Vert}(J)$) and $D(e)$ ($e\in\operatorname{Edge}(J)$) as the \textbf{vertex objects} and \textbf{edge objects} of $D$ (or, according to the ambient category $C$, its vertex and edge modules, $\mathcal O_X$-modules, rings, and so on). For a general $J$, an edge object may receive one or more than two arrows and arrows may also enter vertex objects; the terminology reflects the roles the two classes play in the reduced complex of Section~\ref{sec:homological-structure}, where edge objects act purely as compatibility constraints. The site of this paper exists for every $J$-shaped diagram, but we begin with diagrams of one particular shape, which remain our guiding example.

\subsection{Spline-shaped diagrams and labeled graphs}

\begin{definition}
\label{def:spline-diagram}
An \textbf{algebraic spline diagram} is a small indexing category $J$ in which every nonidentity arrow runs from a vertex object in $\operatorname{Vert}(J)$ to an edge object in $\operatorname{Edge}(J)$, and each edge object is the target of exactly two distinct incidence morphisms whose vertex sources are not necessarily distinct. An edge object along with its associated incidence morphisms and vertex objects is called an \textbf{edge diagram}, and the incidences are referred to as the \textbf{first} and \textbf{second incidence morphisms} of the edge diagram. We write this as:

\[
  \partial_1 e \xrightarrow{f_{e,1}} e \xleftarrow{f_{e,2}} \partial_2 e
\]

Here $\partial_i e$ denotes the source vertex of the $i$th incidence morphism, for $i=1,2$. For a \textbf{loop} $e$ in the labeled graph (\hyperref[par:labeled-graph]{defined below}), both incidences have the same source vertex $v=\partial_1e=\partial_2e$. In $J$ they are two distinct parallel arrows from $v$ to the edge object $e$, as shown below.

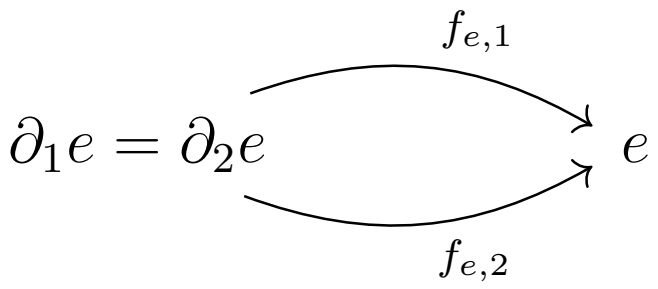
\[
\begin{tikzcd}[column sep=huge]
  \partial_1 e=\partial_2 e
    \arrow[r,bend left=25,"f_{e,1}"]
    \arrow[r,bend right=25,"f_{e,2}"']
  & e
\end{tikzcd}
\]

Each edge object is associated with precisely one edge diagram. No other morphisms are present aside from the identities required to make $J$ into a category. A functor $D\colon J \rightarrow C$ is said to be an \textbf{algebraic spline-shaped diagram} in the category $C$. Thus, an algebraic spline-shaped diagram is a special kind of $J$-shaped diagram, hence the terminology. A \textbf{geometric spline diagram} is the opposite category $J^{\mathrm{op}}$ of an algebraic spline diagram $J$, and a \textbf{geometric spline-shaped diagram} in $C$ is a functor $D\colon J^{\mathrm{op}} \rightarrow C$. The algebraic or geometric prefix denotes the orientation of the spline diagram. Orientation may be omitted if clear from context.
\end{definition}

To see the choice of definition, consider the edge-labeled graph on three vertices:

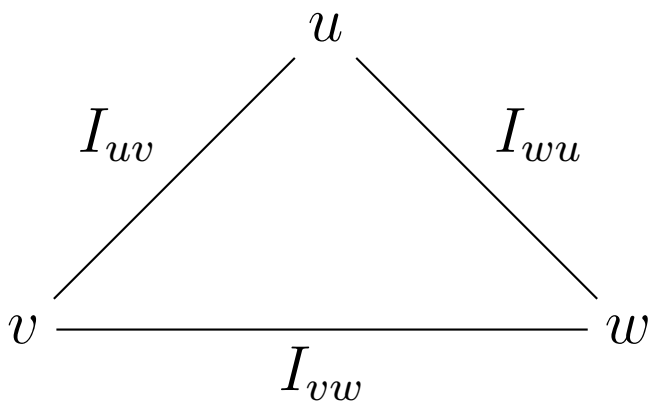
\[
\begin{tikzpicture}[scale=1, every node/.style={inner sep=3pt}]
  \node (u) at (0,2) {$u$};
  \node (v) at (-2,0) {$v$};
  \node (w) at (2,0) {$w$};
  \draw (u)--node[above left] {$I_{uv}$}(v);
  \draw (v)--node[below] {$I_{vw}$}(w);
  \draw (w)--node[above right] {$I_{wu}$}(u);
\end{tikzpicture}
\]

This gives rise to the algebraically oriented spline-shaped diagram:

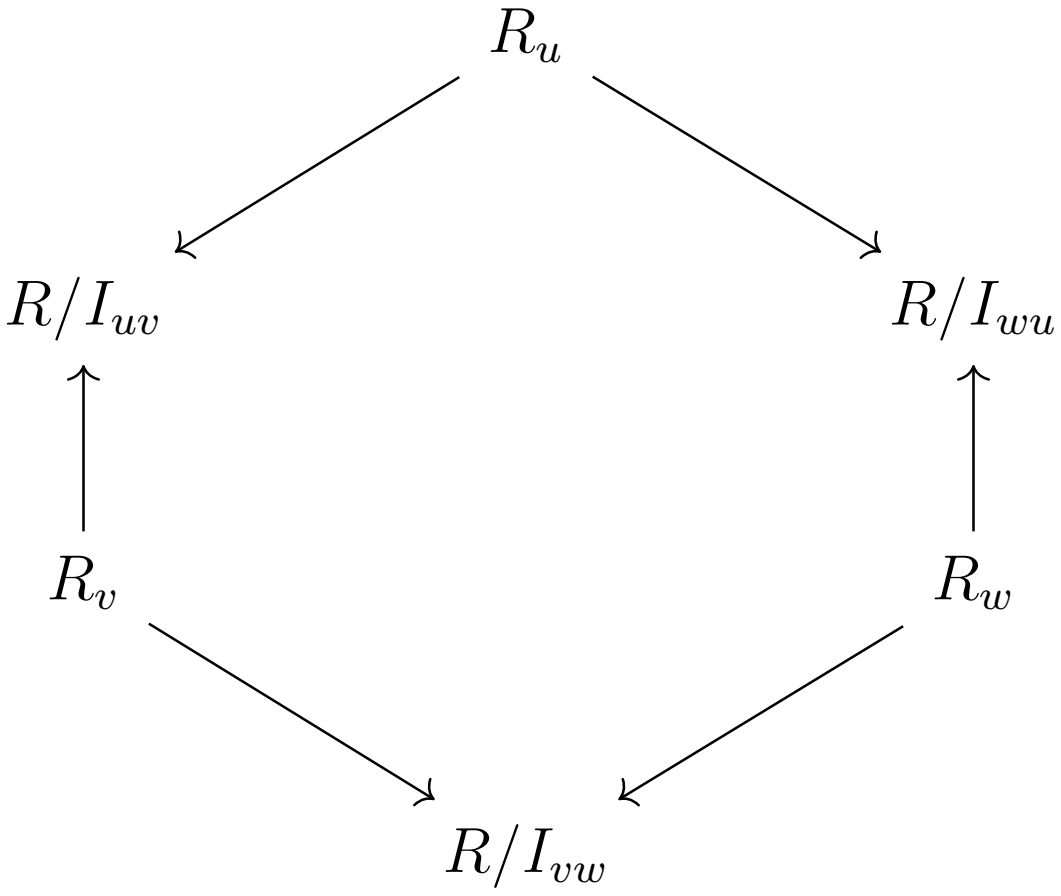
\[
\begin{tikzcd}[column sep=large,row sep=large]
 & R_u \arrow[dl] \arrow[dr] & \\
 R/I_{uv} && R/I_{wu}\\
 R_v \arrow[u] \arrow[dr] && R_w \arrow[u] \arrow[dl]\\
 & R/I_{vw} &
\end{tikzcd}
\]
Here $R_u,R_v,R_w$ are copies of $R$, and every arrow is the
indicated quotient homomorphism. A labeling $(s_u,s_v,s_w)$ of the
vertices by elements of $R$ whose two images agree in each edge object is
exactly a generalized spline, since $s_u\equiv s_v$ in $R/I_{uv}$ means
$s_u-s_v\in I_{uv}$. More generally, each vertex may carry an $R$-module
$M_v$ and each edge an $R$-module $M_e$, with arbitrary homomorphisms
$\varphi_{e,i}\colon M_{\partial_i e}\to M_e$ as incidence morphisms. The
labelings $(s_v)_v$ with $s_v\in M_v$ and
$\varphi_{e,1}(s_{\partial_1e})=\varphi_{e,2}(s_{\partial_2e})$ at every
edge are the extending generalized splines of Dilaver and
Alt{\i}nok~\cite{dilaver2025extending,dilaver2026modules}.
Two further special cases are in the literature: the
$\Gamma$-sheaves of Braden and MacPherson are spline-shaped diagrams of
graded modules on moment graphs~\cite[\S1.3]{braden2001moment}, and
Friedman's sheaves on graphs are geometric spline-shaped diagrams of vector
spaces~\cite[Definition~1.1]{friedman2015sheaves}.

Passing to the category of affine schemes, we have the corresponding geometrically oriented spline-shaped diagram:

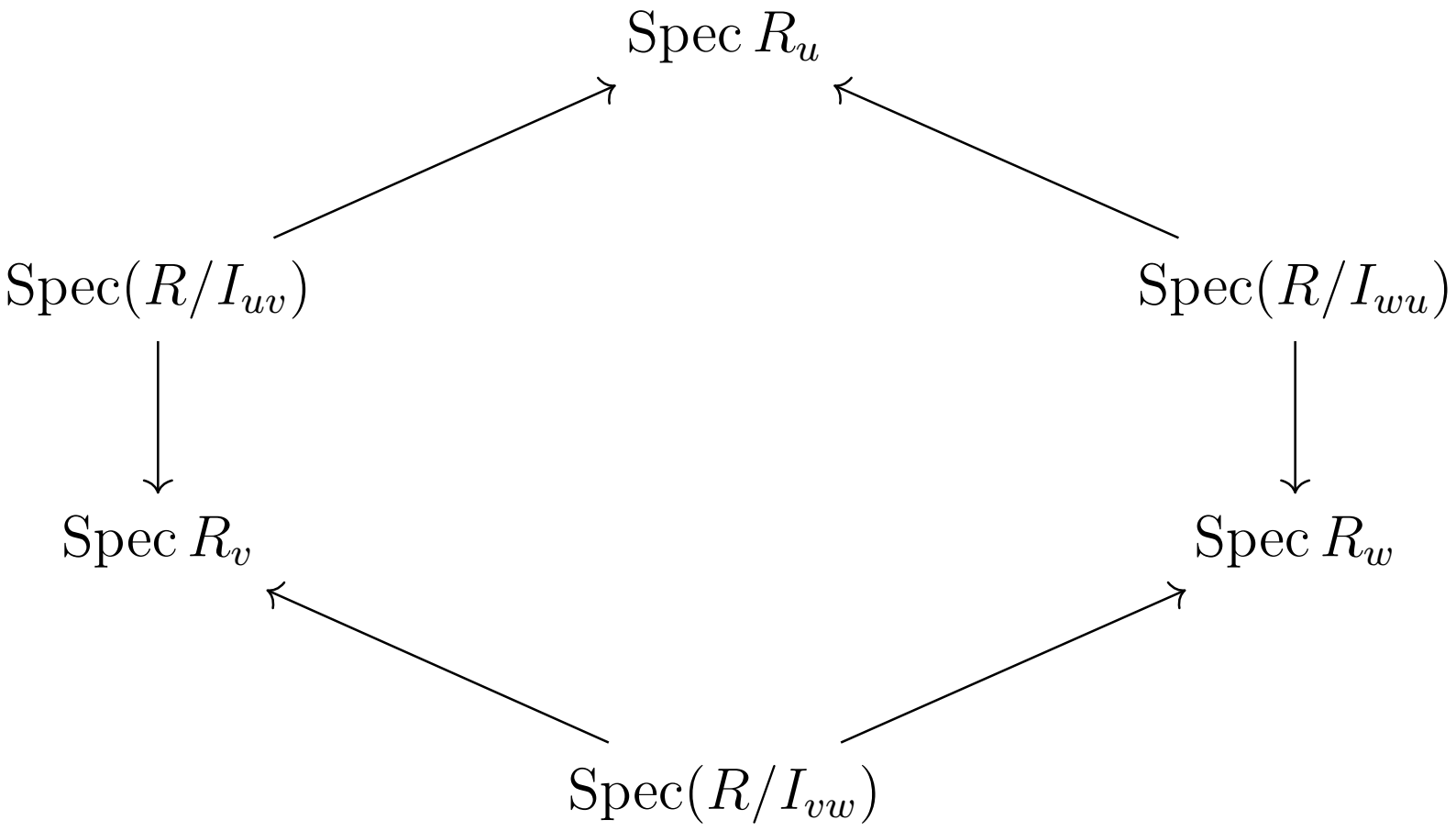
\[
\begin{tikzcd}[column sep=large,row sep=large]
 & \Spec R_u & \\
 \Spec(R/I_{uv}) \arrow[ur] \arrow[d]
 && \Spec(R/I_{wu}) \arrow[ul] \arrow[d]\\
 \Spec R_v && \Spec R_w\\
 & \Spec(R/I_{vw}) \arrow[ul] \arrow[ur] &
\end{tikzcd}
\]
The arrows are the closed immersions induced by the same quotient
homomorphisms.

The terms geometrically oriented and algebraically oriented were based on the above relationship. Note, however, that the category of schemes can have algebraic spline-shaped diagrams, and the category of commutative rings can have geometric spline-shaped diagrams. In conventional approximation theory, algebraic spline-shaped diagrams encode interpolation constraints among the components of a piecewise function. It should also be emphasized again that the constructions exist at the level of category theory, and therefore the incidences need not be along the edges of a triangulated two-dimensional domain. That is, the incidence morphisms can carry richer intersection data. The resemblance of spline-shaped diagrams to two-dimensional objects is purely incidental.

\phantomsection\label{par:labeled-graph}%
It is convenient to describe spline-shaped diagrams as graphs.
In any category $C$, an algebraic spline-shaped diagram $D\colon J\to C$ is
the same data as a \textbf{labeled graph}: a graph, with loops and parallel edges allowed, with an object of $C$ at
each vertex and at each edge. Each edge also carries two morphisms, one
from the object at each of its ends to the object at the edge.
The graph has the vertex objects of $J$ as its vertices and each edge
object $e$ as an edge joining $\partial_1e$ and $\partial_2e$. The vertex
$v$ is labeled by $D(v)$, and the edge $e$ by $D(e)$ and the two morphisms
$\varphi_{e,i}=D(f_{e,i})$, a notation we keep throughout. The labeling may
assign the vertex objects
explicitly, as for extending generalized splines, or implicitly, as for the
edge-labeled graphs of generalized splines: there the ideal $I_e$ on an
edge determines the vertex objects $R$, the edge object $R/I_e$, and the
two quotient maps. We pass freely between a labeled graph and its
spline-shaped diagram.

Note that a labeled graph records only the diagram's objects and incidence
morphisms, not the splines themselves, which label the vertices a second
time. We will not develop this second labeling in general until
Section~\ref{sec:vertex-labelings}, once the spline site is built, but the
generalized spline case already shows what to expect. In that case, each
vertex $v$ carries a copy $R_v$ of $R$, and a spline assigns an element
$s_v\in R_v$ to every vertex $v$ so that the labels at the two ends of each
edge agree under the incidence morphisms (that is, modulo the edge ideal).
The module $L$ of all such tuples $s=(s_v)_v$ is the limit of the diagram,
and the vertex projections $\pi_v\colon L\to R_v$ of the limit cone recover
each spline's labels as $\pi_v(s)=s_v$. Each spline $s\in L$ corresponds to
the $R$-linear map $f_s\colon R\to L$ defined by $f_s(r)=rs$, under which
its vertex label $s_v$ becomes the composite $\pi_v\circ f_s\colon R\to R_v$
sending $r$ to $rs_v$. Framed in terms of morphisms rather than elements,
this extends to any category: a morphism $f\colon Y\to L$ from any test
object $Y$ to a limit $L$ assigns a label $\pi_v\circ f\colon Y\to D(v)$ to
every vertex $v$, and because the vertex projections are jointly monic,
these labels determine $f$ uniquely.

\subsection{Constructing the spline site}

What should the sheaves of Theorem~A live on? Under vertexwise operations, the generalized splines form a ring $R_G$, and in the earlier paper \textit{A scheme-theoretic interpretation of generalized splines}~\cite{stoltz2025scheme}, the author obtains $\Spec R_G$ by gluing one copy of $\Spec R$ for each vertex, where the edge ideals specify the closed subschemes used in the successive Ferrand pushouts~\cite{ferrand2003conducteur} and coequalizers. Geometrically, this says an edge-labeled graph is a gluing recipe.
Each intermediate step of the recipe has a natural morphism to $\Spec R_G$, which is reminiscent of a site whose morphisms record the individual gluing steps.
However, natural attempts to put a site on $\Spec R_G$ using the images of partial gluings can lose information through transitive gluing: distinct gluing steps may become indistinguishable when viewed only through their images in the glued scheme (Remark~\ref{rem:transitive-gluing}). As a remedy, we use a strategy reminiscent of the resolution of singularities, replacing the object that obscures the relevant data with a closely related one that retains it. Here we take the original gluing diagram as our object of study: its algebraic spline-shaped diagram, as for the triangle above. It retains the original incidence morphisms and gluing data.

\begin{remark}[Transitive gluing]
\label{rem:transitive-gluing}
Take $R=k[x]$ for a field $k$, so that each copy of $\Spec R$ is a line,
and consider the two edge-labeled graphs below, a single edge and a path,
with every edge labeled by $(x)$, so that each edge glues two lines at the
origin.
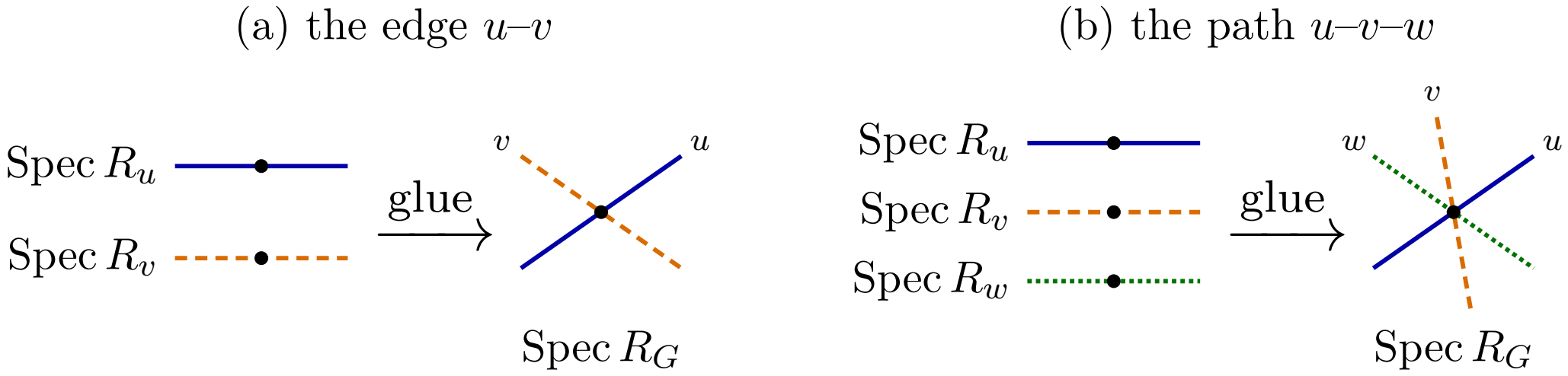
\[
\begin{tikzpicture}[x=1cm,y=1cm,font=\small,
  piece/.style={line width=1.1pt},
  firstpiece/.style={piece,blue!65!black},
  secondpiece/.style={piece,orange!85!black,densely dashed},
  thirdpiece/.style={piece,green!45!black,densely dotted},
  origin/.style={circle,fill=black,inner sep=1.2pt},
  tag/.style={font=\scriptsize}]
  \begin{scope}
    \node at (1.9,2.2) {(a) the edge $u$--$v$};
    \draw[firstpiece] (0,1.0) -- (1.5,1.0);
    \node[origin] at (0.75,1.0) {};
    \node[left] at (0,1.0) {$\Spec R_u$};
    \draw[secondpiece] (0,0.2) -- (1.5,0.2);
    \node[origin] at (0.75,0.2) {};
    \node[left] at (0,0.2) {$\Spec R_v$};
    \node[scale=1.4] at (2.25,0.6) {$\xrightarrow{\text{glue}}$};
    \draw[firstpiece] (3.7,0.6) ++(215:0.85) -- ++(35:1.7);
    \draw[secondpiece] (3.7,0.6) ++(145:0.85) -- ++(325:1.7);
    \node[origin] at (3.7,0.6) {};
    \path (3.7,0.6) ++(35:1.05) node[tag] {$u$};
    \path (3.7,0.6) ++(145:1.05) node[tag] {$v$};
    \node at (3.7,-0.6) {$\Spec R_G$};
  \end{scope}
  \begin{scope}[xshift=7.4cm]
    \node at (1.9,2.2) {(b) the path $u$--$v$--$w$};
    \draw[firstpiece] (0,1.2) -- (1.5,1.2);
    \node[origin] at (0.75,1.2) {};
    \node[left] at (0,1.2) {$\Spec R_u$};
    \draw[secondpiece] (0,0.6) -- (1.5,0.6);
    \node[origin] at (0.75,0.6) {};
    \node[left] at (0,0.6) {$\Spec R_v$};
    \draw[thirdpiece] (0,0.0) -- (1.5,0.0);
    \node[origin] at (0.75,0.0) {};
    \node[left] at (0,0.0) {$\Spec R_w$};
    \node[scale=1.4] at (2.25,0.6) {$\xrightarrow{\text{glue}}$};
    \draw[firstpiece] (3.7,0.6) ++(215:0.85) -- ++(35:1.7);
    \draw[secondpiece] (3.7,0.6) ++(280:0.85) -- ++(100:1.7);
    \draw[thirdpiece] (3.7,0.6) ++(145:0.85) -- ++(325:1.7);
    \node[origin] at (3.7,0.6) {};
    \path (3.7,0.6) ++(35:1.05) node[tag] {$u$};
    \path (3.7,0.6) ++(100:1.05) node[tag] {$v$};
    \path (3.7,0.6) ++(145:1.05) node[tag] {$w$};
    \node at (3.7,-0.6) {$\Spec R_G$};
  \end{scope}
\end{tikzpicture}
\]
\begin{enumerate}[label=(\alph*)]
\item For the single edge $u$--$v$, $\Spec R_G$ is two lines crossing at
a point. The lone lines $\Spec R_u$ and $\Spec R_v$ are closed subschemes
of $\Spec R_G$, and they meet exactly where the edge glues them.
\item For the path $u$--$v$--$w$, $\Spec R_G$ is three lines through one
point. The lone lines $\Spec R_u$ and $\Spec R_w$ are again closed
subschemes, and they also meet at that point, although no edge joins $u$
and $w$: $u$ is glued to $v$, and $v$ is glued to $w$.
\end{enumerate}
So in (b), a site built from these closed immersions sees an overlap of
$\Spec R_u$ and $\Spec R_w$ that no gluing step created, and it cannot
separate them. In particular, every open neighborhood of the common point
contains a piece of each of the three lines, so near that point we still have to satisfy the spline conditions across all three vertex labels at once,
and a local picture can retain some or all of the complexity of the
original object. What we want instead is for local pictures to capture
isolated interpolations between two vertices, one edge at a time.
The same problem appears in \v{C}ech computations. The lone lines in (b)
cover $\Spec R_G$, but the intersections of this cover cannot be read off
from the graph: $\Spec R_u$ and $\Spec R_w$ meet, and so do all three lines.
In a larger graph, such transitive intersections can involve every vertex
at once. Ruling them out would require hypotheses on the edge ideals, which
would have to be reformulated for each new category of coefficients. For
the site chosen below, the intersections can always be read off from the
graph: any intersection of two or more basic opens is empty or a disjoint
union of vertex opens (see the proof of Theorem~\ref{thm:cech} and
Figure~\ref{fig:basic-intersections}).
\end{remark}

Our next goal is to define a site on each $J$-shaped diagram $D$ that supports
the sheaf sequence of Theorem~A. On any candidate site of diagrams over $D$, we
want to promote the classical global sequence $0\to S\to V\to E$ open by open
to sheaves $\mathbb S$, $\mathbb V$, and $\mathbb E$ of splines, vertex
labelings, and edge labelings, with restriction forgetting labels outside the
smaller open. A site serves our purpose when it passes two tests. First, the
difference map $\mathbb V\to\mathbb E$ must commute with restriction, so that
it is a morphism of sheaves. Second, it must be onto locally, so that
$0\to\mathbb S\to\mathbb V\to\mathbb E\to0$ is an exact sequence of sheaves
and its failure to be onto globally is measured by cohomology. We present the
site as it was found, on spline-shaped diagrams: we proceed by considering the
two most ``obvious'' choices of site, show that each fails one of the tests,
and then provide a third site that generalizes the two earlier attempts while
passing both. The correction will turn out not to depend on the shape of the
diagram.

The most obvious choice is to take as opens the \textbf{subdiagrams} of a
spline-shaped diagram $D$, with inclusions as morphisms: restrictions of $D$
to subcategories of $J$ (for a spline-shaped diagram, where no nonidentity
arrows compose, this is simply any selection of objects and arrows containing
both ends of each selected arrow). For a spline-shaped diagram, these opens
include lone vertex objects, lone edge objects, and individual incidence
morphisms together with their endpoints. This choice fails the first test.
To see why, suppose $D$ comes from an edge-labeled graph for generalized
splines, where we want splines to appear as the kernel of a difference map
$\mathbb V\to\mathbb E$ sending the vertex labels $(s_u,s_v)$ on an edge
$u\to e\leftarrow v$ to $s_u-s_v\bmod I_e$. Such a map must commute with
restriction, yet restricting the full edge diagram $u\to e\leftarrow v$ to
the subdiagram formed by its left incidence $u\to e$ discards $v$
altogether. Because this smaller open retains only one vertex, the
difference is no longer defined there, and no map on it can return a value
that still depends on the label at $v$.

Concretely, take a proper ideal $I\subsetneq R$, and write $\bar a$ for the class
of $a$ in $R/I$. The proposed restriction and difference maps give
\begin{diagrampair}
\begin{minipage}[t]{166.1pt}\centering
$\begin{array}{r@{\;}c@{\;}c@{\;}c@{\;}c@{\;}c}
K: & R_u & \longrightarrow & R/I & \longleftarrow & R_v\\
   &     & \big\downarrow & \multicolumn{3}{l}{\scriptstyle\text{retain the left incidence}}\\
W: & R_u & \longrightarrow & R/I & &
\end{array}$
\end{minipage}%
\qquad%
\begin{minipage}[t]{173.2pt}\centering
\begin{tikzcd}[column sep=large,row sep=large]
 (a,b) \arrow[rr,mapsto] \arrow[d,mapsto]
   && \bar a-\bar b \arrow[d,mapsto]\\
 a \arrow[r,mapsto]
   & \bar a
     \arrow[r,phantom,"\overset{?}{=}" description]
   & \bar a-\bar b
\end{tikzcd}
\end{minipage}
\end{diagrampair}
Starting at $(0,1)$, going across and then down gives $-\bar1$,
whereas going down and then across gives $0$. More generally, any
map on $W$ depending only on $a$ gives the same answer for $(a,0)$
and $(a,1)$, although their differences on $K$ are distinct.

Taking arbitrary subdiagrams as opens therefore gives a topology too
\textit{fine} for our purpose.\footnote{This topology refines the one
Braden and MacPherson use for their $\Gamma$-sheaves~\cite[\S1.3]{braden2001moment},
whose opens are the subsets containing every edge incident to each of their
vertices (so lone edges are open, though a vertex incident to an edge is
never open by itself).}
The open $W$ retains the edge object, where the difference takes its
value, but forgets the vertex $v$, whose label is needed to compute it.
With these opens, the difference $\mathbb V\to\mathbb E$ fails the first test.

For our second choice, take as opens only the subspline diagrams (made
precise in Definition~\ref{def:site}). Any open
containing an edge now retains both of its incidences and both endpoints,
so the difference map commutes with restriction, and distinct edge-diagram
opens meet only at shared vertices (avoiding the transitive intersections of
Remark~\ref{rem:transitive-gluing}). What remains is the second test:
whether the difference map is locally onto. For ordinary generalized
splines, a nonloop edge admits every prescribed difference in $R/I_e$,
since its two endpoints can be varied independently; on a loop $e$ at $u$,
however, the difference is $s_u-s_u=0$, so any proper edge ideal leaves a
nonzero cokernel on the smallest open containing $e$. With arbitrary module
incidences, the same failure occurs even on a nonloop edge, since taking a
field $k$ at both endpoints and at the edge, with both incidence morphisms zero,
forces every vertex assignment to have difference zero in $k$. In both
examples, the smallest open containing the edge is already too large for
the difference to be onto, so this site is too \textit{coarse}; Friedman
uses this topology for loopless graphs~\cite[\S1.4.2]{friedman2015sheaves},
and at self-loops he passes to presheaves on $J$. At this point it may be
tempting to settle for good enough and accept the coarse site. Yet there
turns out to be a Goldilocks site that simultaneously generalizes both failed attempts.
As in the \'etale site (and more generally Grothendieck sites of morphisms over
a base~\cite[Chapter~II, \S1]{milne1980etale}), an open is no longer required
to be a subdiagram of $D$, but comes with a map to the base.

To build this site on a single spline edge $u\to e\leftarrow v$ of $D$, we
split the edge into its two incidence morphisms and complete each one
separately by adjoining an identity arrow at its target $e$ (the
\textbf{incidence completion}), turning $D$ into a completed diagram $X_D$:
\[
\begin{array}{r@{\qquad}c}
D\colon & D(u)\xrightarrow{\;\varphi_{e,1}\;}D(e)\xleftarrow{\;\varphi_{e,2}\;}D(v) \\[6pt]
X_D\colon & D(u)\xrightarrow{\;\varphi_{e,1}\;}D(e)\xleftarrow{\;\mathrm{id}\;}D(e)
 \xrightarrow{\;\mathrm{id}\;}D(e)\xleftarrow{\;\varphi_{e,2}\;}D(v).
\end{array}
\]
In the bottom row, the middle $D(e)$ serves as a shared vertex (corresponding
to the original edge object $e$), joined to $u$ by one completed edge and to
$v$ by the other, so that each completed edge has an identity leg and two
distinct endpoints. That remains true even for a loop in the original
graph: when $u=v$, the two completed edges become parallel, yet each still
connects the distinct vertices $u$ and $e$. Because this completion acts on
one arrow at a time, the same construction applies to every nonidentity
arrow of an arbitrary indexing category $J$. Passing to general $J$
introduces only one case that cannot arise in a spline diagram: a
nonidentity endomorphism from an object to itself, for which the two ends
would coincide. The construction below handles this by subdividing that edge
once so that every completed edge still has two distinct endpoints.

\begin{construction}[The completed diagram]
\label{con:completed-diagram}
Let $D\colon J\to C$ be a $J$-shaped diagram. Its
\textbf{completed diagram} $X_D$ is the algebraic spline-shaped diagram
with one vertex for each object $i$ of $J$, carrying $X_D(i)=D(i)$, and one edge
object $\tilde e(\alpha)$ for each nonidentity arrow $\alpha\colon i\to k$
with $i\ne k$, joining $i$ and $k$, carrying $X_D(\tilde e(\alpha))=D(k)$, with
edge diagram
\[
X_D(i)\xrightarrow{D(\alpha)}X_D(\tilde e(\alpha))\xleftarrow{\mathrm{id}}X_D(k).
\]

A nonidentity endomorphism $\alpha\colon i\to i$ would give such an edge
only one vertex at which to choose a label. To give every completed
edge two distinct endpoints, introduce instead a fresh duplicate vertex $i'$
and two edge objects $\tilde e_1(\alpha),\tilde e_2(\alpha)$ (one set per
nonidentity endomorphism), carrying
$X_D(i')=X_D(\tilde e_1(\alpha))=X_D(\tilde e_2(\alpha))=D(i)$, forming the two
parallel edges shown below, with
$\partial_1\tilde e_1(\alpha)=\partial_1\tilde e_2(\alpha)=i$ and
$\partial_2\tilde e_1(\alpha)=\partial_2\tilde e_2(\alpha)=i'$.
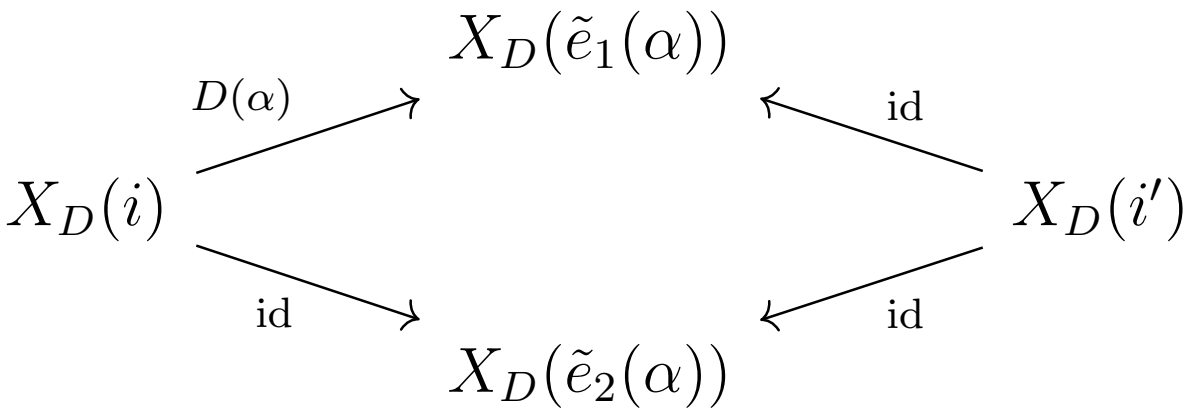
\[
\begin{tikzcd}[column sep=large,row sep=small]
 & X_D(\tilde e_1(\alpha)) &\\
 X_D(i)\arrow[ur,"D(\alpha)"]\arrow[dr,"\mathrm{id}"']
 &&X_D(i')\arrow[ul,"\mathrm{id}"']\arrow[dl,"\mathrm{id}"]\\
 &X_D(\tilde e_2(\alpha))&
\end{tikzcd}
\]
Since $X_D$ is itself an algebraic spline-shaped diagram, each completed
edge $\tilde e\in\operatorname{Edge}(X_D)$ has distinct endpoints
$\partial_1\tilde e\ne\partial_2\tilde e$ in the notation of
Definition~\ref{def:spline-diagram}, carries
$X_D(\tilde e)=X_D(\partial_2\tilde e)$, and has edge diagram
\[
X_D(\partial_1\tilde e)\xrightarrow{\varphi_{\tilde e}}X_D(\tilde e)
 \xleftarrow{\mathrm{id}}X_D(\partial_2\tilde e),
\]
where $\varphi_{\tilde e}$ is its first incidence morphism.

The completed diagram $X_D$ carries a \textbf{completion projection} to $D$,
given by the functor $\pi$ from the indexing category of $X_D$ to $J$
satisfying $X_D=D\circ\pi$: it fixes each vertex $i\in\operatorname{Ob} J$
and covers the nonidentity arrows of $J$ as follows (arrow labels show
images under $\pi$):
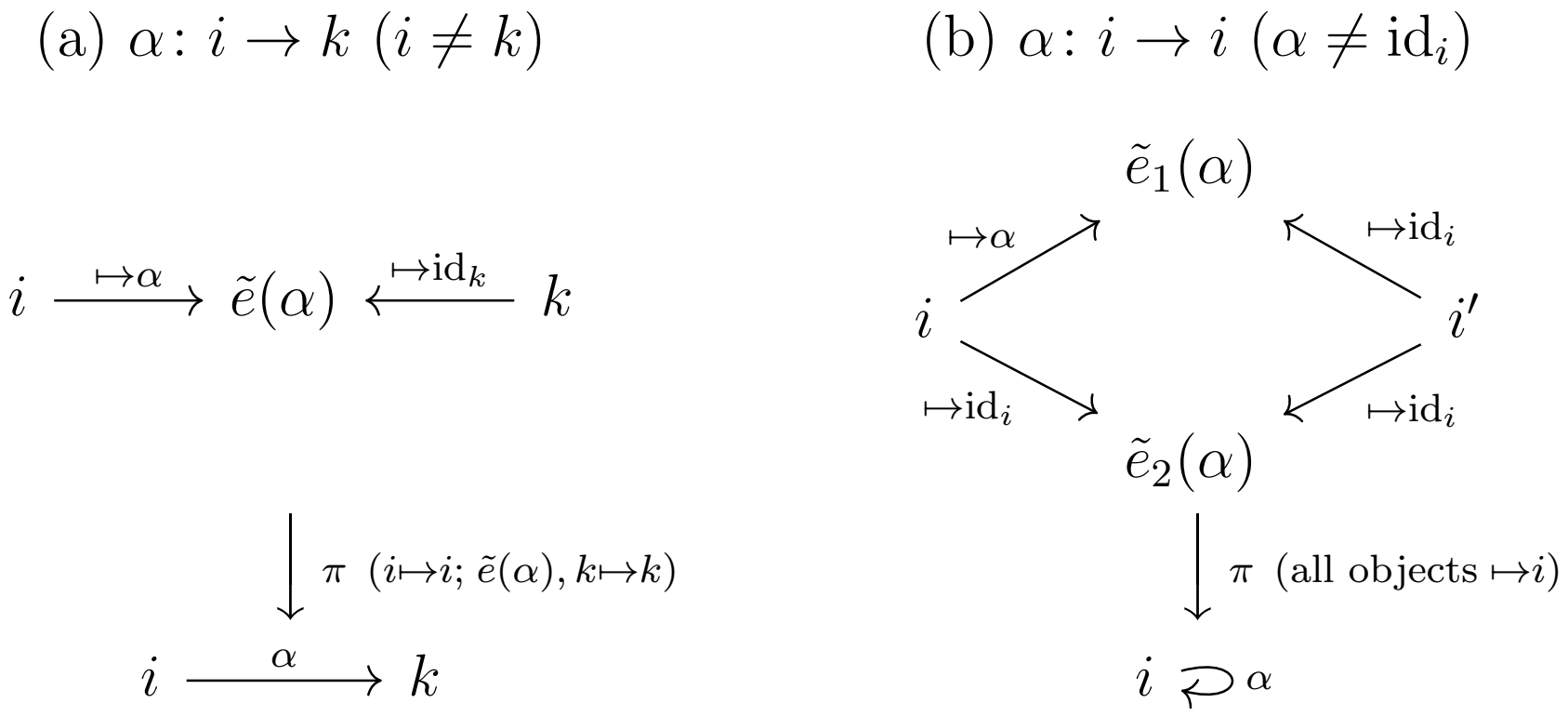
\begin{diagrampair}
\begin{minipage}{124.8pt}\centering\offinterlineskip
$\text{(a) }\alpha\colon i\to k\ (i\ne k)$\strut\\[8pt]
\begin{tikzcd}[column sep=2.6em,row sep=small]
 i \arrow[r,"\mapsto\alpha"]
   & \tilde e(\alpha)
   & k \arrow[l,"\mapsto\mathrm{id}_k"']
\end{tikzcd}\rule[-40.1pt]{0pt}{80.3pt}\\
$\Big\downarrow\rlap{$\scriptstyle\;\pi\ (i\mapsto i;\;\tilde e(\alpha),\,k\mapsto k)$}$\rule[-7.8pt]{0pt}{21.6pt}\\[2.5pt]
\begin{tikzcd}[column sep=3.4em]
 i \arrow[r,"\alpha"] & k
\end{tikzcd}\rule[-4.4pt]{0pt}{17.1pt}
\end{minipage}\hspace{58.7pt}%
\begin{minipage}{125.2pt}\centering\offinterlineskip
$\text{(b) }\alpha\colon i\to i\ (\alpha\ne\mathrm{id}_i)$\strut\\[8pt]
\begin{tikzcd}[column sep=2.4em,row sep=small]
 & \tilde e_1(\alpha) & \\
 i \arrow[ur,"\mapsto\alpha"] \arrow[dr,"\mapsto\mathrm{id}_i"']
   && i' \arrow[ul,"\mapsto\mathrm{id}_i"'] \arrow[dl,"\mapsto\mathrm{id}_i"] \\
 & \tilde e_2(\alpha) &
\end{tikzcd}\rule[-40.1pt]{0pt}{80.3pt}\\
$\Big\downarrow\rlap{$\scriptstyle\;\pi\ (\text{all objects}\;\mapsto i)$}$\rule[-7.8pt]{0pt}{21.6pt}\\[2.5pt]
\begin{tikzcd}
 i \arrow[loop right,"\alpha"]
\end{tikzcd}\rule[-4.4pt]{0pt}{17.1pt}
\end{minipage}
\end{diagrampair}
\end{construction}

\begin{definition}[The spline site]
\label{def:site}
Let $D\colon J\to C$ be a $J$-shaped diagram with completed diagram $X_D$
and completion projection $X_D\to D$ (Construction~\ref{con:completed-diagram}).
A \textbf{spline open} is a subspline diagram $U\subseteq X_D$ (inheriting
its vertex and edge sets $\operatorname{Vert}(U)$ and
$\operatorname{Edge}(U)$ from $X_D$, so any edge in $U$ brings its entire
edge diagram) together with the restriction of the completion projection.
Morphisms between spline opens are inclusions, and a family of spline opens covers $U$ when its union contains
every object and morphism of $U$. (The empty subdiagram is the empty open,
and an isolated vertex forms a singleton open.)

This is the \textbf{algebraic spline site}. Applying
Construction~\ref{con:completed-diagram} to
$D^{\mathrm{op}}\colon J^{\mathrm{op}}\to C^{\mathrm{op}}$ and reversing
the arrows gives the \textbf{geometric spline site}: it completes the
sources instead of the targets. Unless stated otherwise, the spline site
is the algebraic one.
\end{definition}

\begin{proposition}[Basic opens and the standard cover]
\label{prop:basic-opens}
Let $D\colon J\to C$ be a $J$-shaped diagram. For each
$\tilde v\in\operatorname{Vert}(X_D)$, let $B(\tilde v)$ be the vertex
singleton open, and for each $\tilde e\in\operatorname{Edge}(X_D)$, let
$B(\tilde e)$ be the edge-diagram open of $\tilde e$; these are the
\textbf{basic opens} of the spline site (one edge open $B(\tilde e(\alpha))$ over
each non-endomorphism $\alpha\colon i\to k$, and two edge opens
$B(\tilde e_1(\alpha)),B(\tilde e_2(\alpha))$ over each nonidentity endomorphism
$\alpha\colon i\to i$). Every spline open $U\subseteq X_D$ is the union of
the basic opens it contains. In particular, the basic opens form a cover of
$X_D$, called the \textbf{standard cover}:
\[
\mathfrak U_D=\{B(\tilde v):\tilde v\in\operatorname{Vert}(X_D)\}\cup\{B(\tilde e):\tilde e\in\operatorname{Edge}(X_D)\}.
\]
\end{proposition}
\begin{proof}
Every vertex $\tilde v\in\operatorname{Vert}(U)$ lies in the singleton
$B(\tilde v)\subseteq U$, and every edge $\tilde e\in\operatorname{Edge}(U)$
retains its entire edge diagram $B(\tilde e)\subseteq U$ by definition of a
subspline diagram. Thus the basic opens contained in $U$ cover every object
and morphism of $U$, so their union is $U$ (the empty union when $U$ is
empty). Taking $U=X_D$ shows that $\mathfrak U_D$ covers $X_D$.
\end{proof}

We now verify that Definition~\ref{def:site} resolves both issues for
an algebraic spline-shaped diagram $D$. Because its indexing category has
no nonidentity endomorphisms, no subdivision is needed, so $X_D$ is simply the
incidence completion shown above. Specializing to module coefficients on an
edge $e$ joining $u=\partial_1e$ and $v=\partial_2e$---with modules $M_u$,
$M_v$, and $M_e$ and incidence morphisms $f_{e,1},f_{e,2}$ (even when $e$ is a
loop)---and tagging the two completed edge objects $\tilde e(f_{e,1})$ and
$\tilde e(f_{e,2})$ in that completion gives
\[
M_u\xrightarrow{\varphi_{e,1}}M_e^{\tilde e(f_{e,1})}
 \xleftarrow{\mathrm{id}}M_e
 \xrightarrow{\mathrm{id}}M_e^{\tilde e(f_{e,2})}
 \xleftarrow{\varphi_{e,2}}M_v.
\]
Here all three middle copies carry $M_e$, with the superscripts distinguishing
the two completed edge objects from the shared vertex $e$. When
$e$ is a loop ($u=v$), this produces two parallel edges between the
distinct vertices $u$ and $e$. In every case, because $e$ is now a vertex,
it receives its own label $t_e\in M_e$, independent of the labels at $u$
and $v$.

We can now revisit the first failed attempt, where restriction did not commute with the difference map. On each completed edge the difference is taken against the shared vertex, so for the earlier quotient example the restriction square becomes
\[
\begin{tikzcd}[column sep=large,row sep=large]
 (a,t,b) \arrow[r,mapsto] \arrow[d,mapsto]
   & (\bar a-t,\bar b-t) \arrow[d,mapsto]\\
 (a,t) \arrow[r,mapsto] & \bar a-t.
\end{tikzcd}
\]
Both routes give $\bar a-t$, so the morphism property is restored. Every completed edge that survives a restriction keeps both of its vertex inputs; if a restriction discards an input, it also discards that completed edge and its output coordinate.

Next we revisit the second failed attempt, where loops and zero incidence
morphisms broke exactness on the right. For the loop $e$ at $u$ with $R=k$ a
field and $I_e=0$, both incidence morphisms are the identity on $k$, so
the completed diagram is
\[
\begin{tikzcd}[column sep=large,row sep=large]
 & k^{\tilde e(f_{e,1})} &\\
 k_u \arrow[ur,"\mathrm{id}"] \arrow[dr,"\mathrm{id}"']
 && k_e \arrow[ul,"\mathrm{id}"'] \arrow[dl,"\mathrm{id}"]\\
 & k^{\tilde e(f_{e,2})} &
\end{tikzcd}
\]
On either completed edge open, the difference map $(a,t)\mapsto a-t$ is
onto because $(0,-c)$ lifts any $c\in k$. On the whole loop, it acts by
$(a,t)\mapsto(a-t,a-t)$ and is not onto, but that global failure is no
longer a defect: it is precisely what the first cohomology of the spline
sheaf will measure.

The zero-incidence nonloop example $k_u\xrightarrow{0}k_e\xleftarrow{0}k_v$
works the same way. Its completed diagram is
\[
k_u\xrightarrow{\ 0\ }k^{\tilde e(f_{e,1})}
  \xleftarrow{\ \mathrm{id}\ }k_e
  \xrightarrow{\ \mathrm{id}\ }k^{\tilde e(f_{e,2})}
  \xleftarrow{\ 0\ }k_v.
\]
Although the original incidence morphisms are zero, each completed edge now carries
an identity leg from the shared vertex $k_e$: on $B(\tilde e(f_{e,1}))$ the difference
map sends $(a,t)\in k_u\oplus k_e$ to $0(a)-\mathrm{id}(t)=-t$, and on
$B(\tilde e(f_{e,2}))$ it sends $(b,t)\in k_v\oplus k_e$ to $0(b)-\mathrm{id}(t)=-t$.
On either basic open, $(0,-c)$ lifts any $c\in k$. Thus the difference map is
onto locally, which is all that exactness of a sequence of sheaves requires.
Globally it sends $(a,t,b)\mapsto(-t,-t)$, whose image is the diagonal in
$k\oplus k$, leaving the same one-dimensional cokernel $k$ as before---now
captured by $H^1$.

Finally, the completion has not changed the splines. On the two completed edges
of $e$, the kernel imposes $\varphi_{e,1}(a_u)=t_e$ and
$t_e=\varphi_{e,2}(a_v)$, and eliminating $t_e$ recovers exactly the original
spline equation. In this way, the spline site generalizes both earlier attempts
at once: from the bottom up, Proposition~\ref{prop:basic-opens} builds every
open from vertex opens and completed single-arrow opens (repairing the fine
subdiagram topology), while from the top down, Definition~\ref{def:site} simply
takes subspline diagrams of $X_D$ (showing that coverings by subspline diagrams
work once the diagram is completed first).

\begin{example}[Gluing along the completed diagram]
\label{ex:chain-gluing}
Let $R=k[x]$ for a field $k$, and consider the commutative diagram $D$ of
canonical quotient maps alongside its dual diagram of affine schemes:
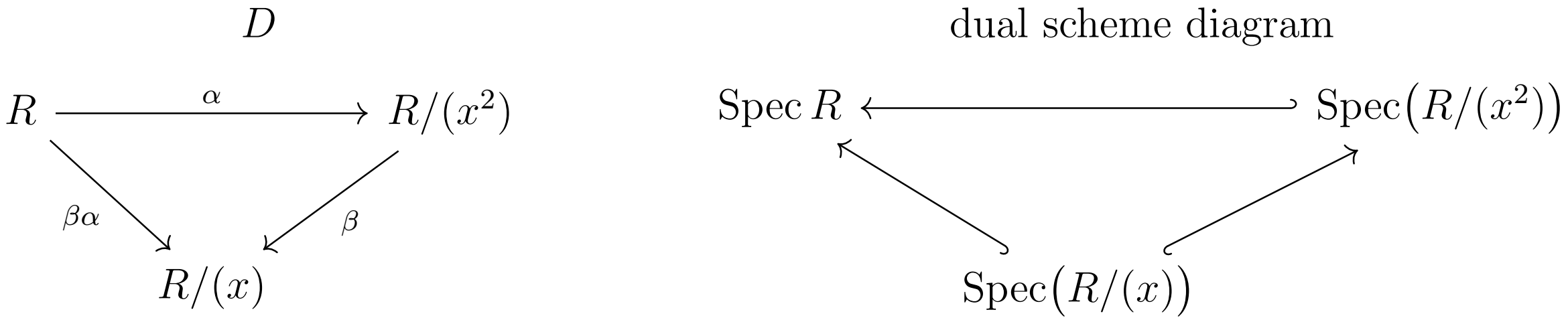
\begin{diagrampair}
\begin{minipage}{153.3pt}\centering\offinterlineskip
$D$\strut\\[4pt]
\begin{tikzcd}[column sep=2.0em,row sep=2.4em]
R \arrow[rr,"\alpha"] \arrow[dr,"\beta\alpha"'] && R/(x^2) \arrow[dl,"\beta"] \\
& R/(x) &
\end{tikzcd}\rule[-37.3pt]{0pt}{74.6pt}
\end{minipage}\hspace{47.0pt}%
\begin{minipage}{248.8pt}\centering\offinterlineskip
$\text{dual scheme diagram}$\strut\\[4pt]
\begin{tikzcd}[column sep=2.0em,row sep=2.4em]
\Spec R && \Spec\bigl(R/(x^2)\bigr) \arrow[ll,hook'] \\
& \Spec\bigl(R/(x)\bigr) \arrow[ul,hook] \arrow[ur,hook'] &
\end{tikzcd}\rule[-37.3pt]{0pt}{74.6pt}
\end{minipage}
\end{diagrampair}
Here $\alpha$ sends a polynomial to its value and slope at the knot $x=0$, and
$\beta$ retains only the value (writing the same letters for the maps in $D$).
Because the indexing category $J$ has an initial object (at $R$), any cone over
$D$ is determined by its label at $R$, so the limit of $D$ is $R$.
Geometrically, the right-hand diagram is not spline-shaped and specifies no
gluing: it simply exhibits the point and thickened point as nested closed
subschemes of $\Spec R$, which is terminal in the diagram, so its colimit in
affine schemes is $\Spec R$.

Incidence completion turns $D$ into the algebraic spline-shaped triangle $X_D$:
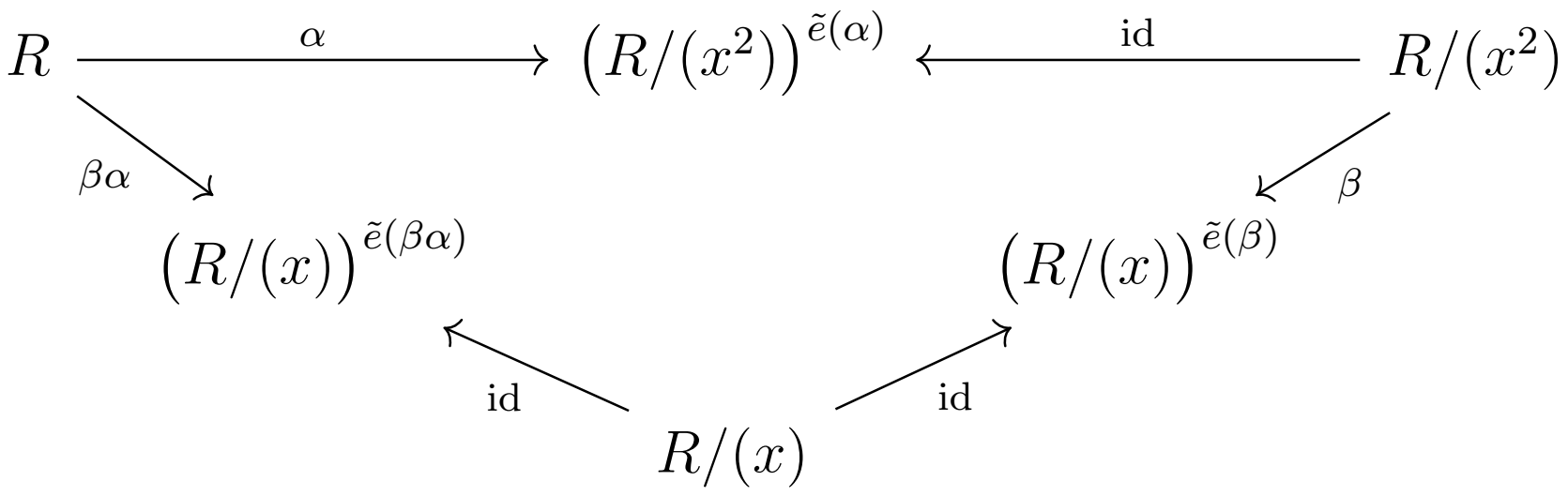
\[
\begin{tikzcd}[column sep=0.9em,row sep=1.35em]
R \arrow[rr,"\alpha"] \arrow[dr,"\beta\alpha"'] && \bigl(R/(x^2)\bigr)^{\tilde e(\alpha)} && R/(x^2) \arrow[ll,"\mathrm{id}"'] \arrow[dl,"\beta"] \\
& \bigl(R/(x)\bigr)^{\tilde e(\beta\alpha)} && \bigl(R/(x)\bigr)^{\tilde e(\beta)} & \\
&& R/(x) \arrow[ul,"\mathrm{id}"] \arrow[ur,"\mathrm{id}"'] &&
\end{tikzcd}
\]
Because $X_D$ is spline-shaped with surjective incidence morphisms, its dual
diagram of affine schemes \emph{does} become a gluing recipe along closed
subschemes via Ferrand pushouts and coequalizers, as in~\cite{stoltz2025scheme}
(now with distinct vertex rings rather than copies of a single ring). The
gluing is carried out in Figure~\ref{fig:chain-gluing}:

\begin{figure}[!htb]
\centering
\begin{tikzpicture}[x=0.92cm,y=0.85cm,font=\small\boldmath,
  line/.style={line width=1.7pt,
    {Straight Barb[length=6.5pt,width=13pt]}-{Straight Barb[length=6.5pt,width=13pt]}},
  hookright/.style={line width=1.2pt,
    {Hooks[right,length=5pt,width=11pt]}-{Straight Barb[length=5.5pt,width=11pt]}},
  hookleft/.style={line width=1.2pt,
    {Hooks[left,length=5pt,width=11pt]}-{Straight Barb[length=5.5pt,width=11pt]}},
  idmap/.style={line width=1.2pt,-{Straight Barb[length=5.5pt,width=11pt]}},
  glue/.style={line width=1pt,dash pattern=on 5pt off 3pt},
  frame/.style={line width=1.6pt},
  gluestep/.style={line width=1.8pt,-{Straight Barb[length=6pt,width=12pt]}},
  lbl/.style={font=\scriptsize\boldmath}]
  \def\doublept#1{\fill #1 ellipse [x radius=3.4pt,y radius=7.5pt];}
  \def\simplept#1{\fill #1 circle [radius=3.6pt];}
  \begin{scope}[shift={(0,7.55)}]
    \draw[frame] (0,-2.25) rectangle (12,1.9);
    \draw[line] (1.2,-1.8)--(1.2,1.15);
    \node at (1.2,1.55) {$\Spec(R)$};
    \doublept{(1.2,0.3)}
    \doublept{(6.0,0.3)}
    \node at (6.0,1.55) {$\Spec\bigl(R/(x^2)\bigr)$};
    \simplept{(10.4,0.3)}
    \node at (10.4,1.55) {$\Spec\bigl(R/(x)\bigr)$};
    \draw[glue] (3.0,-0.2) rectangle (4.2,1.15);
    \doublept{(3.6,0.3)}
    \node at (3.6,0.85) {$\tilde e(\alpha)$};
    \draw[hookright] (3.3,0.3)--(1.45,0.3);
    \draw[idmap] (3.9,0.3)--(5.75,0.3) node[lbl,midway,below] {$\mathrm{id}$};
    \draw[glue] (7.6,-0.2) rectangle (8.8,1.15);
    \simplept{(8.2,0.3)}
    \node at (8.2,0.85) {$\tilde e(\beta)$};
    \draw[hookright] (7.9,0.3)--(6.25,0.3);
    \draw[idmap] (8.5,0.3)--(10.15,0.3) node[lbl,midway,below] {$\mathrm{id}$};
    \draw[glue] (5.25,-2.1) rectangle (6.75,-0.85);
    \simplept{(6.0,-1.2)}
    \node at (6.0,-1.8) {$\tilde e(\beta\alpha)$};
    \draw[hookright] (5.7,-1.2)--(1.45,0.18);
    \draw[idmap] (6.3,-1.2)--(10.2,0.18) node[lbl,midway,below right] {$\mathrm{id}$};
  \end{scope}
  \draw[gluestep] (6,5.2)--(6,4.72);
  \begin{scope}[shift={(0,2.95)}]
    \draw[frame] (0,-1.0) rectangle (12,1.7);
    \draw[line] (2.6,-0.78)--(2.6,1.02);
    \doublept{(2.6,0.12)}
    \node at (4.1,1.38)
      {$\Spec\bigl(R\times_{R/(x^2)}R/(x^2)\times_{R/(x)}R/(x)\bigr)$};
    \draw[glue] (8.0,-0.5) rectangle (9.2,1.08);
    \simplept{(8.6,0.12)}
    \node at (8.6,0.78) {$\tilde e(\beta\alpha)$};
    \draw[hookleft] (8.18,0.28) to[bend right=10] (2.85,0.34);
    \draw[hookright] (8.18,-0.04) to[bend left=10] (2.85,-0.1);
  \end{scope}
  \draw[gluestep] (6,1.85)--(6,1.37);
  \begin{scope}[shift={(0,-0.25)}]
    \draw[frame] (0,-0.85) rectangle (12,1.55);
    \draw[line] (6,-0.65)--(6,0.9);
    \doublept{(6,0.12)}
    \node at (6,1.22) {$\Spec(R)$};
  \end{scope}
\end{tikzpicture}
\caption{Gluing along $X_D$ in Example~\ref{ex:chain-gluing}: the separate
pieces and edge gluing loci (top), the stage after $\tilde e(\alpha)$ and
$\tilde e(\beta)$ (middle), and the resulting line $\Spec(R)$ (bottom). The
thickened point is drawn stretched along its tangent direction.}
\label{fig:chain-gluing}
\end{figure}
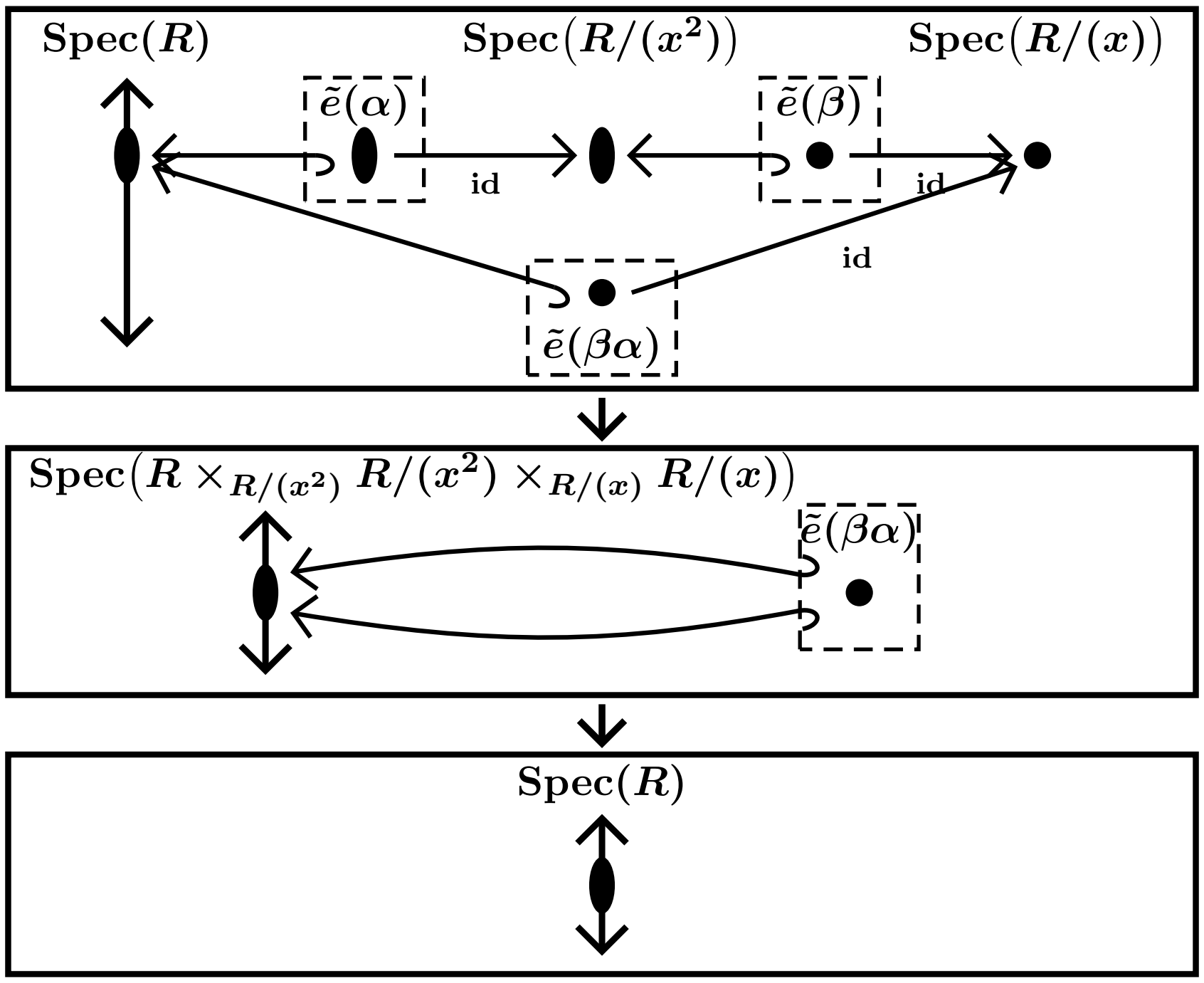
\begin{itemize}[leftmargin=1.5em,itemsep=2pt,topsep=4pt]
\item \emph{Top panel.} The line, thickened point, and point start as three
separate pieces, and for each nonidentity arrow $\gamma\colon i\to k$ of $J$,
the dashed box $\tilde e(\gamma)$ glues $\Spec D(i)$ to $\Spec D(k)$ along a
copy of $\Spec D(k)$ (by the closed immersion $\Spec D(\gamma)$ on one side
and $\mathrm{id}$ on the other). Because of the identity leg, each individual
step simply identifies $\Spec D(k)$ with its image inside $\Spec D(i)$---algebraically
$D(i)\times_{D(k)}D(k)\cong D(i)$, which is why $\mathbb S_D$ on the basic open
$B(\tilde e(\gamma))$ will be represented by $D(i)$
(Proposition~\ref{prop:representability}\ref{lem:basic-opens}). Distinct steps
overlap only in vertex pieces, avoiding the transitive overlaps of
Remark~\ref{rem:transitive-gluing}.
\item \emph{Middle and bottom panels.} Gluing along $\tilde e(\alpha)$ and
$\tilde e(\beta)$ first seats the thickened point and the point at the origin of
the line. Both legs of $\tilde e(\beta\alpha)$ then coincide as the same closed
immersion $\Spec\bigl(R/(x)\bigr)\hookrightarrow\Spec R$ (dual to
$\beta\alpha$), so the final coequalizer leaves $\Spec R$ unchanged as a
scheme.\footnote{This relies on the two legs inducing the \emph{same} ring
homomorphism $\beta\alpha\colon R\to R/(x)$, imposing only $f(0)=f(0)$.
Self-gluing at a single point can alter the structure sheaf when infinitesimal
data are involved: gluing $\Spec R$ to itself along $\Spec\bigl(R/(x^2)\bigr)$
via $x\mapsto x$ and $x\mapsto -x$ (for $\operatorname{char} k\ne 2$) still
affects only the origin topologically, but imposes $f'(0)=0$ and yields the
cusp $\Spec k[x^2,x^3]$.}
\end{itemize}
The gluing along $X_D$ therefore recovers the same scheme $\Spec R$ as the
colimit of $D$, reflecting the correspondence between cones over $X_D$ and
cones over $D$ (Proposition~\ref{prop:incidence-maps}\ref{rem:cone-presentation}). Because
the spline site is built from $X_D$ rather than $D$, however, its cohomology
records the redundant final step: as we will verify in
Remark~\ref{rem:composition} (with $D(\alpha)$ and $D(\beta)$ in place of the
identities), $H^1(D)\cong R/(x)\ne0$, whereas $\varprojlim_J^1 D=0$ because
$J$ has an initial object.
\end{example}

\begin{remark}[Cellular sheaves]
\label{rem:cellular}
On a regular cell complex, a cellular sheaf~\cite{shepard1985cellular,curry2014sheaves}
is a diagram indexed by its face poset. On a graph without loops it is
an algebraic spline-shaped diagram, and its cellular cochain complex is the
conventional vertex-to-edge complex, so its cohomology agrees with that of
the spline site (Theorem~\ref{prop:reduced-complex}). The completion of a
single edge displayed above is then the barycentric subdivision of that
edge~\cite[Example~6.11 of the arXiv version]{curry2016dualities}. Beyond loopless graphs,
however, the two theories diverge in three ways. First, for a loop $e$ at
$v$ in a labeled graph, the spline diagram keeps two distinct
incidence arrows $v\rightrightarrows e$, whereas the face poset of the
unsubdivided graph records only one relation $v<e$. Second, an arbitrary
indexing category $J$ may have nonidentity endomorphisms, whereas every
endomorphism in a face poset is an identity. Third, once composites appear,
as in the face poset of a two-dimensional complex, cellular cohomology is
the derived functor of the limit, while the spline site keeps a condition
for every arrow, so its first cohomology can be nonzero where those derived
functors vanish (Remark~\ref{rem:composition}).
\end{remark}

\section{The Yoneda sheaves}\label{sec:vertex-labelings}

With the spline site articulated, we can now define the Yoneda spline sheaf $\mathbb S_D$, the Yoneda vertex sheaf $\mathbb V_D$, and the Yoneda edge sheaf $\mathbb E_D$ of any $J$-shaped diagram $D$ in a locally small category. We start in full generality, and then show how these sheaves recover splines as vertex labelings of an edge-labeled graph.

Throughout this section, $C$ is a locally small category. For a small diagram $T$ in $C$ and an object $Y$ of $C$, the \textbf{test object}, a \textbf{cone} over $T$ from $Y$ is a family of morphisms $c_j\colon Y\to T(j)$, its \textbf{labels}, with $T(\alpha)\circ c_i=c_k$ for every arrow $\alpha\colon i\to k$. Precomposition makes the cones into a presheaf $\operatorname{Cone}(-,T)$ on $C$.

\begin{definition}[Yoneda sheaves]
\label{def:sheaves}\label{def:yoneda-splines}\label{rem:cone-presheaf}
Let $D\colon J\to C$ be a $J$-shaped diagram. Over a spline open $U\subseteq X_D$, the \textbf{Yoneda spline sheaf}, the \textbf{Yoneda vertex sheaf}, and the \textbf{Yoneda edge sheaf} take the values
\begin{align*}
\mathbb S_D(U)&=\operatorname{Cone}(-,X_D|_U),\\
\mathbb V_D(U)&=\operatorname{Cone}\bigl(-,(X_D(\tilde v))_{\tilde v\in\operatorname{Vert}(U)}\bigr),\\
\mathbb E_D(U)&=\operatorname{Cone}\bigl(-,(X_D(\tilde e))_{\tilde e\in\operatorname{Edge}(U)}\bigr),
\end{align*}
with restriction forgetting the labels outside the smaller open (viewing the vertex and edge families as discrete diagrams with no nonidentity arrows, so $\mathbb V_D(U)=\prod_{\tilde v}\operatorname{Hom}_C(-,X_D(\tilde v))$ and $\mathbb E_D(U)=\prod_{\tilde e}\operatorname{Hom}_C(-,X_D(\tilde e))$). The two \textbf{incidence maps} $d_\varphi,d_{\mathrm{id}}\colon\mathbb V_D\rightrightarrows\mathbb E_D$ send a labeling $c$ of the vertices of $U$ to $(\varphi_{\tilde e}\circ c_{\partial_1\tilde e})_{\tilde e}$ and $(c_{\partial_2\tilde e})_{\tilde e}$.
\end{definition}

The cone functor itself is standard; what is new is taking it open by open over the spline site, so that sections of $\mathbb S_D$ over a spline open $U$ are cones over $X_D|_U$. On each completed edge $\tilde e$ of $U$, a cone from a test object $Y$ is a commuting diagram
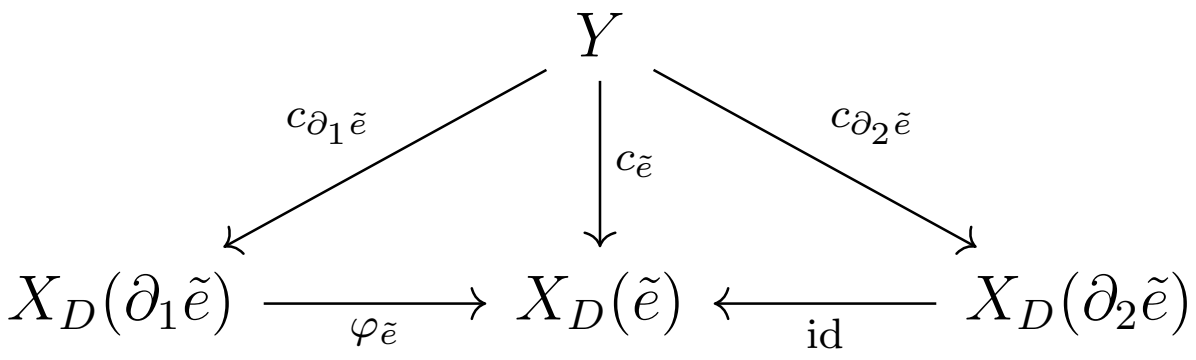
\[
\begin{tikzcd}[column sep=large,row sep=large]
& Y \arrow[dl,"c_{\partial_1\tilde e}"'] \arrow[d,"c_{\tilde e}"] \arrow[dr,"c_{\partial_2\tilde e}"] & \\
X_D(\partial_1\tilde e) \arrow[r,"\varphi_{\tilde e}"'] & X_D(\tilde e) & X_D(\partial_2\tilde e) \arrow[l,"\mathrm{id}"]
\end{tikzcd}
\]
The right triangle forces the edge label $c_{\tilde e}=c_{\partial_2\tilde e}$, so the cone condition reduces to $\varphi_{\tilde e}\circ c_{\partial_1\tilde e}=c_{\partial_2\tilde e}$---precisely agreement of the two incidence maps $d_\varphi$ and $d_{\mathrm{id}}$, making $\mathbb S_D$ their equalizer (Proposition~\ref{prop:incidence-maps}). For a spline-shaped diagram, the completion of an edge $e$ with endpoints $u=\partial_1e$ and $v=\partial_2e$ puts two such diagrams side by side over the shared vertex $e$:
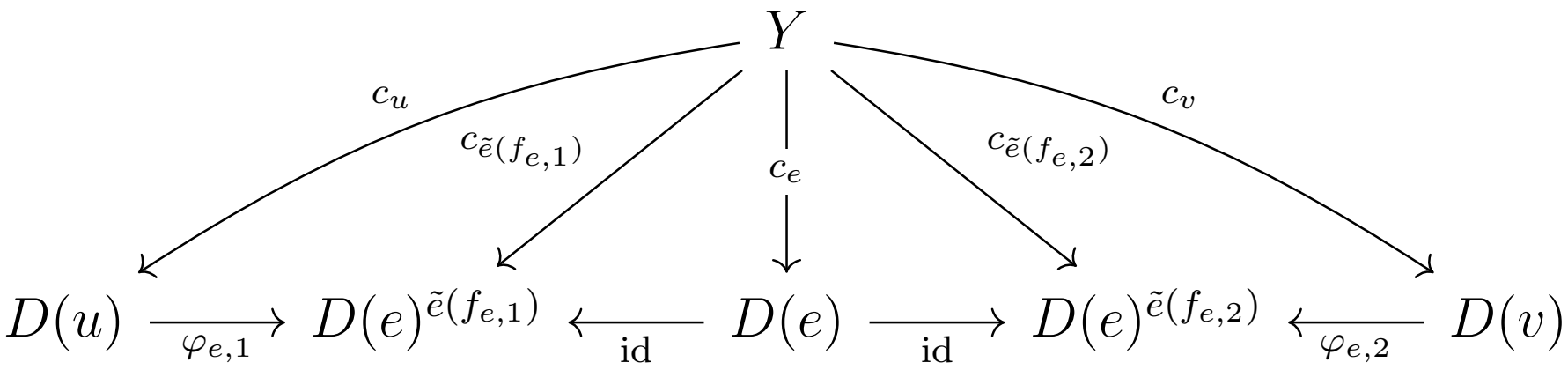
\[
\begin{tikzcd}[column sep=2.5em,row sep=3.6em]
&& Y \arrow[dll,bend right=12,"c_u"'] \arrow[dl,"c_{\tilde e(f_{e,1})}"'{pos=0.58}] \arrow[d,"c_e" description] \arrow[dr,"c_{\tilde e(f_{e,2})}"{pos=0.58}] \arrow[drr,bend left=12,"c_v"] && \\
D(u) \arrow[r,"\varphi_{e,1}"'] & D(e)^{\tilde e(f_{e,1})} & D(e) \arrow[l,"\mathrm{id}"] \arrow[r,"\mathrm{id}"'] & D(e)^{\tilde e(f_{e,2})} & D(v) \arrow[l,"\varphi_{e,2}"]
\end{tikzcd}
\]
Here the two inner triangles force $c_{\tilde e(f_{e,1})}=c_e=c_{\tilde e(f_{e,2})}$, while the outer triangles tie $\varphi_{e,1}\circ c_u$ and $\varphi_{e,2}\circ c_v$ to the shared label $c_e$.

Working in $\widehat C$, the category of presheaves of sets on $C$ (formed in a larger universe if $C$ is large), lets us build the Yoneda sheaves unconditionally, even when $C$ lacks limits or products. Write $h\colon C\to\widehat C$, $A\mapsto h_A=\operatorname{Hom}_C(-,A)$, for the Yoneda embedding. Unlike $C$, the presheaf category $\widehat C$ always has all small limits, computed pointwise at each test object~\cite[\href{https://stacks.math.columbia.edu/tag/00VB}{Tag~00VB}]{stacks-project}. Consequently, $\operatorname{Cone}(-,T)$ always exists as the limit of $h\circ T$ in $\widehat C$---and is representable precisely when $T$ has a limit in $C$~\cite[Definition~3.1.5]{riehlcontext}---and verifying the sheaf axiom in $\widehat C$ reduces to checking it for sets at each test object. Propositions~\ref{prop:incidence-maps} and~\ref{prop:representability} put this to work: $\mathbb S_D$, $\mathbb V_D$, and $\mathbb E_D$ are always sheaves in $\widehat C$, and whenever the relevant products and limits exist in $C$ they descend via representability to $C$-valued sheaves.

\begin{proposition}[The Yoneda sheaves]
\label{prop:incidence-maps}\label{lem:splines-are-cones}
Let $D\colon J\to C$ be a $J$-shaped diagram in a locally small category.
\begin{enumerate}[label=(\alph*)]
\item $\mathbb S_D$, $\mathbb V_D$, and $\mathbb E_D$ are sheaves on the spline site, the incidence maps are morphisms of sheaves, and on every spline open
\[
\mathbb S_D(U)\longrightarrow\mathbb V_D(U)
 \overset{d_\varphi}{\underset{d_{\mathrm{id}}}{\rightrightarrows}}\mathbb E_D(U)
\]
is an equalizer in $\widehat C$.
\item\label{rem:cone-presentation} $\mathbb S_D(X_D)\cong\operatorname{Cone}(-,D)$, by forgetting the labels at the completed edges and duplicate vertices, identifying the global sections with the cones over $D$.
\end{enumerate}
\end{proposition}
\begin{proof}
Fix a test object $Y$. Every vertex of a spline open, and every completed edge together with both of its ends, lies in some member of a cover. So labelings which agree on overlaps glue to a unique labeling, and the glued labeling is a cone whenever its restrictions are. This is the sheaf axiom for all three presheaves. The incidence maps agree on $c$ exactly when $\varphi_{\tilde e}\circ c_{\partial_1\tilde e}=c_{\partial_2\tilde e}$ on every completed edge, which is the cone condition over $X_D|_U$, and limits in $\widehat C$ are computed at each test object. This proves~(a). For~(b), by~(a) a cone over $X_D$ is determined by its labels on the objects of $J$ and the duplicate vertices (each completed edge label being forced to match its target vertex label); at a retained arrow its condition is $D(\alpha)\circ c_i=c_k$, and over an endomorphism $\alpha\colon i\to i$ with duplicate vertex $i'$ the conditions are $D(\alpha)\circ c_i=c_{i'}$ and $c_i=c_{i'}$, so forgetting the completed edge labels and $c_{i'}$ leaves exactly the cone conditions of $D$, one for each nonidentity arrow, as in the products-and-equalizers presentation of limits~\cite[Theorem~3.2.11]{riehlcontext}.
\end{proof}

\begin{proposition}[Representability]
\label{prop:representability}
Let $D\colon J\to C$ be a $J$-shaped diagram in a locally small category.
\begin{enumerate}[label=(\alph*)]
\item\label{cor:spline-equalizer} On a spline open $U$, the three sheaves are representable exactly when the corresponding products and limit exist in $C$; in particular, this holds on every open when $D$ is finite and $C$ has finite limits. When representable on every open, their representing objects form $C$-valued sheaves in the sense of~\cite[Chapter~0, (3.1.2)]{grothendieck1960ega}, the restriction and incidence maps are morphisms of $C$, and the spline sheaf is the equalizer in $C$ of the incidence maps, or, in a preadditive category, the kernel of $d_\varphi-d_{\mathrm{id}}$.
\item\label{lem:basic-opens} Locally, on every basic open, $\mathbb S_D$ is always representable in $C$ with no limit hypothesis: $\mathbb S_D(B(\tilde v))=h_{X_D(\tilde v)}$ and $\mathbb S_D(B(\tilde e))\cong h_{X_D(\partial_1\tilde e)}$, and under these identifications the two restriction maps from $B(\tilde e)$ to $B(\partial_1\tilde e)$ and $B(\partial_2\tilde e)$ are $h_{\mathrm{id}}$ and $h_{\varphi_{\tilde e}}$ (postcomposition with the identity and the incidence morphism $\varphi_{\tilde e}$ of Construction~\ref{con:completed-diagram}). Thus, on the standard cover $\mathfrak U_D$, the sheaf $\mathbb S_D$ exhibits the Yoneda image of the objects and incidence morphisms of $X_D$ (and hence of $D$).
\end{enumerate}
\end{proposition}
\begin{proof}
For~(a), $\mathbb S_D(U)$, $\mathbb V_D(U)$, and $\mathbb E_D(U)$ are the limits in $\widehat C$ of $h\circ(X_D|_U)$ and of the discrete diagrams $(h_{X_D(\tilde v)})_{\tilde v}$ and $(h_{X_D(\tilde e)})_{\tilde e}$, so each is representable on $U$ precisely when the corresponding limit or product exists in $C$. When they are representable on every open, the remaining assertions follow from Proposition~\ref{prop:incidence-maps}(a) because $h$ is fully faithful and preserves and reflects limits~\cite[Theorem~3.5.5]{riehlcontext}. For~(b), a cone over $B(\tilde v)$ from $Y$ is simply a morphism $Y\to X_D(\tilde v)$, so $\mathbb S_D(B(\tilde v))=h_{X_D(\tilde v)}$. Over $B(\tilde e)$, since $\partial_1\tilde e\ne\partial_2\tilde e$, every cone from $Y$ has the form $(a,\varphi_{\tilde e}\circ a,\varphi_{\tilde e}\circ a)$ for a unique morphism $a\colon Y\to X_D(\partial_1\tilde e)$; forgetting the last two components gives a natural isomorphism $\mathbb S_D(B(\tilde e))\cong h_{X_D(\partial_1\tilde e)}$, under which restricting to $B(\partial_1\tilde e)$ and $B(\partial_2\tilde e)$ acts as postcomposition with $\mathrm{id}$ and $\varphi_{\tilde e}$, i.e., $h_{\mathrm{id}}$ and $h_{\varphi_{\tilde e}}$. Since every object and nonidentity arrow of $D$ appears among the vertices and incidence morphisms of $X_D$, the basic values and restrictions of $\mathbb S_D$ exhibit their Yoneda images.
\end{proof}

When the Yoneda sheaves are representable on every open, we identify them with their sheaves of representing objects, so $\mathbb S_D(U)$, $\mathbb V_D(U)$, and $\mathbb E_D(U)$ also denote objects of $C$, and $\mathbb S_D(X_D)=\varprojlim D$ is the limit of the diagram. As a convenient abuse of notation, whenever a subdiagram $D'=D|_{J'}$ on a subcategory $J'\subseteq J$---in particular $D$ itself---is written as the argument of a sheaf on the spline site of $D$, it denotes the corresponding spline open $X_{D'}\subseteq X_D$; thus $\mathbb S_D(D)=\mathbb S_D(X_D)$, $\mathbb V_D(D)=\mathbb V_D(X_D)$, and $\mathbb E_D(D)=\mathbb E_D(X_D)$ denote their global sections.

By Proposition~\ref{prop:incidence-maps}\ref{rem:cone-presentation},
the global sections of the Yoneda spline sheaf at a test object $P$
identify naturally with the cones from $P$ over $D$. When the underlying-set functor is represented
by $P$, morphisms from $P$ to each diagram object correspond naturally to its
elements. For example, one can take a singleton for sets, $R$ for $R$-modules,
$\mathbb Z[x]$ for rings, and $R[x]$ for $R$-algebras. The following
corollary describes the element labelings that correspond to cones and the
algebraic operations they inherit.

\begin{corollary}[Elements and operations]
\label{cor:element-labelings}
Let $D\colon J\to C$ be a $J$-shaped diagram.
\begin{enumerate}[label=(\alph*)]
\item Suppose the objects of $C$ have underlying sets of elements, compatibly with composition, and an object $P$ represents them: the elements of $X$ correspond to the morphisms $P\to X$, naturally in $X$. Then the cones from $P$ correspond to the labelings $(s_j)_j$ of the objects of $J$ by elements with $D(\alpha)(s_i)=s_k$ for every arrow. If $D$ is spline-shaped, such a labeling is determined by its labels at the vertex objects, and these are the labelings $(s_v)_v$ with $\varphi_{e,1}(s_{\partial_1e})=\varphi_{e,2}(s_{\partial_2e})$ for every edge. If $D$ has a limit $L$, its projections identify the elements of $L$ with these labelings.
\item\label{prop:yoneda-operations} Let $Y$ be a test object, and suppose each $\operatorname{Hom}_C(Y,D(j))$ carries an algebraic structure of a fixed type, such as an abelian group, module, ring, or algebra, and composing with each $D(\alpha)$ is a homomorphism. Then the cones from $Y$ form a substructure of $\prod_j\operatorname{Hom}_C(Y,D(j))$, with the operations taken vertex by vertex.
\end{enumerate}
\end{corollary}
\begin{proof}
(a) The first assertion is the naturality of the correspondence between elements and morphisms from $P$. In a spline-shaped diagram the only nonidentity arrows are the incidence morphisms, so for any test object $Y$ the label $c_e$ of a cone at an edge object $e$ is forced to be both $\varphi_{e,1}\circ c_{\partial_1e}$ and $\varphi_{e,2}\circ c_{\partial_2e}$, and it exists exactly when these agree. When $D$ has a limit $L$ with cone projections $\pi_j\colon L\to D(j)$, the universal property $h_L\cong\operatorname{Cone}(-,D)$ identifies each morphism $f\colon Y\to L$ with its cone of labels $(\pi_j\circ f)_j$; in particular, the cone projections $(\pi_j)_j$ are jointly monic, and in a spline-shaped diagram the vertex projections $(\pi_v)_v$ are already jointly monic since each edge component $\pi_e\circ f$ is forced by the vertex components. Taking $Y=P$ identifies the elements of $L$ with these element labelings. (b) Equip $\prod_j\operatorname{Hom}_C(Y,D(j))$ and $\prod_{\alpha\colon i\to k}\operatorname{Hom}_C(Y,D(k))$ (indexed by the nonidentity arrows of $J$) with the componentwise algebraic structure. The two maps $\prod_j\operatorname{Hom}_C(Y,D(j))\rightrightarrows\prod_\alpha\operatorname{Hom}_C(Y,D(k))$ sending $(c_j)_j$ to $(D(\alpha)\circ c_i)_\alpha$ and to $(c_k)_\alpha$ are both homomorphisms, since coordinate projections and postcomposition with each $D(\alpha)$ are homomorphisms. The cones from $Y$ are precisely the tuples on which these two homomorphisms agree, and the equalizer of two homomorphisms is closed under all operations, hence forms a substructure.
\end{proof}

For $R$-modules, taking $P=R$ via $\operatorname{Hom}_R(R,M)\cong M$ specializes Corollary~\ref{cor:element-labelings} immediately: on a spline-shaped diagram (in particular, for extending generalized splines), part~(a) identifies splines with vertex element labelings $(s_v)_v$ satisfying $\varphi_{e,1}(s_{\partial_1e})=\varphi_{e,2}(s_{\partial_2e})$, while part~(b) supplies the vertexwise $R$-module operations. In the special case of generalized splines on an edge-labeled graph $G$, this becomes $s_u\equiv s_v\pmod{I_e}$ at every edge $e=uv$, and since the quotient maps $R\to R/I_e$ are ring homomorphisms, part~(b) also recovers the ring structure of $R_G$ under vertexwise multiplication. In later sections we use this correspondence freely to write cones from $R$ as element labelings.

\section{The homological structure of spline, vertex, and edge sheaves}\label{sec:homological-structure}
The previous sections worked entirely at the level of categories, with spline-shaped diagrams as the guiding example. We now move to finite $J$-shaped diagrams $D$ in an abelian category $\mathcal A$; finite means that $J$ has finitely many objects and arrows. Since $\mathcal A$ has finite limits, the Yoneda sheaves $\mathbb S_D$, $\mathbb V_D$, and $\mathbb E_D$ of such a diagram are representable, so by Proposition~\ref{prop:representability}\ref{cor:spline-equalizer} they are $\mathcal A$-valued sheaves, which we call simply the spline, vertex, and edge sheaves, and we compute their cohomology in $\mathcal A$.

In this section we prove Theorem~A and put its sequence to work. We first show that the incidence maps give a short exact sequence of sheaves and compute its cohomology from global sections. Reducing at the duplicate endomorphism vertices and edge objects then compares the resulting unreduced complex with the conventional one, and identifies $H^1$ with the failed cosplines of the potential and copotential sequences. The section ends with two ways to compute $H^1$: a single Leray cover, and gluing at a vertex.

\subsection{The canonical sequence and spline cohomology}

We begin with the exact sequence promised in the introduction. The incidence maps of Definition~\ref{def:sheaves} are now morphisms of $\mathcal A$-valued sheaves, and their difference $d=d_\varphi-d_{\mathrm{id}}$ has kernel $\mathbb S_D$ (Proposition~\ref{prop:representability}\ref{cor:spline-equalizer}). What remains is to show that $d$ is an epimorphism of sheaves, and this is where the incidence completion is used.

\begin{theorem}[The canonical sequence of sheaves]
\label{thm:sheaf-sequence}
Let $D$ be a finite $J$-shaped diagram in an abelian
category $\mathcal A$. The difference
$d=d_\varphi-d_{\mathrm{id}}$ of the incidence maps of
Definition~\ref{def:sheaves} gives a short exact sequence of
sheaves
\[
0\longrightarrow\mathbb S_D\longrightarrow\mathbb V_D
 \xrightarrow{d}\mathbb E_D\longrightarrow0.
\]
\end{theorem}
\begin{proof}
By Proposition~\ref{prop:representability}\ref{cor:spline-equalizer}, $d$ is a morphism of
sheaves with kernel $\mathbb S_D$.

On a vertex open $B(\tilde v)$ the edge sheaf is zero. Let $\tilde e$ be a
completed edge. Its completed vertices $\partial_1\tilde e$ and
$\partial_2\tilde e$ are distinct, including when $\tilde e$ lies over an
endomorphism. On $B(\tilde e)$ the incidence maps are $\varphi_{\tilde e}$
and the identity, so the map on sections is
\[
d_{B(\tilde e)}=(\varphi_{\tilde e}\ \ -\mathrm{id})\colon
X_D(\partial_1\tilde e)\oplus X_D(\partial_2\tilde e)\longrightarrow X_D(\tilde e).
\]
It has the section $\binom{0}{-\mathrm{id}}$, hence is a split
epimorphism in $\mathcal A$. The basic opens cover every spline open,
so $d$ is an epimorphism of sheaves.
\end{proof}

Because Construction~\ref{con:completed-diagram} equips every completed edge with
distinct endpoints and an identity leg, the difference map $d$ is an epimorphism
locally (on every basic open) for every finite diagram---even when its indexing
category contains nonidentity endomorphisms---passing the second test of
Section~\ref{sec:spline-diagrams}.

Our next goal is to analyze the cohomology of spline, vertex, and edge sheaves. We start with the vertex and edge sheaves, showing that they are equivalent to flasque sheaves on a topological space. To this end, we construct an incidence topology over which the spline, vertex, and edge sheaves appear as conventional $\mathcal A$-valued sheaves on a topological space.

\begin{proposition}[The incidence topology]
\label{prop:topology}
Regard $X_D$ as the finite set of its vertex and edge objects. A subset
$U\subseteq X_D$ is open when it contains both incident vertices of
every edge object it contains. This defines the incidence topology,
whose opens and covers are exactly those of the spline site.
The basic opens $B(\tilde v)$ and $B(\tilde e)$ of the standard cover $\mathfrak U_D$
form a basis, now viewed as subsets:
\[
B(\tilde v)=\{\tilde v\},\qquad B(\tilde e)=\{\partial_1\tilde e,\tilde e,\partial_2\tilde e\}.
\]
\end{proposition}
\begin{proof}
Order $X_D$ by placing each edge object above its two incident vertex
objects. This is the face poset of the labeled graph of $X_D$, which for a
spline-shaped $D$ is the subdivision of the labeled graph of $D$. The open sets are down-closed
subsets, so the incidence topology is the Alexandrov topology of that poset. Each open subset
determines a unique subspline diagram by retaining the incidence
morphisms of its edge objects.
The opens $B(\tilde v)$ and $B(\tilde e)$ contained in it cover it, so they form a
basis. A family covers precisely when its union contains every object;
the incidence morphisms are then covered as well. This is the covering
rule of Definition~\ref{def:site}. Since $X_D$ is finite, every open
cover has a finite subcover, so finite covers generate the same
Grothendieck topology.
\end{proof}

For the triangle spline-shaped diagram of Section~\ref{sec:spline-diagrams}
(whose $3$ vertices and $3$ edges give $6$ objects and $6$ incidence arrows),
the incidence space $X_D$ has $12$ points---the $6$ vertex objects (black
dots) alternating around a hexagon, and the $6$ completed edge objects (gray
dots) on its sides, with the incidence morphisms omitted. Writing $f_{uv,1}$
and $f_{uv,2}$ for the two incidence arrows of $e_{uv}$ (and similarly on the
other two edges), the six completed edge objects are
$\tilde e(f_{uv,1}),\dots,\tilde e(f_{wu,2})$:
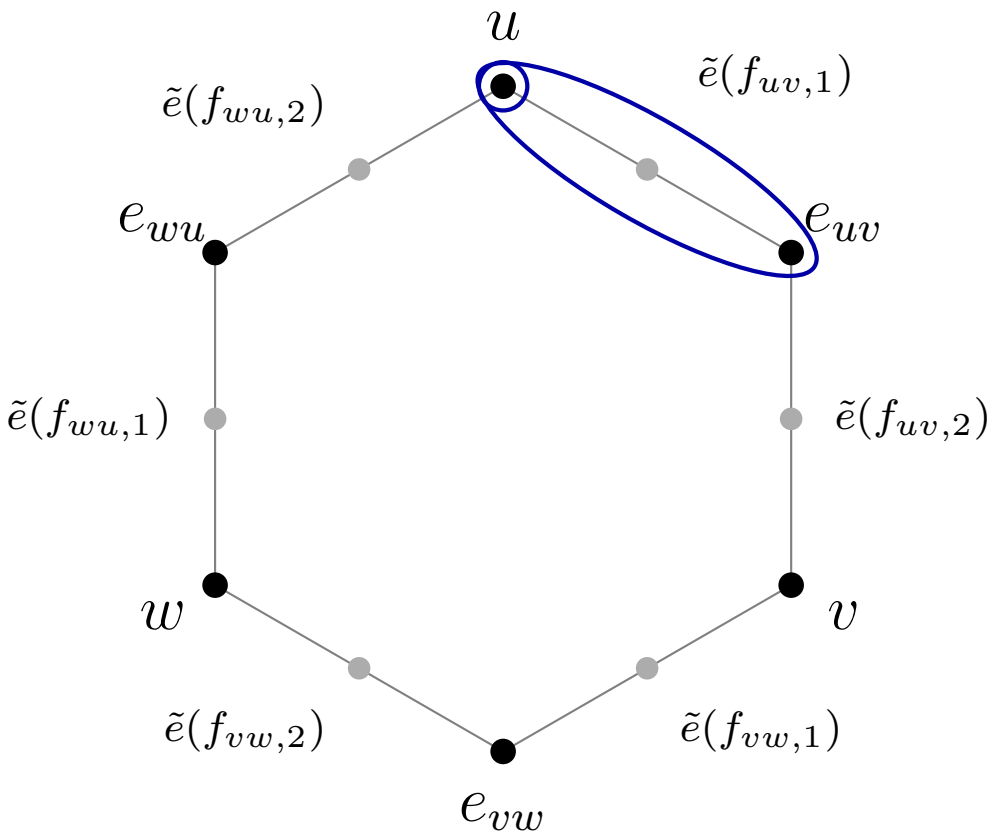
\[
\begin{tikzpicture}[scale=1.0,
 obj/.style={circle,fill=black,inner sep=1.7pt},
 edgeobj/.style={circle,fill=gray!65,inner sep=1.5pt}]
 \coordinate (u) at (90:2.2);
 \coordinate (uv) at (30:2.2);
 \coordinate (v) at (-30:2.2);
 \coordinate (vw) at (-90:2.2);
 \coordinate (w) at (210:2.2);
 \coordinate (wu) at (150:2.2);
 \draw[gray] (u)--(uv)--(v)--(vw)--(w)--(wu)--cycle;
 \foreach \p/\a/\lab in
   {u/90/u,uv/30/e_{uv},v/-30/v,vw/-90/e_{vw},w/210/w,wu/150/e_{wu}} {
   \node[obj] at (\p) {};
   \node at (\a:2.60) {$\lab$};
 }
 \foreach \a in {60,0,-60,-120,180,120} {
   \node[edgeobj] at (\a:1.905) {};
 }
 \node[font=\scriptsize,anchor=south west] at (60:2.28) {$\tilde e(f_{uv,1})$};
 \node[font=\scriptsize,anchor=west]       at (0:2.05)  {$\tilde e(f_{uv,2})$};
 \node[font=\scriptsize,anchor=north west] at (-60:2.05){$\tilde e(f_{vw,1})$};
 \node[font=\scriptsize,anchor=north east] at (-120:2.05){$\tilde e(f_{vw,2})$};
 \node[font=\scriptsize,anchor=east]       at (180:2.05){$\tilde e(f_{wu,1})$};
 \node[font=\scriptsize,anchor=south east] at (120:2.05){$\tilde e(f_{wu,2})$};
 \draw[blue!65!black,thick,rotate around={-30:(60:1.905)}]
   (60:1.905) ellipse [x radius=1.28,y radius=0.34];
 \draw[blue!65!black,thick] (u) circle [radius=0.16];
\end{tikzpicture}
\]
The ellipse marks the basic open $B(\tilde e(f_{uv,1}))=\{u,\tilde e(f_{uv,1}),e_{uv}\}$ and the
small circle marks $B(u)=\{u\}$; in the incidence topology, every completed
edge point on a side must be accompanied by its two incident vertex points.

It may be tempting to discard the site structure in favor of the topology. However, the spline, vertex, and edge sheaves would still smuggle in the projections of the completed spline-shaped diagram: for example, on a completed edge open $B(\tilde e(f_{e,i}))$, the restriction map of the spline sheaf $\mathbb S_D$ to the shared vertex $B(e)$ is the original incidence morphism $\varphi_{e,i}$ (Proposition~\ref{prop:representability}\ref{lem:basic-opens}). This harkens back to Grothendieck's observation that ``what really counts in a topological space is neither its `points' nor its subsets of points, nor the proximity relations between them, rather it is the sheaves on that space, and the category that they produce''~\cite[Promenade, \S13; trans.\ R.~Lisker]{grothendieck1986recoltes}. In practice, each perspective earns its keep: the site captures the categorical construction of the sheaves directly from the diagram, while the incidence topology makes standard tools for sheaves on topological spaces immediately available. We now use the topological view to compute the cohomology of the vertex and edge sheaves.

Because an arbitrary abelian category $\mathcal A$ need not have enough injectives, we first note why sheaf cohomology exists on $X_D$. An $\mathcal A$-valued sheaf on a spline open $U\subseteq X_D$ is equivalently a diagram on the basic opens contained in $U$, with arrows given by restriction, and its sections over $U$ are the limit of this diagram~\cite[Theorem~4.2.10 and Definition~4.2.12]{curry2014sheaves} (stated there for complete and cocomplete targets; only finite limits occur here). Since the poset of basic opens is finite and finite products are exact in every abelian category, sheaf cohomology $H^i(U,-)$ exists---and commutes with exact functors---by~\cite[Lemma~A.3.2]{neeman2001triangulated} (applied with $\alpha=\aleph_0$), agreeing with ordinary sheaf cohomology whenever $\mathcal A$ has enough injectives. To import standard module-sheaf theorems and write elementwise diagram chases without adding any hypothesis on $\mathcal A$, we reduce our finite constructions to a module category via the following proposition.

\begin{proposition}[Reduction to modules]
\label{prop:module-embedding}
Let $D\colon J\to\mathcal A$ be a finite $J$-shaped diagram in an abelian category $\mathcal A$. There exist a small full abelian subcategory $\mathcal A_0\subseteq\mathcal A$ (with exact inclusion) containing $D$, a ring $S$, and a fully faithful exact embedding $F\colon\mathcal A_0\to\operatorname{Mod}_S$ into left $S$-modules. Applied sectionwise, $F$ sends $\mathbb S_D$, $\mathbb V_D$, and $\mathbb E_D$ to sheaves of $S$-modules, commutes with sheaf cohomology $H^i(U,-)$ and with \v{C}ech complexes of finite covers in $X_D$, and reflects zero objects, exactness, and isomorphisms.
\end{proposition}
\begin{proof}
Iteratively close the finitely many objects of $D$ (and a zero object) under finite direct sums, kernels, and cokernels to form a small full abelian subcategory $\mathcal A_0\subseteq\mathcal A$ with exact inclusion. Because $X_D$ is finite, all sections of $\mathbb S_D$, $\mathbb V_D$, and $\mathbb E_D$ are finite limits, that is, kernels of maps between finite direct sums; their \v{C}ech complexes for finite covers and their cohomology complexes of~\cite[Lemma~A.3.2]{neeman2001triangulated} have a finite direct sum of these in each degree. So all of them remain in $\mathcal A_0$. By the Freyd--Mitchell embedding theorem~\cite[Chapter~VI, Theorem~7.2]{mitchell1965theory}, $\mathcal A_0$ admits a fully faithful exact embedding $F\colon\mathcal A_0\to\operatorname{Mod}_S$. Since $F$ is exact, it preserves finite limits (hence sheaves on $X_D$) and commutes with $H^i(U,-)$ (by~\cite[Lemma~A.3.2]{neeman2001triangulated}) and with these \v{C}ech complexes; being faithful and exact, it reflects zero objects, exactness, and isomorphisms.
\end{proof}

Throughout this section we therefore apply module-sheaf results on $X_D$ and write finite diagram chases in element notation freely.

\begin{lemma}[Acyclicity of the vertex and edge sheaves]
\label{prop:flasque}
Let $D$ be a finite $J$-shaped diagram in an abelian
category $\mathcal A$. For every spline open $U\subseteq X_D$ and every
$j>0$,
\[
H^j(U,\mathbb V_D)=H^j(U,\mathbb E_D)=0.
\]
\end{lemma}
\begin{proof}
By Proposition~\ref{prop:module-embedding}, it suffices to prove the vanishing
after applying the exact embedding $F\colon\mathcal A_0\to\operatorname{Mod}_S$,
since $F$ commutes with $H^j(U,-)$ and reflects zero objects. Because $F$
preserves finite products, restriction on $F\circ\mathbb V_D$ and
$F\circ\mathbb E_D$ from a spline open $W$ to $U\subseteq W$ simply forgets
the coordinates outside $U$; any section over $U$ therefore lifts to $W$ by
padding the remaining coordinates with zeros. Thus both sheaves---and their
restrictions to any spline open---are flasque, so their positive cohomology
vanishes by~\cite[\href{https://stacks.math.columbia.edu/tag/09SY}{Tag~09SY}]{stacks-project}.
\end{proof}

We can now turn our attention to the spline sheaf itself. Since the vertex and edge sheaves are acyclic, the cohomology sequence of Theorem~\ref{thm:sheaf-sequence} ends with $H^1$ of the spline sheaf.

\begin{theorem}[Cohomology of the spline sheaf]
\label{thm:cohomology}
Let $D$ be a finite $J$-shaped diagram in an abelian category. Write
$H^i(D)=H^i(D,\mathbb S_D)=H^i(X_D,\mathbb S_D)$ and $\delta_D=d_{X_D}$
(with the subdiagram convention $\mathbb V_D(D)=\mathbb V_D(X_D)$ and
$\mathbb E_D(D)=\mathbb E_D(X_D)$). Taking global sections in
Theorem~\ref{thm:sheaf-sequence} gives an exact sequence
\[
0\longrightarrow \mathbb S_D(D)\longrightarrow\mathbb V_D(D)
\xrightarrow{\delta_D}\mathbb E_D(D)\longrightarrow H^1(D)\longrightarrow0,
\]
and $H^i(D)=0$ for $i>1$. Here $\mathbb S_D(D)$ is the limit of $D$.
\end{theorem}
\begin{proof}
Apply global sections to Theorem~\ref{thm:sheaf-sequence}.
Lemma~\ref{prop:flasque} makes both the vertex and edge sheaves acyclic,
giving the displayed sequence and vanishing in degrees greater than one.
By Propositions~\ref{prop:incidence-maps}\ref{rem:cone-presentation}
and~\ref{prop:representability}\ref{cor:spline-equalizer}, $\mathbb S_D(D)=\mathbb S_D(X_D)$ is the
limit of $D$.
\end{proof}

\begin{remark}[Spline cohomology versus derived limits over $J$]
\label{rem:composition}
Although $H^0(D)=\mathbb S_D(D)\cong\varprojlim_J D$, the two theories derive
limit functors over different indexing categories: spline sheaf cohomology
$H^i(D)=H^i(X_D,\mathbb S_D)$ derives the limit functor over the poset of basic
opens of $X_D$ (applied to the sheaf $\mathbb S_D$), whereas
$\varprojlim_J^i D$ derives the limit functor over $J$ itself (applied to $D$).
Because these functors operate on different diagram categories, their higher
derived functors need not agree even when their degree-zero limits are
isomorphic.

For a concrete example in $\operatorname{Vect}_k$ (vector spaces over a field
$k$) that also illustrates Theorem~\ref{thm:cohomology} in action, take the
$J$-shaped diagram $D$ consisting of three copies of $k$ joined by identity
maps $\alpha\colon k_0\to k_1$, $\beta\colon k_1\to k_2$, and their composite
$\beta\alpha\colon k_0\to k_2$ (the shape of Example~\ref{ex:chain-gluing},
drawn there as a gluing), together with its completed diagram $X_D$:
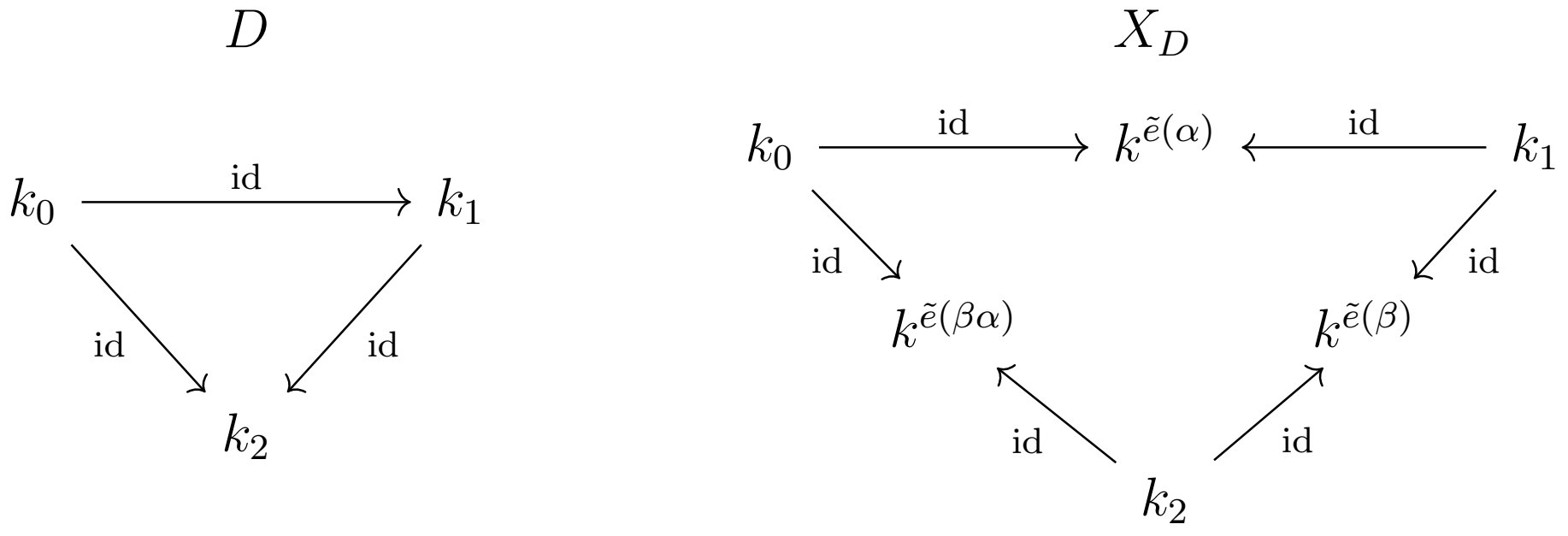
\begin{diagrampair}
\begin{minipage}{115.3pt}\centering\offinterlineskip
$D$\strut\\[6pt]
\begin{tikzcd}[column sep=2.2em,row sep=2.8em]
k_0 \arrow[rr,"\mathrm{id}"] \arrow[dr,"\mathrm{id}"'] && k_1 \arrow[dl,"\mathrm{id}"] \\
& k_2 &
\end{tikzcd}\rule[-49.5pt]{0pt}{98.9pt}
\end{minipage}\hspace{47.0pt}%
\begin{minipage}{189.7pt}\centering\offinterlineskip
$X_D$\strut\\[6pt]
\begin{tikzcd}[column sep=0.9em,row sep=1.7em]
k_0 \arrow[rr,"\mathrm{id}"] \arrow[dr,"\mathrm{id}"'] && k^{\tilde e(\alpha)} && k_1 \arrow[ll,"\mathrm{id}"'] \arrow[dl,"\mathrm{id}"] \\
& k^{\tilde e(\beta\alpha)} && k^{\tilde e(\beta)} & \\
&& k_2 \arrow[ul,"\mathrm{id}"] \arrow[ur,"\mathrm{id}"'] &&
\end{tikzcd}\rule[-49.5pt]{0pt}{98.9pt}
\end{minipage}
\end{diagrampair}
Reading off the discrete diagrams of vertices and completed edges of $X_D$
gives $\mathbb V_D(D)=k_0\oplus k_1\oplus k_2\cong k^3$ (unconstrained vertex
labels $(a,b,c)$) and
$\mathbb E_D(D)=k^{\tilde e(\alpha)}\oplus k^{\tilde e(\beta)}\oplus k^{\tilde e(\beta\alpha)}\cong k^3$,
with global differential
\[
\delta_D\colon k^3\longrightarrow k^3,\qquad
(a,b,c)\longmapsto(a-b,\,b-c,\,a-c).
\]
By Theorem~\ref{thm:cohomology},
$\mathbb S_D(D)=\ker\delta_D=\{(a,b,c):a=b=c\}\cong k$, while
$\im\delta_D$ is the plane $\{(x,y,z)\in k^3:x+y=z\}$ (since
$(x+y,y,0)\mapsto(x,y,x+y)$), leaving $H^1(D)=\coker\delta_D\cong k\ne0$. By contrast, for any diagram $V=(V_0\to V_1\to V_2)$ of the same shape (with
composite $V_0\to V_2$), a cone is uniquely determined by its component at the
leftmost object $V_0$, so $\varprojlim_J$ is naturally isomorphic to evaluation
at $V_0$. Applying $\varprojlim_J$ to a short exact sequence of diagrams
$0\to V'\to V\to V''\to 0$ therefore produces $0\to V'_0\to V_0\to V''_0\to 0$,
which is exact because exactness in the diagram category is objectwise. Thus
$\varprojlim_J$ is exact, and hence $\varprojlim_J^1 D=0$.
\end{remark}

Returning to Theorem~\ref{thm:cohomology}, $\mathbb V_D\xrightarrow{d}\mathbb E_D$ is an acyclic resolution of $\mathbb S_D$, so $H^\bullet(D)$ is the cohomology of the two-term cochain complex
\[
0\longrightarrow\mathbb V_D(D)\xrightarrow{\delta_D}\mathbb E_D(D)\longrightarrow0
\]
concentrated in degrees $0$ and $1$. We call this the \textbf{unreduced complex} of $D$, because it is built on the completed diagram $X_D$ and retains auxiliary copies of edge objects and duplicate endomorphism vertices that we remove in the next subsection.

\subsection{The reduced complex and failed cosplines}

Fix a finite $J$-shaped diagram $D\colon J\to\mathcal A$ in an abelian
category. Strictly speaking, the global-sections sequence
$0\to\mathbb S_D(D)\to\mathbb V_D(D)\xrightarrow{\delta_D}\mathbb E_D(D)$ of
Theorem~\ref{thm:cohomology} is not the conventional sequence $0\to S\to V\to E$
on the nose: viewed as the two-term cochain complex
$0\to\mathbb V_D(D)\xrightarrow{\delta_D}\mathbb E_D(D)\to0$, it carries
redundant summands introduced by the cone formalism and the incidence
completion~$X_D$ that genuinely enlarge both terms. Homologically, however,
those summands are inert: the unreduced complex splits as the direct sum of a
smaller \emph{reduced complex}
$\reduced{\mathbb V_D(D)}\xrightarrow{\rho_D}\reduced{\mathbb E_D(D)}$ and a
\emph{contractible} direct summand $K\xrightarrow{-\mathrm{id}_K}K$ whose
differential is an isomorphism,
\[
\begin{tikzcd}[column sep=2.8em]
0 \arrow[r]
  & {\begin{gathered}\ker\rho_D\\[-3pt]\oplus\\[-3pt]0\end{gathered}} \arrow[r]
  & {\begin{gathered}\reduced{\mathbb V_D(D)}\\[-3pt]\oplus\\[-3pt]K\end{gathered}}
      \arrow[r,"{\substack{\rho_D\\[1pt]\oplus\\[1pt]-\mathrm{id}_K}}"]
  & {\begin{gathered}\reduced{\mathbb E_D(D)}\\[-3pt]\oplus\\[-3pt]K\end{gathered}} \arrow[r]
  & {\begin{gathered}\coker\rho_D\\[-3pt]\oplus\\[-3pt]0\end{gathered}} \arrow[r]
  & 0
\end{tikzcd}
\]
so the extra copy of~$K$ in the vertex term maps onto and cancels the extra
copy in the edge term, leaving both the kernel and the cokernel unchanged. The
spline site and its Yoneda
sheaves therefore recover the conventional constructions of spline theory
\emph{up to quasi-isomorphism}, while extending them to arbitrary finite
$J$-shaped diagrams that have no pre-existing sequence $0\to S\to V\to E$
on~$D$.

To see concretely where these redundant summands come from and how they cancel,
consider a single nonloop spline edge
$D(u)\xrightarrow{\varphi_{e,1}}D(e)\xleftarrow{\varphi_{e,2}}D(v)$ inside~$D$,
denoted $D_e$. Over~$D_e$ itself, a cone from a test object~$Y$ (and hence an
element of $\varprojlim D_e$) is technically a \emph{triple} $(c_u,c_e,c_v)$:
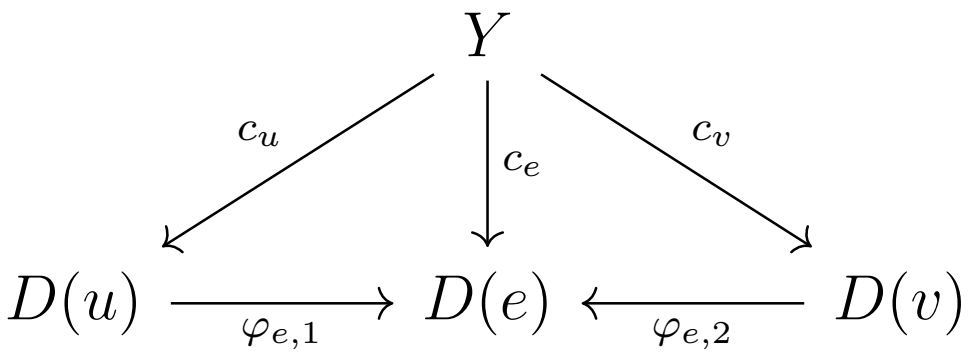
\[
\begin{tikzcd}[column sep=large,row sep=large]
 & Y \arrow[dl,"c_u"'] \arrow[d,"c_e"] \arrow[dr,"c_v"] & \\
 D(u) \arrow[r,"\varphi_{e,1}"'] & D(e) & D(v) \arrow[l,"\varphi_{e,2}"]
\end{tikzcd}
\]
satisfying $\varphi_{e,1}\circ c_u=c_e=\varphi_{e,2}\circ c_v$. The middle leg
$c_e\colon Y\to D(e)$ is redundant because either incoming arrow forces it,
whereas summing only over the vertex objects $\{u,v\}$ and only over the edge
object $\{e\}$ of~$D_e$ gives $D(u)\oplus D(v)$ and $D(e)$ with no extra copy.
On the sink-star open $U_e=B(\tilde e(f_{e,1}))\cup B(\tilde e(f_{e,2}))\subseteq X_D$
(Construction~\ref{con:completed-diagram}), however, the target~$e$ becomes a
\emph{vertex} of~$U_e$ emitting two identity arrows into the two completed
edges $\tilde e(f_{e,1})$ and $\tilde e(f_{e,2})$:
\[
D(u)\xrightarrow{\;\varphi_{e,1}\;}D(e)^{\tilde e(f_{e,1})}
 \xleftarrow{\;\mathrm{id}\;}D(e)
 \xrightarrow{\;\mathrm{id}\;}D(e)^{\tilde e(f_{e,2})}
 \xleftarrow{\;\varphi_{e,2}\;}D(v).
\]
Because $\mathbb V_D(U_e)$ and $\mathbb E_D(U_e)$ sum over the vertices and
edges of~$U_e$ rather than of~$D_e$, upstairs on~$X_D$ we carry triples
$(a_u,a_v,t_e)$ and pairs $(z_1,z_2)$, reducing downstairs to the expected
vertex and edge sums of~$D_e$:
\[
\begin{tikzcd}[column sep=huge,row sep=large]
D(u)\oplus D(v)\oplus D(e)
  \arrow[r,"d_{U_e}"]
  \arrow[d,two heads,"r_{U_e,0}"']
& D(e)\oplus D(e)
  \arrow[d,two heads,"r_{U_e,1}"] \\
D(u)\oplus D(v)
  \arrow[r,dashed,"\rho_{U_e}"']
& D(e)
\end{tikzcd}
\]
Here $d_{U_e}(a_u,a_v,t_e)=\bigl(\varphi_{e,1}(a_u)-t_e,\,\varphi_{e,2}(a_v)-t_e\bigr)$,
while $r_{U_e,0}(a_u,a_v,t_e)=(a_u,a_v)$ and $r_{U_e,1}(z_1,z_2)=z_1-z_2$.
Subtracting the two discrepancies cancels the auxiliary sink label~$t_e$:
\[
r_{U_e,1}\bigl(d_{U_e}(a_u,a_v,t_e)\bigr)
  = \bigl(\varphi_{e,1}(a_u)-t_e\bigr)-\bigl(\varphi_{e,2}(a_v)-t_e\bigr)
  = \varphi_{e,1}(a_u)-\varphi_{e,2}(a_v),
\]
uniquely inducing $\rho_{U_e}(a_u,a_v)=\varphi_{e,1}(a_u)-\varphi_{e,2}(a_v)$
and splitting off the contractible summand $D(e)\xrightarrow{-\mathrm{id}}D(e)$.
To perform this elimination locally on~$X_D$, we simply keep all completed
edges meeting a sink (and likewise both edges over a nonidentity endomorphism)
together in a single open.

Recall from Section~\ref{sec:spline-diagrams} that $\operatorname{Edge}(J)$
consists of the sinks of~$J$ (objects receiving at least one nonidentity arrow
and emitting none) and
$\operatorname{Vert}(J)=\operatorname{Ob} J\setminus\operatorname{Edge}(J)$
consists of all remaining objects. We now cover $X_D$ by a finite
\emph{reduction cover} $\mathcal U$ of four open types whose distinct overlaps
lie in $\operatorname{Vert}(J)$ (Definition~\ref{def:reduced-complex}). On each
open $U\in\mathcal U$, we compare the upstairs complex
$\mathcal C(U)=\bigl(\mathbb V_D(U)\xrightarrow{d_U}\mathbb E_D(U)\bigr)$ with
smaller downstairs objects $\reduced{\mathbb V}_D(U)$ and
$\reduced{\mathbb E}_D(U)$ via vertical epimorphisms $r_U=(r_{U,0},r_{U,1})$,
show that $d_U$ uniquely induces a downstairs differential $\rho_U$:
\[
\begin{tikzcd}[column sep=huge,row sep=large]
\mathbb V_D(U) \arrow[r,"d_U"] \arrow[d,two heads,"r_{U,0}"']
  & \mathbb E_D(U) \arrow[d,two heads,"r_{U,1}"] \\
\reduced{\mathbb V}_D(U) \arrow[r,dashed,"\exists!\,\rho_U"']
  & \reduced{\mathbb E}_D(U)
\end{tikzcd}
\]
and construct a \emph{section} $\sigma_U$ of $r_U$---a morphism of complexes
going back up with $r_U\circ\sigma_U=\mathrm{id}$---splitting off the
contractible kernel $\mathcal K(U):=\ker r_U$. Because every completed edge, sink, and duplicate
vertex belongs to a unique $U\in\mathcal U$, these local pieces assemble
directly into the global reduced complex (Lemma~\ref{lem:reduced-incidence})
and the global direct-sum splitting and quasi-isomorphism
(Theorem~\ref{prop:reduced-complex}).

\begin{definition}[Reduction cover and reduced objects]
\label{def:reduced-complex}
Let $D\colon J\to\mathcal A$ be a finite $J$-shaped diagram in an abelian
category; all arrows in sums below are nonidentity arrows of~$J$. For each sink
$e\in\operatorname{Edge}(J)$, fix one incoming nonidentity arrow
$\alpha_e\colon i_e\to e$ (for a spline-shaped diagram, take
$\alpha_e=f_{e,2}$).

Define the \textbf{reduction cover} $\mathcal U$ of $X_D$ consisting of the
following four types of spline opens:
\begin{enumerate}[label=(\arabic*)]
\item the vertex opens $B(v)=\{v\}$ for $v\in\operatorname{Vert}(J)$;
\item the intermediate-arrow opens $B(\tilde e(\alpha))$ for non-endomorphisms
$\alpha\colon i\to v$ into $v\in\operatorname{Vert}(J)$ ($i\ne v$);
\item the sink-star opens
$U_e=\bigcup_{\alpha\colon i\to e}B(\tilde e(\alpha))$ for sinks
$e\in\operatorname{Edge}(J)$;
\item the endomorphism opens
$U_\alpha=B(\tilde e_1(\alpha))\cup B(\tilde e_2(\alpha))$ for nonidentity
endomorphisms $\alpha\colon i\to i$.
\end{enumerate}
For each open $U\subseteq X_D$, write
$\mathcal C(U):=\bigl(\mathbb V_D(U)\xrightarrow{d_U}\mathbb E_D(U)\bigr)$
for the unreduced two-term complex on~$U$. Define the global \textbf{reduced
vertex} and \textbf{reduced edge objects}
\[
\reduced{\mathbb V_D(D)}
  = \bigoplus_{v\in\operatorname{Vert}(J)} D(v),
\qquad
\reduced{\mathbb E_D(D)}
  = \bigoplus_{\substack{\alpha\colon i\to v\\ v\in\operatorname{Vert}(J)}} D(v)
    \;\oplus\;
    \bigoplus_{\substack{\alpha\colon i\to e\\ e\in\operatorname{Edge}(J),\,\alpha\ne\alpha_e}} D(e).
\]
\end{definition}

\subsubsection*{Local reduction on the four open types}

Across all four types of opens $U\in\mathcal U$, the choice of downstairs
objects follows one uniform rule: the \textbf{reduced vertex term}
$\reduced{\mathbb V}_D(U)$ records the vertex labels at
$U\cap\operatorname{Vert}(J)$---dropping only sinks and completion duplicates,
whose labels appear solely inside a single open of~$\mathcal U$ and can
therefore be eliminated locally without affecting any other open---while the
\textbf{reduced edge term} $\reduced{\mathbb E}_D(U)$ records the codomains of
the compatibility comparisons retained after eliminating those sink and
duplicate labels. In a spline-shaped diagram every comparison lands in an edge object
$e\in\operatorname{Edge}(J)$, recovering vertex labels mapping into edge
objects; in a general $J$-shaped diagram, an arrow targeting a vertex object
$v\in\operatorname{Vert}(J)$ imposes a constraint taking values in $D(v)$,
which therefore appears on the left as a vertex label and on the right as a
constraint codomain. Below we record each of the four open types in the same
four-part format.

\medskip
\noindent\textbf{Type~(1): vertex opens $B(v)$ ($v\in\operatorname{Vert}(J)$).}
\begin{diagrampair}
\begin{minipage}{106.9pt}\centering\offinterlineskip
$\text{the open }B(v)\subseteq X_D$\strut\\[6pt]
\begin{tikzcd}
    D(v)
  \end{tikzcd}\rule[-31.5pt]{0pt}{63.1pt}
\end{minipage}\hspace{47.0pt}%
\begin{minipage}{137.1pt}\centering\offinterlineskip
$\text{induced reduction on }B(v)$\strut\\[6pt]
\begin{tikzcd}[column sep=huge,row sep=normal]
    D(v) \arrow[r,"0"] \arrow[d,equal]
      & 0 \arrow[d,equal] \\
    D(v) \arrow[r,"0"']
      & 0
  \end{tikzcd}\rule[-31.5pt]{0pt}{63.1pt}
\end{minipage}
\end{diagrampair}
\begin{itemize}[leftmargin=1.5em,itemsep=3pt,topsep=4pt]
\item \emph{Upstairs.} There are no edge objects in $B(v)$, so $\mathcal C(B(v))$
is simply $D(v)\to0$.
\item \emph{Downstairs objects and projections.} There is one vertex object
$v\in\operatorname{Vert}(J)$ and no arrows, so $\reduced{\mathbb V}_D(B(v)):=D(v)$
and $\reduced{\mathbb E}_D(B(v)):=0$, with identity projections
$r_{B(v),0}:=\mathrm{id}$ and $r_{B(v),1}:=\mathrm{id}$.
\item \emph{Induced differential.} $\rho_{B(v)}:=0=d_{B(v)}$.
\item \emph{Contractible summand.} $\sigma_{B(v)}:=\mathrm{id}$, with trivial
kernel $\mathcal K(B(v))=0$.
\end{itemize}

\medskip
\noindent\textbf{Type~(2): intermediate-arrow opens $B(\tilde e(\alpha))$ ($\alpha\colon i\to v$, $i\ne v$, $v\in\operatorname{Vert}(J)$).}
For a non-endomorphism arrow $\alpha\colon i\to v$ into an \emph{intermediate}
vertex $v\in\operatorname{Vert}(J)$, the open $B(\tilde e(\alpha))$ and its
complex are shown below:
\begin{diagrampair}
\begin{minipage}{177.9pt}\centering\offinterlineskip
$\text{the open }B(\tilde e(\alpha))\subseteq X_D$\strut\\[6pt]
\begin{tikzcd}[column sep=normal]
    D(i) \arrow[r,"D(\alpha)"] & D(v)^{\tilde e(\alpha)} & D(v) \arrow[l,"\mathrm{id}"']
  \end{tikzcd}\rule[-33.1pt]{0pt}{68.2pt}
\end{minipage}\hspace{47.0pt}%
\begin{minipage}{165.7pt}\centering\offinterlineskip
$\text{induced reduction on }B(\tilde e(\alpha))$\strut\\[6pt]
\begin{tikzcd}[column sep=huge,row sep=normal]
    D(i)\oplus D(v) \arrow[r,"d_{B(\tilde e(\alpha))}"] \arrow[d,equal]
      & D(v) \arrow[d,equal] \\
    D(i)\oplus D(v) \arrow[r,"\rho_{B(\tilde e(\alpha))}"']
      & D(v)
  \end{tikzcd}\rule[-33.1pt]{0pt}{68.2pt}
\end{minipage}
\end{diagrampair}
\begin{itemize}[leftmargin=1.5em,itemsep=3pt,topsep=4pt]
\item \emph{Upstairs.} By Construction~\ref{con:completed-diagram},
$B(\tilde e(\alpha))$ has vertices $i,v$ and a single completed edge
$\tilde e(\alpha)$ carrying $D(v)$, so $\mathcal C(B(\tilde e(\alpha)))$ is
$D(i)\oplus D(v)\to D(v)$ with $d_{B(\tilde e(\alpha))}(a_i,a_v)=D(\alpha)(a_i)-a_v$.
\item \emph{Downstairs objects and projections.} Both endpoints $i$ and $v$ lie
in $\operatorname{Vert}(J)$---unlike a sink, $v$ emits at least one nonidentity
arrow $\beta\colon v\to w$ sitting in another open of $\mathcal U$ that
overlaps $B(\tilde e(\alpha))$ at~$v$, so $a_v$ is shared across that overlap
and cannot be eliminated locally---and $\alpha$ imposes one compatibility
constraint $D(\alpha)(a_i)=a_v$ taking values in $D(v)$. Thus
$\reduced{\mathbb V}_D(B(\tilde e(\alpha))):=D(i)\oplus D(v)$ (both vertex
labels) and $\reduced{\mathbb E}_D(B(\tilde e(\alpha))):=D(v)$ (the constraint
codomain). Since these already match the upstairs terms, we take
$r_{B(\tilde e(\alpha)),0}:=\mathrm{id}$ and
$r_{B(\tilde e(\alpha)),1}:=\mathrm{id}$.
\item \emph{Induced differential.} With identity projections,
$\rho_{B(\tilde e(\alpha))}:=d_{B(\tilde e(\alpha))}$ directly from upstairs.
\item \emph{Contractible summand.} $\sigma_{B(\tilde e(\alpha))}:=\mathrm{id}$,
with trivial kernel $\mathcal K(B(\tilde e(\alpha)))=0$.
\end{itemize}

\medskip
\noindent\textbf{Type~(3): sink-star opens $U_e$ ($e\in\operatorname{Edge}(J)$).}
This generalizes the two-arrow spline edge from the opening of the subsection
to an arbitrary sink $e\in\operatorname{Edge}(J)$ receiving $m\ge1$ nonidentity
arrows and emitting none. Crucially, eliminating the single sink label $t_e$
removes only \emph{one} copy of $D(e)$ from the $m$ upstairs edge summands:
having marked a reference arrow $\alpha_e\colon i_e\to e$, the downstairs edge
term retains $m-1$ copies of $D(e)$, one for each remaining incoming arrow
$\alpha\ne\alpha_e$ compared against $\alpha_e$. Only for a spline-shaped
diagram ($m=2$) does $m-1=1$ leave a single copy of $D(e)$ per edge object; for
$m\ge3$, the downstairs complex itself carries multiple copies of $D(e)$. For
instance, a sink star with $m=3$ incoming arrows
$\alpha_1\colon v_1\to e$, $\alpha_2\colon v_2\to e$, and
$\alpha_e\colon v_3\to e$ reduces as follows:
\begin{diagrampair}
\begin{minipage}{187.1pt}\centering\offinterlineskip
$\text{the open }U_e\subseteq X_D\ (m=3)$\strut\\[6pt]
\begin{tikzcd}[column sep=2.4em,row sep=0.7em]
    D(v_1) \arrow[r,"D(\alpha_1)"] & D(e)^{\tilde e(\alpha_1)} & \\
    D(v_2) \arrow[r,"D(\alpha_2)"] & D(e)^{\tilde e(\alpha_2)}
      & D(e) \arrow[ul,"\mathrm{id}"'] \arrow[l,"\mathrm{id}"'] \arrow[dl,"\mathrm{id}"] \\
    D(v_3) \arrow[r,"D(\alpha_e)"'] & D(e)^{\tilde e(\alpha_e)} &
  \end{tikzcd}\rule[-44.4pt]{0pt}{87.5pt}
\end{minipage}\hspace{23.5pt}%
\begin{minipage}{199.8pt}\centering\offinterlineskip
$\text{induced reduction on }U_e\ (m=3)$\strut\\[6pt]
\begin{tikzcd}[column sep=large,row sep=large]
    \bigoplus_{j=1}^{3} D(v_j)\oplus D(e)
      \arrow[r,"d_{U_e}"]
      \arrow[d,two heads,"r_{U_e,0}"']
    & D(e)^{\oplus 3}
      \arrow[d,two heads,"r_{U_e,1}"] \\
    \bigoplus_{j=1}^{3} D(v_j)
      \arrow[r,dashed,"\rho_{U_e}"']
    & D(e)^{\oplus 2}
  \end{tikzcd}\rule[-44.4pt]{0pt}{87.5pt}
\end{minipage}
\end{diagrampair}
In general, let $V(U_e):=U_e\cap\operatorname{Vert}(J)$ be the set of distinct
sources of arrows into~$e$:
\begin{itemize}[leftmargin=1.5em,itemsep=3pt,topsep=4pt]
\item \emph{Upstairs.} $\mathbb V_D(U_e)=\bigoplus_{v\in V(U_e)}D(v)\oplus D(e)$
(elements written $(a,t_e)$) and $\mathbb E_D(U_e)=\bigoplus_{\alpha\colon i\to e}D(e)$,
with differential $d_{U_e}(a,t_e)_\alpha=D(\alpha)(a_i)-t_e$.
\item \emph{Downstairs objects and projections.} Dropping the forced sink label
$t_e$ leaves the vertex labels at $V(U_e)$ and, using the chosen reference
arrow $\alpha_e\colon i_e\to e$, the $m-1$ compatibility comparisons retained
in $D(e)$ after eliminating~$t_e$:
\[
\reduced{\mathbb V}_D(U_e) := \bigoplus_{v\in V(U_e)}D(v),
\qquad
\reduced{\mathbb E}_D(U_e) := \bigoplus_{\substack{\alpha\colon i\to e\\ \alpha\ne\alpha_e}}D(e),
\]
with projections $r_{U_e,0}(a,t_e):=a$ and
$r_{U_e,1}\bigl((z_\alpha)_{\alpha\colon i\to e}\bigr):=(z_\alpha-z_{\alpha_e})_{\alpha\ne\alpha_e}$.
Both are epimorphisms (setting $z_{\alpha_e}=0$ and $z_\alpha=c_\alpha$ for
$\alpha\ne\alpha_e$ lifts $(c_\alpha)$).
\item \emph{Induced differential.} For every $\alpha\ne\alpha_e$,
\[
r_{U_e,1}\bigl(d_{U_e}(a,t_e)\bigr)_\alpha
  = \bigl(D(\alpha)(a_i)-t_e\bigr)-\bigl(D(\alpha_e)(a_{i_e})-t_e\bigr)
  = D(\alpha)(a_i)-D(\alpha_e)(a_{i_e}),
\]
which vanishes when $a=0$. Thus $d_{U_e}(\ker r_{U_e,0})\subseteq\ker r_{U_e,1}$,
and because the epimorphism $r_{U_e,0}$ is the cokernel of its kernel,
$r_{U_e,1}\circ d_{U_e}$ factors uniquely through $r_{U_e,0}$ to induce
$\rho_{U_e}(a)_\alpha=D(\alpha)(a_i)-D(\alpha_e)(a_{i_e})$ ($\alpha\ne\alpha_e$).
One copy of $D(e)$ therefore cancels from both the vertex and edge terms ($m=1$
removes $D(e)$ altogether, $m=2$ is the spline edge from the opening, and
$m\ge3$ compares each remaining arrow against $\alpha_e$).
\item \emph{Contractible summand.} Fill the sink from $\alpha_e$ by setting
\[
\sigma_{U_e,0}(a):=\bigl(a,\,D(\alpha_e)(a_{i_e})\bigr),
\]
and define $\sigma_{U_e,1}\bigl((c_\alpha)_{\alpha\ne\alpha_e}\bigr)$ by
placing $0$ in the $\alpha_e$-coordinate and keeping $c_\alpha$ for
$\alpha\ne\alpha_e$. Then $r_{U_e}\circ\sigma_{U_e}=\mathrm{id}$, and
$d_{U_e}\bigl(\sigma_{U_e,0}(a)\bigr)$ vanishes at $\alpha_e$ while equaling
$\rho_{U_e}(a)_\alpha$ for $\alpha\ne\alpha_e$, so $\sigma_{U_e}$ is a section
of $r_{U_e}$ as a morphism of complexes. The kernel $\mathcal K(U_e):=\ker r_{U_e}$ of the reduction has
degree-$0$ part $\{(0,t_e)\}\cong D(e)$ and degree-$1$ part consisting of all
tuples $(z_\alpha)_{\alpha\colon i\to e}$ with $z_\alpha=z_{\alpha_e}$ for
every $\alpha$, identified with $D(e)$ via $z'_e\mapsto(z'_e)_\alpha$ (an
isomorphism because $e$ receives at least $\alpha_e$). Since
$d_{U_e}(0,t_e)=(-t_e)_\alpha$, $\mathcal K(U_e)$ is the contractible complex
$0\to D(e)\xrightarrow{-\mathrm{id}}D(e)\to0$.
\end{itemize}

\medskip
\noindent\textbf{Type~(4): endomorphism opens $U_\alpha$ ($\alpha\colon i\to i$).}
At a nonidentity endomorphism $\alpha\colon i\to i$ in~$J$,
Construction~\ref{con:completed-diagram} introduces a duplicate vertex $i'$ and
two parallel completed edges $\tilde e_1(\alpha),\tilde e_2(\alpha)$, giving
the open $U_\alpha=B(\tilde e_1(\alpha))\cup B(\tilde e_2(\alpha))$ and its
local reduction diagram:
\begin{diagrampair}
\begin{minipage}{176.8pt}\centering\offinterlineskip
$\text{the open }U_\alpha\subseteq X_D$\strut\\[6pt]
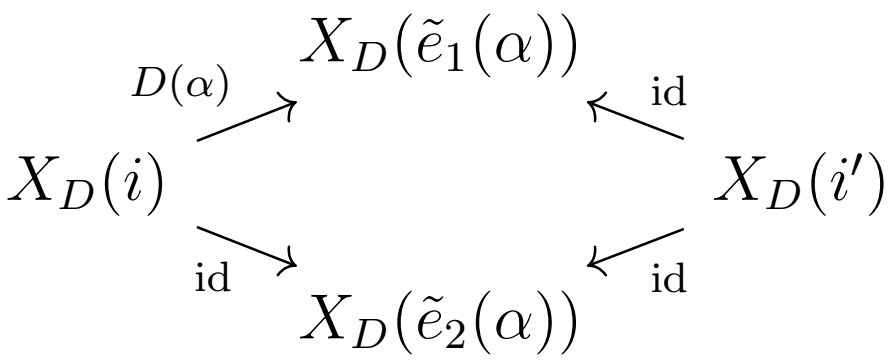
\begin{tikzcd}[column sep=small,row sep=tiny]
    & X_D(\tilde e_1(\alpha)) & \\
    X_D(i) \arrow[ur,"D(\alpha)"] \arrow[dr,"\mathrm{id}"']
      && X_D(i') \arrow[ul,"\mathrm{id}"'] \arrow[dl,"\mathrm{id}"] \\
    & X_D(\tilde e_2(\alpha)) &
  \end{tikzcd}\rule[-37.4pt]{0pt}{77.0pt}
\end{minipage}\hspace{47.0pt}%
\begin{minipage}{185.3pt}\centering\offinterlineskip
$\text{induced reduction on }U_\alpha$\strut\\[6pt]
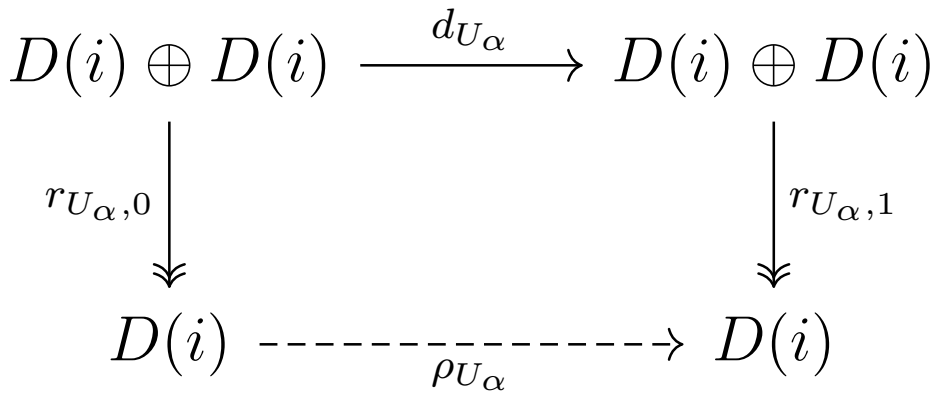
\begin{tikzcd}[column sep=large,row sep=large]
    D(i)\oplus D(i)
      \arrow[r,"d_{U_\alpha}"]
      \arrow[d,two heads,"r_{U_\alpha,0}"']
    & D(i)\oplus D(i)
      \arrow[d,two heads,"r_{U_\alpha,1}"] \\
    D(i)
      \arrow[r,dashed,"\rho_{U_\alpha}"']
    & D(i)
  \end{tikzcd}\rule[-37.4pt]{0pt}{77.0pt}
\end{minipage}
\end{diagrampair}
\begin{itemize}[leftmargin=1.5em,itemsep=3pt,topsep=4pt]
\item \emph{Upstairs.} $\mathbb V_D(U_\alpha)=D(i)\oplus D(i)$ (elements
written $(s_i,u_\alpha)$) and $\mathbb E_D(U_\alpha)=D(i)\oplus D(i)$ (elements
written $(x_\alpha,y_\alpha)$), with differential
$d_{U_\alpha}(s_i,u_\alpha)=\bigl(D(\alpha)(s_i)-u_\alpha,\,s_i-u_\alpha\bigr)$.
\item \emph{Downstairs objects and projections.} Dropping the completion
duplicate $i'$ leaves a single vertex label in $D(i)$ and a single
endomorphism constraint $D(\alpha)(s_i)=s_i$ taking values in $D(i)$. Thus
$\reduced{\mathbb V}_D(U_\alpha):=D(i)$ and
$\reduced{\mathbb E}_D(U_\alpha):=D(i)$, with projections
$r_{U_\alpha,0}(s_i,u_\alpha):=s_i$ and
$r_{U_\alpha,1}(x_\alpha,y_\alpha):=x_\alpha-y_\alpha$ (both epimorphisms,
since $(c_\alpha,0)$ lifts $c_\alpha$).
\item \emph{Induced differential.} Applying $r_{U_\alpha,1}$ cancels $u_\alpha$:
\[
r_{U_\alpha,1}\bigl(d_{U_\alpha}(s_i,u_\alpha)\bigr)
  = \bigl(D(\alpha)(s_i)-u_\alpha\bigr)-\bigl(s_i-u_\alpha\bigr)
  = D(\alpha)(s_i)-s_i,
\]
which vanishes when $s_i=0$. Hence
$d_{U_\alpha}(\ker r_{U_\alpha,0})\subseteq\ker r_{U_\alpha,1}$, and
$r_{U_\alpha,1}\circ d_{U_\alpha}$ factors uniquely through $r_{U_\alpha,0}$ to
induce $\rho_{U_\alpha}=D(\alpha)-\mathrm{id}$.
\item \emph{Contractible summand.} The completion projection
$\pi\colon X_D\to D$ of Construction~\ref{con:completed-diagram} sends both
vertices $i,i'$ to~$i$, the first leg of $\tilde e_1(\alpha)$ to~$\alpha$, and
both legs of $\tilde e_2(\alpha)$ to $\mathrm{id}_i$. Copying $s_i$ to $i'$
along $\pi$ (so $\tilde v\mapsto s_{\pi(\tilde v)}$) and placing $0$ on the
identity edge $\tilde e_2(\alpha)$ gives the canonical splitting section of
complexes
\[
\sigma_{U_\alpha,0}(s_i):=(s_i,s_i),\qquad
\sigma_{U_\alpha,1}(c_\alpha):=(c_\alpha,0),
\]
satisfying $r_{U_\alpha}\circ\sigma_{U_\alpha}=\mathrm{id}$ and
$d_{U_\alpha}(s_i,s_i)=\bigl(D(\alpha)(s_i)-s_i,\,0\bigr)=\sigma_{U_\alpha,1}\bigl(\rho_{U_\alpha}(s_i)\bigr)$.
The kernel $\mathcal K(U_\alpha):=\ker r_{U_\alpha}$ of the reduction has
degree-$0$ part $\{(0,u_\alpha)\}\cong D(i)$ and degree-$1$ part
$\{(y_\alpha,y_\alpha)\}\cong D(i)$, with
$d_{U_\alpha}(0,u_\alpha)=(-u_\alpha,-u_\alpha)$, so $\mathcal K(U_\alpha)$ is
the contractible complex $0\to D(i)\xrightarrow{-\mathrm{id}}D(i)\to0$.
\end{itemize}

\subsubsection*{Global assembly across the reduction cover}

On every open $U\in\mathcal U$, we have thus obtained a local reduced complex
$\reduced{\mathcal C}(U):=\bigl(\reduced{\mathbb V}_D(U)\xrightarrow{\rho_U}\reduced{\mathbb E}_D(U)\bigr)$
fitting into a split short exact sequence of two-term complexes
\[
0\longrightarrow \mathcal K(U)
 \longrightarrow \mathcal C(U)
 \underset{\sigma_U}{\overset{r_U}{\rightleftarrows}}
 \reduced{\mathcal C}(U)
 \longrightarrow 0.
\]
To assemble these local pieces globally, observe how the opens of $\mathcal U$
overlap. Every member of $\mathcal U$ is a union of basic opens, and their
union covers~$X_D$. Since no nonidentity arrow leaves a sink
$e\in\operatorname{Edge}(J)$, every nonidentity arrow of~$J$ has source in
$\operatorname{Vert}(J)$; in particular every nonidentity endomorphism
$\alpha\colon i\to i$ lies on a vertex object $i\in\operatorname{Vert}(J)$.
Hence each intermediate completed edge $\tilde e(\alpha)$ lies only in
$B(\tilde e(\alpha))$, each sink~$e$ and its incoming completed edges lie only
in $U_e$, and each duplicate vertex~$i'$ and its paired edges
$\tilde e_1(\alpha),\tilde e_2(\alpha)$ lie only in $U_\alpha$. Every completed
edge, sink, and duplicate vertex therefore belongs to a \emph{unique}
$U\in\mathcal U$, while distinct opens meet only in $\operatorname{Vert}(J)$,
where every $r_U$ and $\sigma_U$ preserves vertex coordinates and every
$\mathcal K(U)$ vanishes. Writing
$K_{\mathrm{edge}}:=\bigoplus_{e\in\operatorname{Edge}(J)}D(e)$,
$K_{\mathrm{end}}:=\bigoplus_{\alpha\colon i\to i,\,\alpha\ne\mathrm{id}}D(i)$,
and $K:=K_{\mathrm{edge}}\oplus K_{\mathrm{end}}$, the global objects
therefore decompose directly as finite direct sums
\[
\mathbb V_D(D)=\reduced{\mathbb V_D(D)}\oplus K,
\qquad
\mathbb E_D(D)=\bigoplus_{U\in\mathcal U}\mathbb E_D(U),
\qquad
\reduced{\mathbb E_D(D)}=\bigoplus_{U\in\mathcal U}\reduced{\mathbb E}_D(U),
\]
and on each summand $\mathbb E_D(U)$ the global differential $\delta_D$ factors
as $d_U\circ\operatorname{res}_U$ through the coordinate projection
$\operatorname{res}_U\colon\mathbb V_D(D)\to\mathbb V_D(U)$.

\begin{lemma}[The induced reduced complex]
\label{lem:reduced-incidence}
Let $D\colon J\to\mathcal A$ be a finite $J$-shaped diagram in an abelian
category, with the reduction cover $\mathcal U$, local reductions $r_U$, and
reduced objects of Definition~\ref{def:reduced-complex} and the local analysis
above.
\begin{enumerate}[label=(\alph*)]
\item\label{lem:reduced-incidence:quotient} The local differentials $\rho_U$
and reductions $r_U$ assemble into a unique global differential
$\rho_D\colon\reduced{\mathbb V_D(D)}\to\reduced{\mathbb E_D(D)}$ and a
degreewise-epimorphic chain map
$\reduction\colon\mathcal C(X_D)\to\reduced{\mathcal C}(X_D)$ making the
diagram commute:
\[
\begin{tikzcd}[column sep=large]
0 \arrow[r] & \mathbb V_D(D) \arrow[r,"\delta_D"] \arrow[d,two heads,"\reduction"']
  & \mathbb E_D(D) \arrow[r] \arrow[d,two heads,"\reduction"] & 0 \\
0 \arrow[r] & \reduced{\mathbb V_D(D)} \arrow[r,"\rho_D"']
  & \reduced{\mathbb E_D(D)} \arrow[r] & 0
\end{tikzcd}
\]
Explicitly, on $a=(a_v)$, the assembled differential $\rho_D$ is given by
\begin{align*}
\rho_D(a)_\alpha &= D(\alpha)(a_i)-a_v
  &&\text{for }\alpha\colon i\to v\text{ into }v\in\operatorname{Vert}(J),\\
\rho_D(a)_\alpha &= D(\alpha)(a_i)-D(\alpha_e)(a_{i_e})
  &&\text{for }\alpha\colon i\to e\text{ into }e\in\operatorname{Edge}(J),\ \alpha\ne\alpha_e.
\end{align*}
We call $\rho_D$ the \textbf{potential difference morphism}, the bottom row
$\reduced{\mathcal C}(X_D)$ (concentrated in degrees $0$ and $1$) the
\textbf{reduced complex} of~$D$, the surjective chain map $\reduction$ the
\textbf{reduction}, and $\reduced{\mathbb S_D(D)}:=\ker\rho_D$ the
\textbf{reduced spline object}.
\item\label{lem:reduced-incidence:spline} For a spline-shaped diagram (with
$\alpha_e=f_{e,2}$), $\mathcal U$ consists solely of the vertex opens $B(v)$
and the sink-star opens $U_e$ (each a union of two completed edges, one per
edge object~$e$), and the reduced complex takes the conventional form
\[
0\longrightarrow\bigoplus_{v}D(v)\xrightarrow{\ \rho_D\ }\bigoplus_{e}D(e)\longrightarrow0,\qquad
\rho_D(a)_e=\varphi_{e,1}(a_{\partial_1e})-\varphi_{e,2}(a_{\partial_2e}).
\]
\end{enumerate}
\end{lemma}
\begin{proof}
For~\ref{lem:reduced-incidence:quotient}, we assemble the local maps $\rho_U$
and $r_U$ into a global differential $\rho_D$ and degreewise-epimorphic maps
$\reduction=(\reduction_0,\reduction_1)$, verify that they make the diagram
commute ($\reduction_1\circ\delta_D=\rho_D\circ\reduction_0$), and check
uniqueness of~$\rho_D$. Write
$\overline{\operatorname{res}}_U\colon\reduced{\mathbb V_D(D)}\to\reduced{\mathbb V}_D(U)$
for the coordinate projection onto $U\cap\operatorname{Vert}(J)$. Using the
direct-sum decompositions above, define
$\rho_D\colon\reduced{\mathbb V_D(D)}\to\reduced{\mathbb E_D(D)}=\bigoplus_{U\in\mathcal U}\reduced{\mathbb E}_D(U)$
by setting its $U$-component to $\rho_U\circ\overline{\operatorname{res}}_U$,
define $\reduction_0$ as the coordinate projection
$\mathbb V_D(D)=\reduced{\mathbb V_D(D)}\oplus K\twoheadrightarrow\reduced{\mathbb V_D(D)}$
forgetting sinks and duplicate vertices, and define
$\reduction_1:=\bigoplus_{U\in\mathcal U}r_{U,1}\colon\mathbb E_D(D)\twoheadrightarrow\reduced{\mathbb E_D(D)}$;
both $\reduction_0$ and $\reduction_1$ are epimorphisms. Because the local
reductions agree with global projection on $\operatorname{Vert}(J)$, we have
$r_{U,0}\circ\operatorname{res}_U=\overline{\operatorname{res}}_U\circ\reduction_0$
on every $U\in\mathcal U$. Checking commutativity one summand
$\reduced{\mathbb E}_D(U)$ at a time therefore gives
\[
(\reduction_1\circ\delta_D)_U
  = r_{U,1}\circ d_U\circ\operatorname{res}_U
  = \rho_U\circ r_{U,0}\circ\operatorname{res}_U
  = \rho_U\circ\overline{\operatorname{res}}_U\circ\reduction_0
  = (\rho_D\circ\reduction_0)_U.
\]
Hence $\reduction$ is a chain map, and because $\reduction_0$ is an
epimorphism, $\rho_D$ is uniquely determined by this commutativity. Reading off
$\rho_U$ from types~(2), (3), and~(4) gives the stated formulas for $\rho_D$.

For~\ref{lem:reduced-incidence:spline}, a spline-shaped diagram has no
nonidentity endomorphisms and every nonidentity arrow runs into an edge object,
so types~(2) and~(4) are absent from $\mathcal U$ and the first summand of
$\reduced{\mathbb E_D(D)}$ is zero. Each edge object $e$ receives exactly
$f_{e,1},f_{e,2}$, so taking $\alpha_e=f_{e,2}$ leaves $f_{e,1}$ on each $U_e$,
giving the displayed complex.
\end{proof}

Recall that a morphism of cochain complexes is a \emph{quasi-isomorphism} if it
induces isomorphisms on cohomology~\cite[\href{https://stacks.math.columbia.edu/tag/0115}{Tag~0115}]{stacks-project}.
For two-term complexes concentrated in degrees $0$ and $1$, this means inducing
isomorphisms on the kernel and cokernel.

\begin{theorem}[Comparison of the unreduced and reduced complexes]
\label{prop:reduced-complex}
Let $D\colon J\to\mathcal A$ be a finite $J$-shaped diagram in an abelian
category.
\begin{enumerate}[label=(\alph*)]
\item The reduction $\reduction$ of Lemma~\ref{lem:reduced-incidence} is a
quasi-isomorphism from the unreduced complex to the reduced complex: the
diagram
\[
\begin{tikzcd}[column sep=large,row sep=large]
0\arrow[r]&\mathbb S_D(D)\arrow[r]\arrow[d,"\reduction"',"\wr"]
 &\mathbb V_D(D)\arrow[r,"\delta_D"]\arrow[d,two heads,"\reduction"']
 &\mathbb E_D(D)\arrow[d,two heads,"\reduction"]\\
0\arrow[r]&\reduced{\mathbb S_D(D)}\arrow[r]
 &\reduced{\mathbb V_D(D)}\arrow[r,"\rho_D"']&\reduced{\mathbb E_D(D)}
\end{tikzcd}
\]
commutes with exact rows, where the left vertical map is the isomorphism
forgetting the labels at the duplicate vertices and edge objects, and
$\reduction$ induces an isomorphism $\coker\delta_D\cong\coker\rho_D$.
\item More precisely, with $K=K_{\mathrm{edge}}\oplus K_{\mathrm{end}}$ as
above (the kernel of the degree-zero reduction $\reduction$), the local
splittings over the reduction cover $\mathcal U$ assemble into an isomorphism
from the unreduced complex to the direct sum
\[
0\longrightarrow\reduced{\mathbb V_D(D)}\oplus K
  \xrightarrow{\ \rho_D\oplus(-\mathrm{id}_K)\ }
  \reduced{\mathbb E_D(D)}\oplus K\longrightarrow0,
\]
with $\reduction$ corresponding to projection onto the first summand.
\end{enumerate}
\end{theorem}
\begin{proof}
We first prove~(b), from which~(a) follows immediately: we assemble the local
sections $\sigma_U$ into a global morphism of complexes
$\sigma\colon\reduced{\mathcal C}(X_D)\to\mathcal C(X_D)$ satisfying
$\reduction\circ\sigma=\mathrm{id}$, and show that the kernel complex
$\ker\reduction$ is isomorphic to $K\xrightarrow{-\mathrm{id}_K}K$.

Define $\sigma=(\sigma_0,\sigma_1)$ by
$\sigma_0(a):=\bigl(a,(D(\alpha_e)(a_{i_e}))_e,(a_i)_\alpha\bigr)$ in
$\mathbb V_D(D)=\reduced{\mathbb V_D(D)}\oplus K_{\mathrm{edge}}\oplus K_{\mathrm{end}}$
and $\sigma_1:=\bigoplus_{U\in\mathcal U}\sigma_{U,1}$. Immediately
$\reduction\circ\sigma=\mathrm{id}$, and on every open $U\in\mathcal U$ the
assembled map $\sigma_0$ restricts to $\sigma_{U,0}$ (that is,
$\operatorname{res}_U\circ\sigma_0=\sigma_{U,0}\circ\overline{\operatorname{res}}_U$).
Checking the chain-map condition $\delta_D\circ\sigma_0=\sigma_1\circ\rho_D$
one summand $\mathbb E_D(U)$ at a time gives
\[
(\delta_D\circ\sigma_0)_U
  = d_U\circ\sigma_{U,0}\circ\overline{\operatorname{res}}_U
  = \sigma_{U,1}\circ\rho_U\circ\overline{\operatorname{res}}_U
  = (\sigma_1\circ\rho_D)_U,
\]
so $\sigma$ is a morphism of complexes splitting $\reduction$. For the kernel,
in each degree we have
$\ker\reduction_0=K=\bigoplus_{U\in\mathcal U}\ker r_{U,0}$ and
$\ker\reduction_1=\bigoplus_{U\in\mathcal U}\ker r_{U,1}$. Because each sink
and duplicate vertex lies in a unique open $U\in\mathcal U$, the restriction
$\operatorname{res}_{U'}$ vanishes on $\ker r_{U,0}$ for every $U'\ne U$, so
$\delta_D$ restricts on $\ker\reduction$ to the direct sum of the local
differentials, giving $\ker\reduction=\bigoplus_{U\in\mathcal U}\mathcal K(U)$,
which is isomorphic to $K\xrightarrow{-\mathrm{id}_K}K$.

Combining the kernel and the splitting yields the split short exact sequence of
two-term complexes
\[
0\longrightarrow \bigl(K\xrightarrow{\ -\mathrm{id}_K\ }K\bigr)
 \longrightarrow \mathcal C(X_D)
 \underset{\sigma}{\overset{\reduction}{\rightleftarrows}}
 \reduced{\mathcal C}(X_D)
 \longrightarrow 0,
\]
hence the direct-sum isomorphism
$\mathcal C(X_D)\xrightarrow{\sim}\reduced{\mathcal C}(X_D)\oplus(K\xrightarrow{-\mathrm{id}_K}K)$,
$x\mapsto\bigl(\reduction(x),\,x-\sigma(\reduction(x))\bigr)$ (with inverse
$(y,k)\mapsto\sigma(y)+k$), under which $\reduction$ corresponds to projection
onto the first summand; this proves~(b). Since
$K\xrightarrow{-\mathrm{id}_K}K$ has zero kernel and cokernel, $\reduction$ is
a quasi-isomorphism, restricting on $\mathbb S_D(D)=\ker\delta_D$ to
$(a,t,u)\mapsto a$ with inverse $\sigma_0$; this proves~(a).
\end{proof}

For a spline-shaped diagram, the lower row of Theorem~\ref{prop:reduced-complex}
is the conventional sequence $0\to S\to V\to E$ of the introduction
(Lemma~\ref{lem:reduced-incidence}\ref{lem:reduced-incidence:spline}), whose
two-term complex $V\to E$ is the \textbf{conventional complex} of vertex labels
and edge differences~\cite[Lemma~2.2 of the arXiv version]{dipasquale2017generalized}
(the first two terms of the subdivision complex in classical spline theory and
of DiPasquale's clique complex for generalized splines). In general, factoring
$\rho_D$ through its image splits this reduced sequence into two short exact
sequences---one linking $\reduced{\mathbb S_D(D)}$ to $\im\rho_D$, and one
linking $\im\rho_D$ to $\coker\rho_D$---which carry the depth and
projective-dimension bounds of Section~\ref{sec:local-extending} and Theorem~B.
We first name their terms.

\begin{definition}[Cosplines and failed cosplines]
\label{def:cosplines}
Let $D$ be a finite $J$-shaped diagram in an abelian
category. Recall the potential difference morphism from
Lemma~\ref{lem:reduced-incidence}:
\[
\rho_D\colon\reduced{\mathbb V_D(D)}\longrightarrow\reduced{\mathbb E_D(D)}.
\]
Following~\cite{stoltz2025local}, the (reduced) \textbf{cospline object} is the
image of $\rho_D$. We write $\overline{\rho_D}$ for the induced
morphism onto this image:
\begin{align*}
\reduced{\overline{\mathbb S_D(D)}\,}&:=\im\rho_D,\\
\overline{\rho_D}&\colon\reduced{\mathbb V_D(D)}\longrightarrow\reduced{\overline{\mathbb S_D(D)}\,}.
\end{align*}

The (reduced) \textbf{failed cospline object} is the cokernel of $\rho_D$.
The associated quotient map is the \textbf{copotential morphism}:
\begin{align*}
\reduced{\underline{\mathbb S_D(D)}}&:=\coker\rho_D
 =\reduced{\mathbb E_D(D)}/\reduced{\overline{\mathbb S_D(D)}\,},\\
\underline{\rho_D}&\colon\reduced{\mathbb E_D(D)}\longrightarrow\reduced{\underline{\mathbb S_D(D)}}.
\end{align*}

For a spline-shaped diagram with module coefficients, cosplines are the
potential differences
across the original edges that are realized by vertex assignments.
Failed cosplines are edge assignments modulo these realizable
differences.
\end{definition}

\begin{proposition}[The potential and copotential exact sequences]
\label{thm:potentials}
Let $D$ be a finite $J$-shaped diagram in an abelian
category. There are canonical exact sequences
\[
\begin{tikzcd}
0\arrow[r]&\reduced{\mathbb S_D(D)}\arrow[r]&\reduced{\mathbb V_D(D)}\arrow[r,"\overline{\rho_D}"]
 &\reduced{\overline{\mathbb S_D(D)}\,}\arrow[r]&0
\end{tikzcd}
\]
and
\[
\begin{tikzcd}
0\arrow[r]&\reduced{\overline{\mathbb S_D(D)}\,}\arrow[r]&\reduced{\mathbb E_D(D)}\arrow[r,"\underline{\rho_D}"]
 &\reduced{\underline{\mathbb S_D(D)}}\arrow[r]&0,
\end{tikzcd}
\]
which we call the \textbf{potential exact sequence} and the
\textbf{copotential exact sequence}, respectively.
\end{proposition}
\begin{proof}
The potential and copotential exact sequences are induced directly by
factoring $\rho_D\colon\reduced{\mathbb V_D(D)}\to\reduced{\mathbb E_D(D)}$
through its image $\reduced{\overline{\mathbb S_D(D)}\,}$, since
$\reduced{\mathbb S_D(D)}=\ker\rho_D$ and
$\reduced{\underline{\mathbb S_D(D)}}=\coker\rho_D$.
\end{proof}

One reason we work with the reduced sequences rather than the unreduced
ones is visible in the splitting
$\mathbb V_D(D)\cong\reduced{\mathbb V_D(D)}\oplus K$ of
Theorem~\ref{prop:reduced-complex}. For local module coefficients,
Lemma~\ref{prop:depth} below will shift the edge term by $+1$ in depth
and $-1$ in projective dimension, whereas the vertex term receives no
shift; keeping $K$ in the vertex position can therefore weaken
those estimates, so the reduced sequences can yield strictly sharper bounds.

These two sequences are implicit in the work of Billera and Rose~\cite{billera1991dimension,billera1992modules} and standard in later homological work on splines. The names \emph{potential} and \emph{copotential} were introduced in~\cite{stoltz2025local}, as the techniques there and here use them frequently enough to merit a name. The cycle calculations of Section~\ref{sec:spline-shaped-quotients} also have precedents in Rose's splitting conditions for dual-graph syzygies~\cite[\S4]{rose2004graphs} and DiPasquale's cycle quotient for graphic arrangements~\cite[proof of Theorem~6.1 of the arXiv version]{dipasquale2017generalized}.

We can now state the result which connects these sequences to the spline sheaf: the failed cosplines are its first cohomology.

\begin{corollary}[Failed cosplines are first spline cohomology]
\label{thm:failed-cosplines}
Let $D$ be a finite $J$-shaped diagram in an abelian
category $\mathcal A$. There is a natural isomorphism
\[
\reduced{\underline{\mathbb S_D(D)}}\cong H^1(D).
\]
\end{corollary}
\begin{proof}
By definition, $\reduced{\underline{\mathbb S_D(D)}}=\coker\rho_D$.
Theorem~\ref{prop:reduced-complex} identifies this with
$\coker\delta_D$, which Theorem~\ref{thm:cohomology} identifies
with $H^1(D)$. For a spline-shaped diagram (with $\alpha_e=f_{e,2}$ as in
Definition~\ref{def:reduced-complex}), the reduction sends the class of
$(z_{f_{e,1}},z_{f_{e,2}})_e$ in $\coker\delta_D$ to
$[(z_{f_{e,1}}-z_{f_{e,2}})_e]\in\reduced{\underline{\mathbb S_D(D)}}$.
\end{proof}

This identification is the hinge between the algebraic and sheaf-theoretic sides of the paper: because failed cosplines are a first sheaf cohomology group, every cohomological tool on the spline site---\v{C}ech covers (Theorem~\ref{thm:cech}), Mayer--Vietoris sequences, and block decompositions (Theorem~\ref{thm:block-decomposition})---becomes a tool for computing $\reduced{\underline{\mathbb S_D(D)}}$, and hence for bounding depth and projective dimension through the potential and copotential sequences. Moreover, Corollary~\ref{thm:failed-cosplines} holds in any abelian category: in particular for finite diagrams of sheaves of modules on a ringed space, and for diagrams of left modules over an associative ring, covering the noncommutative case noted in~\cite{anderson2024generalized}. The homological machinery above is therefore available for every finite diagram, and not only for generalized splines and extending generalized splines.

\subsection{A single Leray cover}

Next, we show that spline sheaf cohomology can be calculated via \v{C}ech cohomology on the standard cover $\mathfrak U_D$. In particular, we do not need to take a limit over covers: the standard cover is a Leray cover, that is, the spline sheaf is acyclic on every finite intersection of its members. We begin with a vertex open.
\begin{proposition}[Vertex cohomology]
\label{lem:vertex-cohomology}
Let $D$ be a finite $J$-shaped diagram in an abelian
category $\mathcal A$. For every completed vertex $\tilde v\in\operatorname{Vert}(X_D)$,
\[
H^0(B(\tilde v),\mathbb S_D)=X_D(\tilde v),\qquad
H^j(B(\tilde v),\mathbb S_D)=0\quad(j>0).
\]
\end{proposition}
\begin{proof}
On a one-point space a sheaf is just its coefficient object, and taking
global sections is the identity functor on $\mathcal A$, hence exact.
Here that object is $X_D(\tilde v)$.
\end{proof}

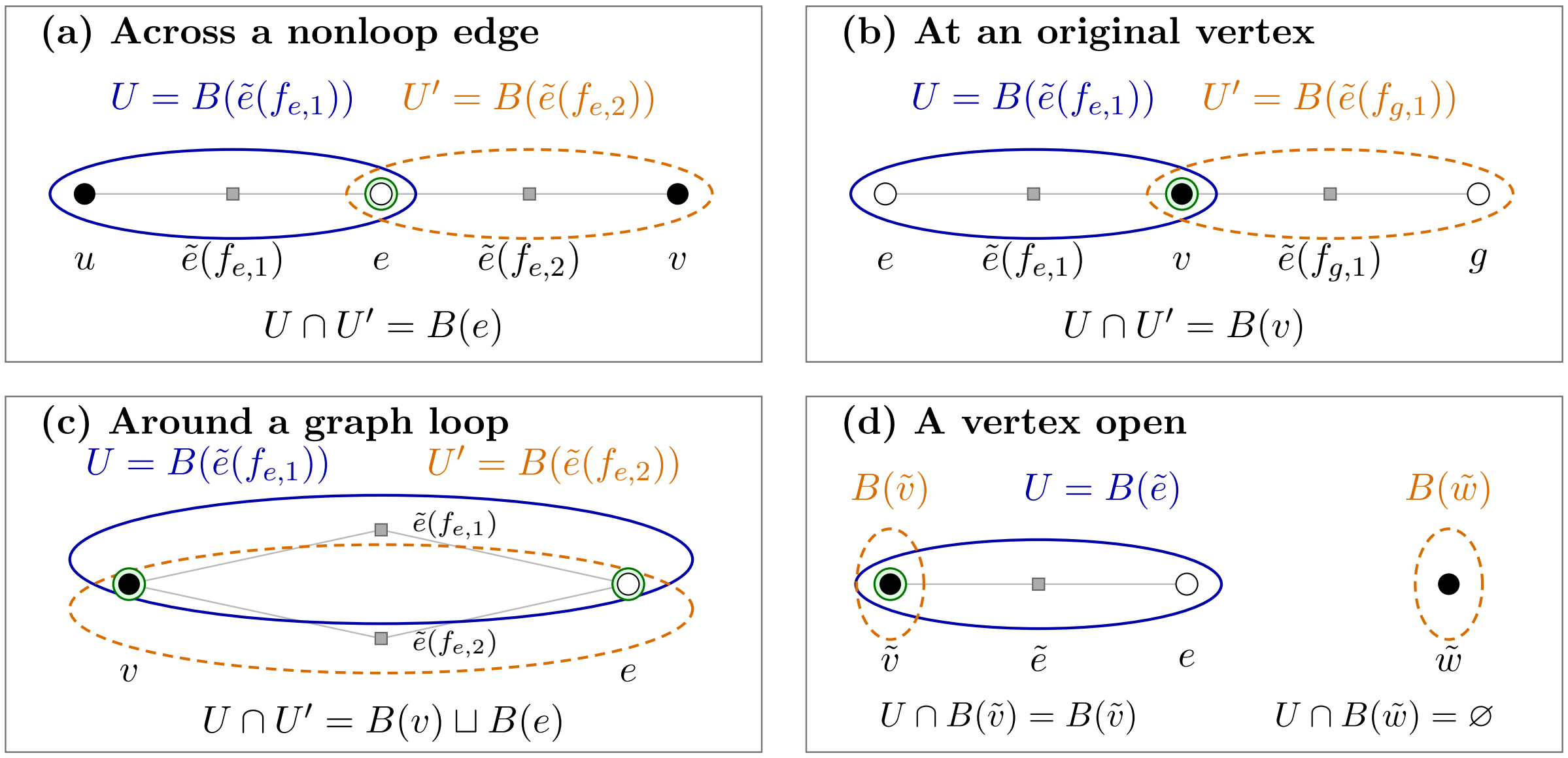
\begin{figure}[htbp]
\centering
\begin{tikzpicture}[x=1cm,y=1cm,font=\small,
  original/.style={circle,fill=black,inner sep=2.2pt},
  shared/.style={circle,draw=black,fill=white,inner sep=2.2pt},
  edgepoint/.style={rectangle,draw=gray!80!black,fill=gray!65,inner sep=1.7pt},
  firstopen/.style={blue!65!black,line width=0.8pt},
  secondopen/.style={orange!85!black,densely dashed,line width=0.8pt},
  common/.style={fill=green!12,draw=green!45!black,line width=0.6pt},
  incidence/.style={gray!55,line width=0.45pt},
  panel/.style={draw=black!55,line width=0.45pt}]
  \begin{scope}[shift={(0,3.95)}]
    \draw[panel] (0,0) rectangle (7.65,3.6);
    \node[anchor=west,font=\small\bfseries] at (0.2,3.32)
      {(a) Across a nonloop edge};
    \node[text=blue!65!black,font=\small] at (2.3,2.65) {$U=B(\tilde e(f_{e,1}))$};
    \node[text=orange!85!black,font=\small] at (5.3,2.65) {$U'=B(\tilde e(f_{e,2}))$};
    \draw[incidence] (0.8,1.7)--(6.8,1.7);
    \draw[firstopen] (2.3,1.7) ellipse [x radius=1.85,y radius=0.45];
    \draw[secondopen] (5.3,1.7) ellipse [x radius=1.85,y radius=0.45];
    \path[common] (3.8,1.7) circle [radius=0.16];
    \foreach \x in {0.8,6.8} \node[original] at (\x,1.7) {};
    \node[shared] at (3.8,1.7) {};
    \foreach \x in {2.3,5.3} \node[edgepoint] at (\x,1.7) {};
    \foreach \x/\lab in {0.8/u,2.3/{\tilde e(f_{e,1})},3.8/e,5.3/{\tilde e(f_{e,2})},6.8/v}
      \node[font=\small] at (\x,1.02) {$\lab$};
    \node at (3.825,0.35) {$U\cap U'=B(e)$};
  \end{scope}
  \begin{scope}[shift={(8.1,3.95)}]
    \draw[panel] (0,0) rectangle (7.65,3.6);
    \node[anchor=west,font=\small\bfseries] at (0.2,3.32)
      {(b) At an original vertex};
    \node[text=blue!65!black,font=\small] at (2.3,2.65) {$U=B(\tilde e(f_{e,1}))$};
    \node[text=orange!85!black,font=\small] at (5.3,2.65) {$U'=B(\tilde e(f_{g,1}))$};
    \draw[incidence] (0.8,1.7)--(6.8,1.7);
    \draw[firstopen] (2.3,1.7) ellipse [x radius=1.85,y radius=0.45];
    \draw[secondopen] (5.3,1.7) ellipse [x radius=1.85,y radius=0.45];
    \path[common] (3.8,1.7) circle [radius=0.16];
    \foreach \x in {0.8,6.8} \node[shared] at (\x,1.7) {};
    \node[original] at (3.8,1.7) {};
    \foreach \x in {2.3,5.3} \node[edgepoint] at (\x,1.7) {};
    \foreach \x/\lab in {0.8/e,2.3/{\tilde e(f_{e,1})},3.8/v,5.3/{\tilde e(f_{g,1})},6.8/g}
      \node[font=\small] at (\x,1.02) {$\lab$};
    \node at (3.825,0.35) {$U\cap U'=B(v)$};
  \end{scope}
  \begin{scope}
    \draw[panel] (0,0) rectangle (7.65,3.6);
    \node[anchor=west,font=\small\bfseries] at (0.2,3.32)
      {(c) Around a graph loop};
    \node[text=blue!65!black,font=\small] at (2.05,2.9) {$U=B(\tilde e(f_{e,1}))$};
    \node[text=orange!85!black,font=\small] at (5.55,2.9) {$U'=B(\tilde e(f_{e,2}))$};
    \draw[incidence] (1.25,1.7)--(3.8,2.25)--(6.3,1.7)
      --(3.8,1.15)--cycle;
    \draw[firstopen] (3.8,1.95) ellipse [x radius=3.15,y radius=0.65];
    \draw[secondopen] (3.8,1.45) ellipse [x radius=3.15,y radius=0.65];
    \foreach \x in {1.25,6.3}
      \path[common] (\x,1.7) circle [radius=0.16];
    \node[original] at (1.25,1.7) {};
    \node[shared] at (6.3,1.7) {};
    \node[edgepoint] at (3.8,2.25) {};
    \node[edgepoint] at (3.8,1.15) {};
    \node at (1.25,0.8) {$v$};
    \node at (6.3,0.8) {$e$};
    \node[font=\scriptsize] at (4.55,2.30) {$\tilde e(f_{e,1})$};
    \node[font=\scriptsize] at (4.55,1.10) {$\tilde e(f_{e,2})$};
    \node at (3.825,0.3) {$U\cap U'=B(v)\sqcup B(e)$};
  \end{scope}
  \begin{scope}[shift={(8.1,0)}]
    \draw[panel] (0,0) rectangle (7.65,3.6);
    \node[anchor=west,font=\small\bfseries] at (0.2,3.32)
      {(d) A vertex open};
    \node[text=blue!65!black] at (3.0,2.65) {$U=B(\tilde e)$};
    \node[text=orange!85!black] at (0.85,2.65) {$B(\tilde v)$};
    \node[text=orange!85!black] at (6.5,2.65) {$B(\tilde w)$};
    \draw[incidence] (0.85,1.7)--(3.85,1.7);
    \draw[firstopen] (2.35,1.7) ellipse [x radius=1.85,y radius=0.45];
    \draw[secondopen] (0.85,1.7) ellipse [x radius=0.34,y radius=0.56];
    \draw[secondopen] (6.5,1.7) ellipse [x radius=0.34,y radius=0.56];
    \path[common] (0.85,1.7) circle [radius=0.16];
    \foreach \x in {0.85,6.5} \node[original] at (\x,1.7) {};
    \node[shared] at (3.85,1.7) {};
    \node[edgepoint] at (2.35,1.7) {};
    \foreach \x/\lab in {0.85/\tilde v,2.35/\tilde e,3.85/e,6.5/\tilde w}
      \node at (\x,0.95) {$\lab$};
    \node[font=\footnotesize] at (2.05,0.35) {$U\cap B(\tilde v)=B(\tilde v)$};
    \node[font=\footnotesize] at (5.85,0.35) {$U\cap B(\tilde w)=\varnothing$};
  \end{scope}
\end{tikzpicture}
\caption{Intersections of distinct basic opens, drawn for a spline-shaped
diagram. Solid blue and dashed
orange outlines select the opens; green halos mark common objects.
Filled circles are original vertices, open circles are shared vertices,
and squares are completed edges. Each nonempty intersection consists
of vertex opens in $X_D$. In a general diagram, parallel arrows or a
subdivided endomorphism produce the same two-point intersection as~(c).}
\label{fig:basic-intersections}
\end{figure}

\begin{theorem}[A single Leray cover]
\label{thm:cech}
Let $D$ be a finite $J$-shaped diagram in an abelian
category $\mathcal A$. The standard cover $\mathfrak U_D$ of Proposition~\ref{prop:basic-opens}
computes spline sheaf cohomology:
\[
\check H^i(\mathfrak U_D,\mathbb S_D)\cong H^i(D)\qquad(i\ge0).
\]
\end{theorem}
\begin{proof}
The vertex opens $B(\tilde v)$ are acyclic by
Proposition~\ref{lem:vertex-cohomology}. On $B(\tilde e)$, the restricted
flasque resolution $0\to\mathbb S_D\to\mathbb V_D\to\mathbb E_D\to0$
(Theorem~\ref{thm:sheaf-sequence} and Lemma~\ref{prop:flasque}) has
$\binom{0}{-\mathrm{id}}$ as a right inverse on sections over $B(\tilde e)$,
so its positive cohomology also vanishes.

It remains to consider intersections. A completed edge $\tilde e$ lies in no
basic open other than $B(\tilde e)$, so any intersection of two or more
distinct basic opens contains only vertex objects. It is therefore
empty or a disjoint union of vertex opens; see
Figure~\ref{fig:basic-intersections}. Each component is
acyclic by Proposition~\ref{lem:vertex-cohomology}, so every nonempty
finite intersection is acyclic.

After the module embedding of Proposition~\ref{prop:module-embedding}, the
usual acyclic-cover comparison~\cite[\href{https://stacks.math.columbia.edu/tag/03F7}{Tag~03F7}]{stacks-project}
applies, and since the embedding is fully faithful, the resulting
isomorphism comes from an isomorphism in $\mathcal A$.
\end{proof}

This resolves the difficulty raised in Remark~\ref{rem:transitive-gluing}. There, the lone lines cover $\Spec R_G$, but their intersections cannot be read off from the graph. On the spline site they always can: an intersection of basic opens consists of the vertex opens its members share. So a single finite cover, read off from the diagram itself, computes spline sheaf cohomology without refinement.

To make the theorem concrete, order the cover $\mathfrak U_D=\{U_i\}$. Its \v{C}ech complex is
\[
\check C^p(\mathfrak U_D,\mathbb S_D)=
 \bigoplus_{i_0<\cdots<i_p}
 \mathbb S_D(U_{i_0}\cap\cdots\cap U_{i_p}),
\]
with differential
\[
(\check\delta c)_{i_0\ldots i_{p+1}}
 =\sum_{j=0}^{p+1}(-1)^j
   c_{i_0\ldots\widehat{i_j}\ldots i_{p+1}}
     \big|_{U_{i_0}\cap\cdots\cap U_{i_{p+1}}}.
\]
For a spline-shaped diagram consisting of a single nonloop edge $e$ with
ends $u=\partial_1e$ and $v=\partial_2e$, the two completed edge opens
$B(\tilde e(f_{e,1}))$ and $B(\tilde e(f_{e,2}))$ already form a Leray
subcover (Figure~\ref{fig:basic-intersections}(a)). Their sections identify
with $D(u)$ and $D(v)$, and the sections on their intersection $B(e)$ are
$D(e)$, giving the \v{C}ech complex
\[
D(u)\oplus D(v)\longrightarrow D(e),\qquad
(a,b)\longmapsto\varphi_{e,2}(b)-\varphi_{e,1}(a).
\]
In general, several opens of $\mathfrak U_D$ can meet at a vertex,
so the \v{C}ech complex may have terms in higher degrees (even though its
cohomology vanishes above degree~$1$). By
Theorems~\ref{thm:cech} and~\ref{thm:cohomology}, its cohomology is
still that of the two-term unreduced complex (and hence of the reduced complex,
by Theorem~\ref{prop:reduced-complex}). In particular, by
Corollary~\ref{thm:failed-cosplines}, the failed cosplines are also the
first \v{C}ech cohomology of the standard cover:
$\reduced{\underline{\mathbb S_D(D)}}\cong\check H^1(\mathfrak U_D,\mathbb S_D)$.

\subsection{Gluing at a vertex and block decomposition}

We conclude this section with the behavior of first cohomology when two pieces of a diagram meet at a single vertex, which decomposes $H^1(D)$ directly over the blocks of the graph whenever the gluing maps at the shared vertices are epimorphisms. The \textbf{graph} of $D$ has the objects of $J$ as its vertices and the nonidentity arrows of $J$ as its edges, so nonidentity endomorphisms give loops and parallel arrows give parallel edges. Graph-theoretic terms such as connected component and block refer to this graph, with the directions of its arrows ignored, and diagram chases are written in element notation, by the module embedding of Proposition~\ref{prop:module-embedding}.

For a spline open $W\subseteq X_D$, write $H^j(W):=H^j(W,\mathbb S_D|_W)$ (so $H^j(X_D)=H^j(D)$). For $\tilde v\in\operatorname{Vert}(W)$, write $\operatorname{ev}_{W,\tilde v}\colon H^0(W)\to H^0(B(\tilde v))=X_D(\tilde v)$ for restriction to $B(\tilde v)$, which reads off the label of a spline at $\tilde v$.

\begin{lemma}[Gluing at a single vertex]
\label{lem:cut-vertex}
Let $D$ be a finite $J$-shaped diagram in an abelian category, and suppose
$W=U\cup U'$ is a union of spline opens in $X_D$ with $U\cap U'=B(\tilde v)$
for a single vertex $\tilde v\in\operatorname{Vert}(X_D)$. Set
\[
\Delta=\operatorname{ev}_{U,\tilde v}-\operatorname{ev}_{U',\tilde v}\colon
H^0(U)\oplus H^0(U')\longrightarrow X_D(\tilde v).
\]
Then there is a natural exact sequence
\[
0\longrightarrow\coker\Delta\longrightarrow H^1(W)
 \longrightarrow H^1(U)\oplus H^1(U')\longrightarrow0.
\]
\end{lemma}
\begin{proof}
The Mayer--Vietoris sequence for $W=U\cup U'$~\cite[\href{https://stacks.math.columbia.edu/tag/01EB}{Tag~01EB}]{stacks-project}
contains
\[
H^0(U)\oplus H^0(U')\xrightarrow{\ \Delta\ }H^0(B(\tilde v))
 \longrightarrow H^1(W)\longrightarrow H^1(U)\oplus H^1(U')
 \longrightarrow H^1(B(\tilde v)).
\]
By Proposition~\ref{lem:vertex-cohomology}, $H^0(B(\tilde v))=X_D(\tilde v)$
and $H^1(B(\tilde v))=0$, so exactness gives the stated short exact sequence.
\end{proof}

If either evaluation map is an epimorphism, then $\coker\Delta=0$ and
$H^1(W)\cong H^1(U)\oplus H^1(U')$. In general, however, gluing two acyclic
pieces at a vertex can produce nonzero $H^1$ even on a tree. Consider the
spline-shaped diagram $D$ in $\operatorname{Vect}_k$ on the path $u$--$v$--$w$:
\[
k_u \xrightarrow{\ 0\ } k_{uv} \xleftarrow{\ \mathrm{id}\ } k_v
 \xrightarrow{\ \mathrm{id}\ } k_{vw} \xleftarrow{\ 0\ } k_w.
\]
Its completed diagram $X_D$ splits into the spline opens $U$ and $U'$ for the
two edges, meeting in $B(v)$. On each edge, the reduced difference map
(Lemma~\ref{lem:reduced-incidence}\ref{lem:reduced-incidence:spline} and
Corollary~\ref{thm:failed-cosplines}) is surjective via the identity leg from
$k_v$, so $H^1(U)=H^1(U')=0$, yet the spline equation reads $0=s_v$, forcing
every spline on $U$ or $U'$ to vanish at $v$. Hence
$\Delta=0\colon H^0(U)\oplus H^0(U')\to k_v$, and Lemma~\ref{lem:cut-vertex}
gives $H^1(D)\cong\coker\Delta\cong k$.

Iterating Lemma~\ref{lem:cut-vertex} analyzes $H^1(D)$ along any sequence of
spline opens attached one vertex at a time, with the blocks of the graph of $D$
supplying our main example.

\begin{definition}[Subgraph and block opens]
\label{def:subgraph-opens}
Let $D$ be a finite $J$-shaped diagram in an abelian category. For any subgraph
$H$ of the graph of $D$, the \textbf{subgraph open} $U_H\subseteq X_D$ is the
subdiagram consisting of the objects in $H$, the completed edges over the
arrows in $H$, and (for every loop in $H$) its duplicate vertex, together with
both incidence morphisms of each of those completed edges.

Recall that the \textbf{blocks} of a finite graph are its maximal loopless biconnected
subgraphs (where two vertices joined by parallel edges count as biconnected), bridge edges (single edges not in any cycle), loops, and isolated
vertices. When $\beta$ is a block of the graph of $D$, we call $U_\beta$ its
\textbf{block open}.
\end{definition}

\begin{lemma}[Properties of subgraph and block opens]
\label{lem:block-opens}
Let $D$ be a finite $J$-shaped diagram in an abelian category.
\begin{enumerate}[label=(\alph*)]
\item\label{lem:block-opens:open} For every subgraph $H$ of the graph of $D$,
$U_H$ is a spline open of $X_D$. If $H$ is a subcategory of $J$---in
particular, for every subgraph of a spline-shaped diagram---then
$U_H=X_{D_H}$ for $D_H:=D|_H$, and $H^j(U_H)=H^j(D_H)$.
\item\label{lem:block-opens:blocks} In each connected component of the graph of
$D$, the blocks can be ordered $\beta_1,\ldots,\beta_r$ so that
$U_{\beta_1},\ldots,U_{\beta_r}$ cover the corresponding connected component of
$X_D$ and, for every $m\ge2$, $U_{\beta_m}$ meets
$U_{\beta_1}\cup\cdots\cup U_{\beta_{m-1}}$ in a single vertex open $B(v_m)$.
\end{enumerate}
\end{lemma}
\begin{proof}
For~\ref{lem:block-opens:open}, a subdiagram of $X_D$ is a spline open exactly
when it retains both endpoints and both incidence morphisms of every completed
edge it contains (Definition~\ref{def:site}); closure under composition in $J$
is not required. Since $H$ is a subgraph, every arrow in $H$ has both endpoints
in $H$, and $U_H$ includes the duplicate vertex of every loop in $H$, so $U_H$
is a spline open (even when $H$ omits composites of arrows in $J$). When $H$ is a subcategory of $J$, $U_H$ is directly the completed
diagram $X_{D_H}$ of $D_H=D|_H$, and restricting $\mathbb S_D$ to $U_H$ gives
$\mathbb S_{D_H}$, hence $H^j(U_H)=H^j(D_H)$.

For~\ref{lem:block-opens:blocks}, any finite connected graph can be assembled
one block at a time so that each new block $\beta_m$ meets
$\beta_1\cup\cdots\cup\beta_{m-1}$ in a single vertex $v_m$ (which need not be
a cut vertex when loops are present). Because the blocks partition the
nonidentity arrows of $J$---and hence the completed edges and duplicate
endomorphism vertices of $X_D$---the opens $U_{\beta_1},\ldots,U_{\beta_r}$
cover the corresponding connected component of $X_D$, and $U_{\beta_m}$ shares
no completed edges or duplicate vertices with
$U_{\beta_1}\cup\cdots\cup U_{\beta_{m-1}}$, leaving the single vertex open
$B(v_m)$ as their intersection.
\end{proof}

\begin{theorem}[Block decomposition of first cohomology]
\label{thm:block-decomposition}
Let $D$ be a finite $J$-shaped diagram in an abelian category. Order the blocks
$\beta_1,\ldots,\beta_r$ of each connected component of the graph of $D$ as in
Lemma~\ref{lem:block-opens}\ref{lem:block-opens:blocks}, so that for each
$m\ge2$, $U_{\beta_m}$ meets
$W_{m-1}:=U_{\beta_1}\cup\cdots\cup U_{\beta_{m-1}}$ in a single vertex open
$B(v_m)$, and let
\[
\Delta_m\colon H^0(U_{\beta_m})\oplus H^0(W_{m-1})\longrightarrow X_D(v_m)
\]
be the difference of the evaluation maps at the $m$th step. If every
$\Delta_m$ is an epimorphism (across all components), then restriction gives
an isomorphism
\[
H^1(D)\cong\bigoplus_{\beta\text{ a block}}H^1(U_\beta),
\]
which becomes $\bigoplus_\beta H^1(D_\beta)$ whenever every block is a
subcategory of $J$ (in particular, for every spline-shaped diagram).
\end{theorem}
\begin{proof}
Cohomology converts a finite disjoint union of connected components into a
direct sum, so it suffices to treat one component. Set
$W_m:=U_{\beta_1}\cup\cdots\cup U_{\beta_m}$. For each $m\ge2$,
Lemma~\ref{lem:cut-vertex} applied to $W_m=U_{\beta_m}\cup W_{m-1}$ gives
\[
0\longrightarrow\coker\Delta_m\longrightarrow H^1(W_m)
 \longrightarrow H^1(U_{\beta_m})\oplus H^1(W_{m-1})\longrightarrow0.
\]
Since $\Delta_m$ is an epimorphism, $\coker\Delta_m=0$, so restriction gives
$H^1(W_m)\xrightarrow{\sim}H^1(U_{\beta_m})\oplus H^1(W_{m-1})$. By induction
on $m$, restriction yields an isomorphism
$H^1(W_r)\xrightarrow{\sim}\bigoplus_{i=1}^r H^1(U_{\beta_i})$. Finally,
Lemma~\ref{lem:block-opens}\ref{lem:block-opens:open} gives
$H^1(U_\beta)=H^1(D_\beta)$ whenever every block is a subcategory of $J$.
\end{proof}

In a generalized spline diagram $R\twoheadrightarrow R/I_e\twoheadleftarrow R$,
every vertex carries the same ring $R$ and each edge carries a quotient
$R/I_e$. More generally, whenever every object of $D$ is a quotient $M/N_j$ of
one fixed object $M$ (allowing $N_j=0$, i.e., $M$ itself) and every morphism is
the canonical projection, constant splines make the epimorphism hypothesis of
Theorem~\ref{thm:block-decomposition} automatic. We record both this general
condition and the stricter case in which every vertex carries $M$ itself;
generalized splines always satisfy the stricter condition, whereas extending
generalized splines need not.

\begin{definition}[Quotient coefficients]
\label{def:common-quotients}
A finite $J$-shaped diagram $D$ in an abelian category
$\mathcal A$ has \textbf{quotient coefficients} in an object $M$ if each
object $D(j)$ is the quotient $M/N_j=\coker(N_j\hookrightarrow M)$ by a
chosen subobject $N_j\subseteq M$, and each morphism $D(\alpha)$, for
$\alpha\colon i\to k$, is the canonical projection $M/N_i\to M/N_k$; in
particular $N_i\subseteq N_k$. It has \textbf{common quotient coefficients}
if moreover $N_v=0$ at every vertex object $v$ of $J$, so that $D(v)=M$ at
every vertex object and each edge object $e$ carries a quotient $M/N_e$; in
this case we call $N_e=\ker(M\twoheadrightarrow M/N_e)$ the \textbf{edge
kernel} at $e$ (generalizing the edge ideal $I_e\subseteq R$ of generalized
splines) and write $(M,M/N_e)$ for the coefficients.
\end{definition}

\begin{corollary}[Block decomposition for quotient coefficients]
\label{cor:common-quotient-blocks}
If $D$ has quotient coefficients, then every $\Delta_m$ in
Theorem~\ref{thm:block-decomposition} is an epimorphism, and hence
\[
H^1(D)\cong\bigoplus_{\beta\text{ a block}}H^1(U_\beta),
\]
which becomes $\bigoplus_\beta H^1(D_\beta)$ whenever every block is a
subcategory of $J$ (in particular, for every spline-shaped diagram).
\end{corollary}
\begin{proof}
On a spline open $W$, constant splines give a map
$\iota_W\colon M\to H^0(W)$, sending $m$ to its class in $X_D(\tilde v)$ at each
vertex $\tilde v$ of $W$. At every vertex $\tilde v$ of $W$, the composite
$\operatorname{ev}_{W,\tilde v}\circ\iota_W$ is the quotient map $M\to X_D(\tilde v)$,
which is an epimorphism. Thus, at each step, $\Delta_m\circ(\iota_{U_{\beta_m}},0)$
is an epimorphism, and so is $\Delta_m$.
\end{proof}

\section{Limits of modules over local rings}\label{sec:local-extending}

The preceding section worked in an arbitrary abelian category.
We now specialize to finite $J$-shaped diagrams of finite modules over a
commutative Noetherian local ring $A$. Such diagrams are the stalks of
diagrams of coherent sheaves, and Section~\ref{sec:localization-extending}
applies the results below one point at a time. For spline-shaped diagrams these are
results about extending generalized splines, to which we return in Section~\ref{sec:extending-generalized-splines}.

The author's preprint~\cite{stoltz2025local} collects core results of the homological theory of local rings and discusses their connection with generalized splines at greater length.

We proceed from general estimates to exact formulas as hypotheses are added, working throughout with the reduced objects $\reduced{\mathbb S_D(D)}$, $\reduced{\mathbb V_D(D)}$, $\reduced{\mathbb E_D(D)}$, $\reduced{\overline{\mathbb S_D(D)}\,}$, and $\reduced{\underline{\mathbb S_D(D)}}$; because the reduction $\reduction\colon\mathbb S_D(D)\xrightarrow{\sim}\reduced{\mathbb S_D(D)}$ is an isomorphism (Theorem~\ref{prop:reduced-complex}), every depth, projective-dimension, and freeness result below holds identically for the unreduced limit $\mathbb S_D(D)$. Lemma~\ref{prop:depth} gives symmetric two-sided depth and projective-dimension bounds relating $\reduced{\mathbb S_D(D)}$ and the failed cosplines $\reduced{\underline{\mathbb S_D(D)}}\cong H^1(D)$ (Corollary~\ref{thm:failed-cosplines}), and Lemma~\ref{prop:exact-depth} records when those depth bounds snap into equality. Two exact formulas follow under complementary hypotheses: Theorem~\ref{thm:common-quotient-depth} for common quotient coefficients, and Theorem~\ref{thm:free-vertex-pd} for modules that are free at the vertex objects and of projective dimension at most one at the edge objects. The second is the local form of Theorem~B.

\subsection{Depth and projective-dimension bounds}

The potential and copotential sequences combine with the Depth Lemma
and Auslander--Buchsbaum to control depth and projective dimension.
We use the conventions $\operatorname{depth}_A(0)=+\infty$ and
$\pd_A(0)=-\infty$. The depth of a finite direct sum is the minimum
of the depths of its summands, and its projective dimension is the maximum of
their projective dimensions. Throughout this subsection, we write $s$, $v$, $e$, $\overline{s}$, and
$\underline{s}$ for the depths over $A$ of $\reduced{\mathbb S_D(D)}$,
$\reduced{\mathbb V_D(D)}$, $\reduced{\mathbb E_D(D)}$,
$\reduced{\overline{\mathbb S_D(D)}\,}$, and $\reduced{\underline{\mathbb S_D(D)}}$,
and $s'$, $v'$, $e'$, $\overline{s}'$, and $\underline{s}'$ for their
projective dimensions. We begin with the general inequalities obtained
directly by chaining the potential and copotential exact sequences.

\begin{lemma}[Depth and projective-dimension bounds]
\label{prop:depth}
Let $D$ be a finite $J$-shaped diagram of finite modules
over a Noetherian local ring $A$. Then
\begin{align*}
\operatorname{depth}_A \reduced{\mathbb S_D(D)}&\ge
 \min\bigl\{\operatorname{depth}_A \reduced{\mathbb V_D(D)},\,
        1+\operatorname{depth}_A \reduced{\mathbb E_D(D)},\,
        2+\operatorname{depth}_A \reduced{\underline{\mathbb S_D(D)}}\bigr\},\\
2+\operatorname{depth}_A \reduced{\underline{\mathbb S_D(D)}}&\ge
 \min\bigl\{1+\operatorname{depth}_A \reduced{\mathbb V_D(D)},\,
        2+\operatorname{depth}_A \reduced{\mathbb E_D(D)},\,
        \operatorname{depth}_A \reduced{\mathbb S_D(D)}\bigr\},\\[4pt]
\pd_A \reduced{\mathbb S_D(D)}&\le
 \max\bigl\{\pd_A \reduced{\mathbb V_D(D)},\,
        \pd_A \reduced{\mathbb E_D(D)}-1,\,
        \pd_A \reduced{\underline{\mathbb S_D(D)}}-2\bigr\},\\
\pd_A \reduced{\underline{\mathbb S_D(D)}}-2&\le
 \max\bigl\{\pd_A \reduced{\mathbb V_D(D)}-1,\,
        \pd_A \reduced{\mathbb E_D(D)}-2,\,
        \pd_A \reduced{\mathbb S_D(D)}\bigr\},
\end{align*}
with infinite projective dimensions allowed. In particular,
$\reduced{\mathbb S_D(D)}$ has finite projective dimension whenever
$\reduced{\mathbb V_D(D)}$, $\reduced{\mathbb E_D(D)}$, and
$\reduced{\underline{\mathbb S_D(D)}}$ do (and conversely for
$\reduced{\underline{\mathbb S_D(D)}}$ whenever $\reduced{\mathbb V_D(D)}$,
$\reduced{\mathbb E_D(D)}$, and $\reduced{\mathbb S_D(D)}$ do).
\end{lemma}
\begin{proof}
Recall the potential and copotential sequences:
\begin{align*}
0&\longrightarrow \reduced{\mathbb S_D(D)}\longrightarrow \reduced{\mathbb V_D(D)}\longrightarrow \reduced{\overline{\mathbb S_D(D)}\,}\longrightarrow0,\\
0&\longrightarrow \reduced{\overline{\mathbb S_D(D)}\,}\longrightarrow \reduced{\mathbb E_D(D)}\longrightarrow \reduced{\underline{\mathbb S_D(D)}}\longrightarrow0.
\end{align*}
By the Depth Lemma~\cite[\href{https://stacks.math.columbia.edu/tag/00LX}{Tag~00LX}]{stacks-project}
and projective-dimension bounds~\cite[\href{https://stacks.math.columbia.edu/tag/065S}{Tag~065S}]{stacks-project}
(valid even when a term vanishes or has infinite projective dimension, with
$+\infty-1=+\infty$ and $1+(-\infty)=-\infty$), the kernel estimates on these
two sequences are
\begin{align*}
s &\ge \min\{v,\,1+\overline{s}\}, & s' &\le \max\{v',\,\overline{s}'-1\},\\
\overline{s} &\ge \min\{e,\,1+\underline{s}\}, & \overline{s}' &\le \max\{e',\,\underline{s}'-1\}.
\end{align*}
Substituting the second row into the first yields
\begin{align*}
s &\ge \min\{v,\,1+\overline{s}\}
   \ge \min\bigl\{v,\,1+\min\{e,\,1+\underline{s}\}\bigr\}
   = \min\{v,\,1+e,\,2+\underline{s}\},\\
s' &\le \max\{v',\,\overline{s}'-1\}
    \le \max\bigl\{v',\,\max\{e',\,\underline{s}'-1\}-1\bigr\}
    = \max\{v',\,e'-1,\,\underline{s}'-2\}.
\end{align*}
Likewise, the quotient estimates on the same two sequences are
\begin{align*}
\overline{s} &\ge \min\{v,\,s-1\}, & \overline{s}' &\le \max\{v',\,1+s'\},\\
\underline{s} &\ge \min\{e,\,\overline{s}-1\}, & \underline{s}' &\le \max\{e',\,1+\overline{s}'\}.
\end{align*}
Substituting the first row into the second yields
\begin{align*}
\underline{s} &\ge \min\{e,\,\overline{s}-1\}
               \ge \min\bigl\{e,\,\min\{v,\,s-1\}-1\bigr\}
               = \min\{v-1,\,e,\,s-2\},\\
\underline{s}' &\le \max\{e',\,1+\overline{s}'\}
                \le \max\bigl\{e',\,1+\max\{v',\,1+s'\}\bigr\}
                = \max\{1+v',\,e',\,2+s'\}.
\end{align*}
Adding $2$ to the depth inequality and subtracting $2$ from the
projective-dimension inequality yields the remaining two bounds.
\end{proof}

Notice the one-unit shift between the forward and backward depth bounds of
Lemma~\ref{prop:depth}: the vertex and edge floors rise by~$1$ from
$(v,\,1+e)$ to $(v+1,\,2+e)$. When $e\ge v-1$, the edge term drops out of both
minimums, and under one additional hypothesis the two inequalities sandwich $s$
into an exact equality.

\begin{lemma}[Strict depth drop and exact depth]
\label{prop:exact-depth}
Let $D$ be a finite $J$-shaped diagram of finite modules
over a Noetherian local ring $A$, and suppose
$\operatorname{depth}_A \reduced{\mathbb E_D(D)}\ge \operatorname{depth}_A \reduced{\mathbb V_D(D)}-1$.
\begin{enumerate}[label=(\alph*)]
\item\label{prop:exact-depth:drop}
If $\operatorname{depth}_A \reduced{\underline{\mathbb S_D(D)}}\le \operatorname{depth}_A \reduced{\mathbb V_D(D)}-2$, then
\[
\operatorname{depth}_A \reduced{\mathbb S_D(D)}=2+\operatorname{depth}_A \reduced{\underline{\mathbb S_D(D)}}.
\]
\item\label{prop:exact-depth:formula}
If $\operatorname{depth}_A \reduced{\mathbb S_D(D)}\le \operatorname{depth}_A \reduced{\mathbb V_D(D)}$, then
\[
\operatorname{depth}_A \reduced{\mathbb S_D(D)}
 =\min\bigl\{\operatorname{depth}_A \reduced{\mathbb V_D(D)},\,2+\operatorname{depth}_A \reduced{\underline{\mathbb S_D(D)}}\bigr\}.
\]
This upper bound holds whenever $\operatorname{depth}_A \reduced{\mathbb V_D(D)}=\dim A$
and $\reduced{\mathbb S_D(D)}\ne0$, or whenever $\reduced{\mathbb S_D(D)}$ contains a nonzero direct summand of
depth $\operatorname{depth}_A \reduced{\mathbb V_D(D)}$.
\end{enumerate}
\end{lemma}
\begin{proof}
If $\reduced{\mathbb V_D(D)}=0$, then $v=+\infty$, so $e\ge v-1$ forces
$e=+\infty$ and hence $\reduced{\mathbb E_D(D)}=0$; all terms then vanish and
both assertions hold with every depth equal to $+\infty$. Assume now that
$\reduced{\mathbb V_D(D)}\ne0$, so $v$ is finite.

By Lemma~\ref{prop:depth}, the edge-depth hypothesis $e\ge v-1$ (so $1+e\ge v$
and $2+e\ge v+1$) knocks the edge term out of both depth bounds:
\begin{align*}
s &\ge \min\{v,\,1+e,\,\underline{s}+2\} = \min\{v,\,\underline{s}+2\},\\
\underline{s}+2 &\ge \min\{v+1,\,2+e,\,s\} = \min\{v+1,\,s\}.
\end{align*}
For~\ref{prop:exact-depth:drop}, when $\underline{s}\le v-2$ we have
$\underline{s}+2\le v<v+1$, which knocks the vertex term out of both bounds
in turn:
\begin{align*}
s &\ge \min\{v,\,\underline{s}+2\} = \underline{s}+2
  &&(\text{since }\underline{s}+2\le v),\\
\underline{s}+2 &\ge \min\{v+1,\,s\} = s
  &&(\text{since }\underline{s}+2<v+1\text{ rules out }v+1),
\end{align*}
giving $\underline{s}+2\le s\le\underline{s}+2$, and hence $s=\underline{s}+2$.

For~\ref{prop:exact-depth:formula}, if $\underline{s}\le v-2$
then~\ref{prop:exact-depth:drop} gives
$s=\underline{s}+2=\min\{v,\,\underline{s}+2\}$; if $\underline{s}\ge v-1$,
then the first inequality gives $s\ge v$, which combines with the hypothesis
$s\le v$ to yield $s=v=\min\{v,\,\underline{s}+2\}$. Finally, $s\le v$ holds
whenever $v=\dim A$ and $\reduced{\mathbb S_D(D)}\ne0$ (every nonzero finite
$A$-module has depth at most $\dim A$), and whenever $\reduced{\mathbb S_D(D)}$
has a direct summand of depth $v$ (depth takes the minimum over direct
summands).
\end{proof}

In practice, the two depth ingredients in Lemma~\ref{prop:exact-depth}
behave very differently. The edge-depth hypothesis is often easy to verify
directly. For example, if $A$ is Cohen--Macaulay and an ideal $I$ of $A$ is
generated by a nonzerodivisor in the maximal ideal, the regular-element
depth formula~\cite[\href{https://stacks.math.columbia.edu/tag/090R}{Tag~090R}]{stacks-project}
gives
\[
\operatorname{depth}_A(A/I)=\operatorname{depth}A-1=\dim A-1,
\]
and any nonempty finite direct sum of such quotients has the same depth
because depth takes the minimum over summands. In particular, for
generalized splines on a graph with at least one edge, with vertex modules $A$ and such principal edge ideals,
the reduced edge module meets the edge-depth hypothesis of
Lemma~\ref{prop:exact-depth} with equality. Controlling the failed
cospline module $\reduced{\underline{\mathbb S_D(D)}}$ is the harder part.
Corollary~\ref{thm:failed-cosplines} identifies $\reduced{\underline{\mathbb S_D(D)}}$ with
$H^1(D)$, making it accessible to the Leray cover and block decomposition
of Section~\ref{sec:homological-structure} as well as the explicit
cohomology results of Section~\ref{sec:spline-shaped-quotients}.
Accordingly, we state the remaining formulas directly in terms of $H^1(D)$.

\subsection{Exact depth and projective-dimension formulas}

We now turn the bounds of the preceding subsection into exact formulas in two
complementary settings: common quotient coefficients (via
Lemma~\ref{prop:exact-depth}\ref{prop:exact-depth:formula}) and free reduced
vertex modules (via the projective-dimension bounds of Lemma~\ref{prop:depth}
directly). First, for common quotient coefficients in $M$, the constant splines
embed $M$ as a direct summand of $\reduced{\mathbb S_D(D)}$, supplying the
depth upper bound of Lemma~\ref{prop:exact-depth}\ref{prop:exact-depth:formula}
without requiring $M$ to be free.

\begin{theorem}[Exact depth for common quotient coefficients]
\label{thm:common-quotient-depth}
Let $A$ be a Noetherian local ring and $D$ a finite $J$-shaped diagram
with common quotient coefficients in $M$, where $J$ is nonempty and $M$ is
a nonzero finite $A$-module. Suppose
\[
\operatorname{depth}_A(M/N_e)\ge \operatorname{depth}_A M-1
\qquad\text{for every edge object }e.
\]
Then
\[
\operatorname{depth}_A \reduced{\mathbb S_D(D)}
 =\min\bigl\{\operatorname{depth}_A M,\,2+\operatorname{depth}_A H^1(D)\bigr\}.
\]
\end{theorem}
\begin{proof}
Every edge object receives an arrow from a vertex object,
so, as $J$ is nonempty, the reduced
vertex module is a nonempty finite direct sum of copies of $M$. The
reduced edge module is the direct sum of one copy of $M$ for each nonidentity
arrow into a vertex object, and of $(M/N_e)^{\oplus(r-1)}$ for each edge object
$e$ receiving $r$ nonidentity arrows. Consequently,
\begin{align*}
\operatorname{depth}_A\reduced{\mathbb V_D(D)}&=\operatorname{depth}_A M,\\
\operatorname{depth}_A\reduced{\mathbb E_D(D)}
 &\ge\min\bigl\{\operatorname{depth}_A M,\,
   \min_e\operatorname{depth}_A(M/N_e)\bigr\}\ge \operatorname{depth}_A M-1.
\end{align*}
To apply Lemma~\ref{prop:exact-depth}\ref{prop:exact-depth:formula},
it remains to check $\operatorname{depth}_A \reduced{\mathbb S_D(D)}\le \operatorname{depth}_A M$.
Assigning $m\in M$ to every vertex object defines
a constant spline in $\reduced{\mathbb S_D(D)}=\ker\rho_D$. Write
$\operatorname{ev}_v\colon\reduced{\mathbb S_D(D)}\to M$ for the label of a spline at a vertex object $v$. The resulting map
$\iota\colon M\to\reduced{\mathbb S_D(D)}$ satisfies
\[
\operatorname{ev}_v\circ\iota=\mathrm{id}_M
\qquad\text{for every vertex object }v.
\]
Thus $M$ is a direct summand of $\reduced{\mathbb S_D(D)}$, giving the required upper
bound $\operatorname{depth}_A \reduced{\mathbb S_D(D)}\le \operatorname{depth}_A M$.
Lemma~\ref{prop:exact-depth}\ref{prop:exact-depth:formula} and
Corollary~\ref{thm:failed-cosplines} therefore yield
\[
\operatorname{depth}_A \reduced{\mathbb S_D(D)}
 =\min\bigl\{\operatorname{depth}_A M,\,2+\operatorname{depth}_A H^1(D)\bigr\}.\qedhere
\]
\end{proof}

\begin{corollary}[Projective dimension via Auslander--Buchsbaum]
\label{cor:common-quotient-pd}
In the setting of Theorem~\ref{thm:common-quotient-depth}, suppose that
$\reduced{\mathbb S_D(D)}$ and $H^1(D)$ have finite projective dimension over
$A$ (for instance, when $M$, $\reduced{\mathbb E_D(D)}$, and $H^1(D)$ have
finite projective dimension, or when $A$ is regular local). Then
\[
\pd_A \reduced{\mathbb S_D(D)}=\max\bigl\{\pd_A M,\,\pd_A H^1(D)-2\bigr\}.
\]
In particular, $\reduced{\mathbb S_D(D)}$ is free over $A$ if and only if $M$
is free and $\pd_A H^1(D)\le2$.
\end{corollary}
\begin{proof}
Note that when $M$, $\reduced{\mathbb E_D(D)}$, and $H^1(D)$ have finite
projective dimension, so does $\reduced{\mathbb S_D(D)}$ by
Lemma~\ref{prop:depth}. As shown in the proof of
Theorem~\ref{thm:common-quotient-depth}, $M$ is a nonzero direct summand of
$\reduced{\mathbb S_D(D)}$, so $\reduced{\mathbb S_D(D)}\ne0$ and $M$ also has
finite projective dimension. The Auslander--Buchsbaum formula~\cite[\href{https://stacks.math.columbia.edu/tag/090V}{Tag~090V}]{stacks-project}
gives $\pd_A N=\operatorname{depth}A-\operatorname{depth}_A N$ for every
nonzero finite module $N$ of finite projective dimension (and holds for $N=0$
under our conventions $\operatorname{depth}_A(0)=+\infty$ and
$\pd_A(0)=-\infty$). Applying this to Theorem~\ref{thm:common-quotient-depth}
yields
\begin{align*}
\pd_A \reduced{\mathbb S_D(D)}
 &=\operatorname{depth}A-\operatorname{depth}_A \reduced{\mathbb S_D(D)}\\
 &=\operatorname{depth}A-\min\{\operatorname{depth}_A M,\,2+\operatorname{depth}_A H^1(D)\}\\
 &=\max\{\pd_A M,\,\operatorname{depth}A-2-\operatorname{depth}_A H^1(D)\}\\
 &=\max\{\pd_A M,\,\pd_A H^1(D)-2\}.
\end{align*}
Since $M\ne0$, we have $\pd_A M\ge0$, so this maximum is zero exactly
when $\pd_A M=0$ and $\pd_A H^1(D)\le2$. Over the local ring $A$, a
nonzero finite module has projective dimension zero if and only if it is
free.
\end{proof}

In Corollary~\ref{cor:common-quotient-pd}, the term $\pd_A M$ records the projective dimension already forced by the constant-spline summand: $\pd_A \reduced{\mathbb S_D(D)}\ge\pd_A M$. When $M$ is free, this term vanishes. If we drop the common-quotient structure and allow arbitrary morphisms, constant splines are no longer available to embed a vertex module as a direct summand. Assuming instead that the reduced vertex module is free and the reduced edge module has projective dimension at most one, the two projective-dimension bounds of Lemma~\ref{prop:depth} sandwich $\pd_A\reduced{\mathbb S_D(D)}$ directly without Auslander--Buchsbaum or edge-depth hypotheses. The resulting theorem is the local form of Theorem~B.

\begin{theorem}[Projective dimension and freeness with a free reduced vertex module]
\label{thm:free-vertex-pd}
Let $A$ be a Noetherian local ring and $D$ a finite $J$-shaped diagram of
finite $A$-modules such that $\reduced{\mathbb V_D(D)}$ is free and
$\pd_A\reduced{\mathbb E_D(D)}\le1$ (for instance, when $D(v)$ is free at every
vertex object $v$ and $\pd_A D(e)\le1$ at every edge object $e$). With infinite
projective dimensions allowed:
\begin{enumerate}[label=(\alph*)]
\item\label{thm:free-vertex-pd:formula} If $\reduced{\mathbb S_D(D)}\ne0$, then
\[
\pd_A \reduced{\mathbb S_D(D)}=\max\bigl\{0,\,\pd_A H^1(D)-2\bigr\}.
\]
\item\label{thm:free-vertex-pd:free} In all cases (including
$\reduced{\mathbb S_D(D)}=0$),
\[
\reduced{\mathbb S_D(D)}\text{ is free over }A\iff\pd_A H^1(D)\le2.
\]
\end{enumerate}
\end{theorem}
\begin{proof}
Using the projective-dimension shorthand $s'$, $v'$, $e'$, $\underline{s}'$ of
the preceding subsection (with $\underline{s}'=\pd_A H^1(D)$ by
Corollary~\ref{thm:failed-cosplines}), the hypotheses give $v'\le0$ and
$e'\le1$ (so $e'-1\le0$, $v'-1\le-1$, and $e'-2\le-1$). Lemma~\ref{prop:depth}
therefore yields
\begin{align*}
s' &\le \max\{v',\,e'-1,\,\underline{s}'-2\} \le \max\{0,\,\underline{s}'-2\},\\
\underline{s}'-2 &\le \max\{v'-1,\,e'-2,\,s'\} \le \max\{-1,\,s'\}.
\end{align*}
For~\ref{thm:free-vertex-pd:formula}, if $\reduced{\mathbb S_D(D)}\ne0$, then
$s'\ge0>-1$, so the second bound knocks out $-1$ to give
$\underline{s}'-2\le s'$, and hence $\max\{0,\,\underline{s}'-2\}\le s'$.
Combined with the first bound,
\[
\max\{0,\,\underline{s}'-2\}\le s'\le\max\{0,\,\underline{s}'-2\},
\]
proving $s'=\max\{0,\,\underline{s}'-2\}$.

For~\ref{thm:free-vertex-pd:free}, when $\reduced{\mathbb S_D(D)}\ne0$,
part~\ref{thm:free-vertex-pd:formula} gives $s'=0$ (freeness over the local
ring $A$) if and only if $\underline{s}'\le2$. When
$\reduced{\mathbb S_D(D)}=0$, we have $s'=-\infty$, so the second bound
immediately gives $\underline{s}'-2\le-1$, that is, $\underline{s}'\le1\le2$,
and both sides of the equivalence hold.
\end{proof}

\section{Stalks and limits of coherent sheaves}\label{sec:localization-extending}

An inventory of the results so far: in any abelian category we have the
potential and copotential exact sequences, together with the identification
of failed cosplines $\reduced{\underline{\mathbb S_D(D)}}$ as spline sheaf cohomology $H^1(D)$. Over a Noetherian local
ring, those sequences yield depth and projective-dimension estimates for
$\reduced{\mathbb S_D(D)}$---and hence, via the reduction isomorphism
$\mathbb S_D(D)\cong\reduced{\mathbb S_D(D)}$, for the limit $\mathbb S_D(D)$---that
sharpen into exact formulas under hypotheses on the reduced
vertex and edge modules. We now pass from a single local ring to a ringed
space $(X,\mathcal O_X)$, applying the local theory one stalk at a time.
First, we show that taking stalks commutes with both the limit and its
cohomology, so the results of Section~\ref{sec:local-extending} apply
directly to each stalk diagram $D_x$. For coherent sheaves, this yields a
local-freeness criterion for $\mathbb S_D(D)$ and completes the proof of Theorem~B;
for finite modules over a Noetherian ring, it gives tests for projectivity
and freeness. We then introduce local determining subgraphs to decompose
$H^1(D)_x$ into smaller summands; for spline-shaped diagrams locally
determined by cactus forests, Section~\ref{sec:spline-shaped-quotients}
uses this decomposition to give explicit cycle-quotient formulas for the depth
and projective dimension of the stalks $\mathbb S_D(D)_x$ and for the local
freeness of $\mathbb S_D(D)$.

\subsection{Stalks, local freeness, and flatness}

A finite $J$-shaped diagram $D$ of $\mathcal O_X$-modules is a diagram in the abelian category of $\mathcal O_X$-modules, so Section~\ref{sec:homological-structure} applies to it, and $\mathbb S_D(D)$, $\reduced{\mathbb S_D(D)}$, and $H^1(D)$ are again $\mathcal O_X$-modules. For a point $x\in X$, we write $D_x$ for the diagram of stalks at $x$, a finite $J$-shaped diagram of $\mathcal O_{X,x}$-modules.

\begin{proposition}[Stalks and localization]
\label{prop:localization}
Let $(X,\mathcal O_X)$ be a ringed space, $D$ a finite $J$-shaped
diagram of $\mathcal O_X$-modules, and $x$ a point of $X$. Then there are
canonical isomorphisms of $\mathcal O_{X,x}$-modules
\[
\mathbb S_D(D)_x\cong \mathbb S_{D_x}(D_x),\qquad
\reduced{\mathbb S_D(D)}_x\cong \reduced{\mathbb S_{D_x}(D_x)},\qquad
H^i(D)_x\cong H^i(D_x)\quad(i\ge0).
\]
Likewise, let $R$ be a commutative ring, $D$ a finite $J$-shaped
diagram of $R$-modules, and $\mathfrak p$ a prime ideal of $R$, and write
$D_{\mathfrak p}=R_{\mathfrak p}\otimes_R D$ for the diagram obtained by
localizing every module and morphism of $D$. Then
\[
\mathbb S_D(D)_{\mathfrak p}\cong \mathbb S_{D_{\mathfrak p}}(D_{\mathfrak p}),\qquad
\reduced{\mathbb S_D(D)}_{\mathfrak p}\cong \reduced{\mathbb S_{D_{\mathfrak p}}(D_{\mathfrak p})},\qquad
H^i(D)_{\mathfrak p}\cong H^i(D_{\mathfrak p})\quad(i\ge0),
\]
and the same isomorphisms hold after any flat base change $R\to B$.
\end{proposition}
\begin{proof}
Because $D$ is finite, the global section objects $\mathbb V_D(D)$
and $\mathbb E_D(D)$ are finite direct sums, so taking stalks commutes
with them. Taking stalks is exact, so it also preserves the kernel and
cokernel of the unreduced differential $\delta_D$, which
Theorem~\ref{thm:cohomology} identifies with $\mathbb S_D(D)$ and $H^1(D)$;
for $i\ge2$ both sides vanish by Theorem~\ref{thm:cohomology}.
Likewise, taking stalks commutes with the finite direct sums forming
$\reduced{\mathbb V_D(D)}$ and $\reduced{\mathbb E_D(D)}$ (using the same
reference arrows $\alpha_e$) and preserves the kernel of $\rho_D$, giving
$\reduced{\mathbb S_D(D)}_x\cong\reduced{\mathbb S_{D_x}(D_x)}$
(compatible with $\mathbb S_D(D)_x\cong\mathbb S_{D_x}(D_x)$ via the reduction
isomorphism of Theorem~\ref{prop:reduced-complex}). The same
argument applies to localization at $\mathfrak p$, and it uses only
that $R_{\mathfrak p}$ is flat over $R$, so it applies to any flat base
change $R\to B$.
\end{proof}

Under the correspondence $M\mapsto\widetilde{M}$ between $R$-modules and
quasi-coherent $\mathcal O_{\Spec R}$-modules, the localization isomorphisms in
Proposition~\ref{prop:localization} are the stalk isomorphisms on $X=\Spec R$
(purely at the level of modules). Below, ringed-space statements specialize to
a diagram $D$ of $R$-modules in this way, with the primes $\mathfrak p\in\Spec R$
as points and the localizations $D_{\mathfrak p}$ as stalks.

To apply Section~\ref{sec:local-extending} at a point $x\in X$, we need the
stalk $\mathcal O_{X,x}$ to be a Noetherian local ring and each stalk
$D(j)_x$ to be a finite module over it. The finiteness condition holds
whenever $D$ consists of coherent $\mathcal O_X$-modules, since coherent
sheaves are locally finitely generated; moreover, coherent
$\mathcal O_X$-modules form an abelian subcategory closed under kernels
and cokernels~\cite[\href{https://stacks.math.columbia.edu/tag/01BY}{Tag~01BY}]{stacks-project},
so $\mathbb S_D(D)$, $\reduced{\mathbb S_D(D)}$, and $H^1(D)$ remain coherent. Whenever the structure sheaf
$\mathcal O_X$ is itself coherent, the coherent $\mathcal O_X$-modules are
precisely the sheaves of finite
presentation~\cite[\href{https://stacks.math.columbia.edu/tag/01BZ}{Tag~01BZ}]{stacks-project},
which in particular include all locally free sheaves of finite rank. Every
locally Noetherian
scheme~\cite[\href{https://stacks.math.columbia.edu/tag/01XZ}{Tag~01XZ}]{stacks-project}
and every complex analytic
space~\cite[Chapter~2, \S\S2 and~5]{grauert1984coherent} has both a coherent structure sheaf and
Noetherian local stalks. In the affine case $X=\Spec R$ for a commutative
Noetherian ring $R$, the coherent $\mathcal O_X$-modules correspond to the
finite
$R$-modules~\cite[\href{https://stacks.math.columbia.edu/tag/01XZ}{Tag~01XZ}]{stacks-project}.

\begin{theorem}[Limits of coherent sheaves]
\label{thm:extending-generalized-splines}
Let $(X,\mathcal O_X)$ be a ringed space whose stalks are Noetherian local
rings, and let $D$ be a finite $J$-shaped diagram of coherent
$\mathcal O_X$-modules. Suppose $D(v)$ is locally free at every vertex
object $v$, and $\pd_{\mathcal O_{X,x}}D(e)_x\le1$
at every edge object $e$ and every point $x$. Then the limit $\mathbb S_D(D)$
is locally free if and only if
\[
\pd_{\mathcal O_{X,x}}H^1(D)_x\le2
\quad\text{for every point }x\in X.
\]
In particular, let $R$ be a commutative Noetherian ring, and let $D$ be a
finite $J$-shaped diagram of finite $R$-modules whose vertex modules are
projective and whose edge modules have projective dimension at most one. Then $\mathbb S_D(D)$ is projective over $R$
if and only if
\[
\pd_{R_{\mathfrak m}}H^1(D)_{\mathfrak m}\le2
\quad\text{for every maximal ideal }\mathfrak m,
\]
and when $R=k[x_1,\ldots,x_n]$ for a field $k$, $\mathbb S_D(D)$ is free over $R$ if
and only if this condition holds.
\end{theorem}
\begin{proof}
Fix a point $x$ and let $A=\mathcal O_{X,x}$. The stalks of coherent
sheaves are finite $A$-modules, so $D_x$ is a finite $J$-shaped diagram of
finite $A$-modules. Its reduced vertex module
$\reduced{\mathbb V_{D_x}(D_x)}$, the sum of the $D(v)_x$ over the vertex
objects $v$, is free over $A$. The summands of
$\reduced{\mathbb E_{D_x}(D_x)}$ are the free modules $D(v)_x$ at the
nonidentity arrows into vertex objects, and $(D(e)_x)^{\oplus(r-1)}$ at each
edge object $e$ receiving $r$ nonidentity arrows, so
\[
\pd_A\reduced{\mathbb E_{D_x}(D_x)}\le1.
\]
These are the hypotheses of Theorem~\ref{thm:free-vertex-pd}.
Using Proposition~\ref{prop:localization} and the reduction isomorphism
$\mathbb S_{D_x}(D_x)\cong\reduced{\mathbb S_{D_x}(D_x)}$ of Theorem~\ref{prop:reduced-complex}
to identify the reduced spline and cohomology modules of $D_x$ with the stalks
$\mathbb S_D(D)_x$ and $H^1(D)_x$, that criterion reads
\[
\mathbb S_D(D)_x\text{ is free over }A
\iff\pd_A H^1(D)_x\le2.
\]
The sheaf $\mathbb S_D(D)$ is coherent, hence of finite presentation~\cite[\href{https://stacks.math.columbia.edu/tag/01BW}{Tag~01BW}]{stacks-project},
and a sheaf of finite presentation whose stalk at $x$ is free is free on a
neighborhood of $x$~\cite[\href{https://stacks.math.columbia.edu/tag/0B8J}{Tag~0B8J}]{stacks-project}.
So $\mathbb S_D(D)$ is locally free exactly when all of its stalks are free, which
proves the first assertion.

For the second, fix a maximal ideal $\mathfrak m$ and let
$A=R_{\mathfrak m}$. Finite projective modules become free over $A$, and
localization does not increase projective dimension, so the argument above,
with localization at $\mathfrak m$ in place of the stalk at $x$, gives
\[
\mathbb S_D(D)_{\mathfrak m}\text{ is free over }A
\iff\pd_A H^1(D)_{\mathfrak m}\le2.
\]
Because $\mathbb S_D(D)$ is the kernel of a map between finite $R$-modules and
$R$ is Noetherian, $\mathbb S_D(D)$ is finite and hence finitely presented.
The local criterion for projectivity~\cite[\href{https://stacks.math.columbia.edu/tag/00NX}{Tag~00NX}]{stacks-project}
gives
\begin{align*}
\mathbb S_D(D)\text{ is projective over }R
 &\iff \mathbb S_D(D)_{\mathfrak m}\text{ is free over }R_{\mathfrak m}
       \text{ for every maximal }\mathfrak m\\
 &\iff\pd_{R_{\mathfrak m}}H^1(D)_{\mathfrak m}\le2
       \text{ for every maximal }\mathfrak m.
\end{align*}
When $R=k[x_1,\ldots,x_n]$, Quillen--Suslin~\cite{quillen1976projective,suslin1976projective}
identifies finite projective $R$-modules with finite free $R$-modules.
\end{proof}

This completes the proof of Theorem~B: applying
Theorem~\ref{thm:free-vertex-pd} to each stalk diagram $D_x$ via
Proposition~\ref{prop:localization} and the reduction isomorphism
$\mathbb S_{D_x}(D_x)\cong\reduced{\mathbb S_{D_x}(D_x)}$ gives its stalkwise formula, and
the first assertion of Theorem~\ref{thm:extending-generalized-splines}
is its local-freeness criterion. As an immediate geometric application, we
characterize where the gluing morphism of a geometric spline-shaped diagram of
closed subschemes fails to be flat.

\begin{corollary}[Flatness of the gluing morphism]
\label{cor:spline-structure-flatness}
Let $X$ be a locally Noetherian scheme, and let
$\mathcal Z\colon J^{\mathrm{op}}\to\operatorname{Sch}\!/X$ be a finite geometric
spline-shaped diagram of $X$-schemes whose vertex objects are copies of $X$
(with structure morphism $\mathrm{id}_X$) and whose edge objects are closed
subschemes $i_e\colon Z_e\hookrightarrow X$ (so both incidence morphisms at
each edge are $i_e$). Let $D\colon J\to\operatorname{Coh}(\mathcal O_X)$ be the
dual algebraic spline-shaped diagram of pushforward structure sheaves, with
vertex sheaves $\mathcal O_X$, edge sheaves
$(i_e)_*\mathcal O_{Z_e}=\mathcal O_X/\mathcal I_{Z_e}$, and canonical quotient
maps. Under vertexwise operations, $\reduced{\mathbb S_D(D)}$ is a coherent
$\mathcal O_X$-algebra; write
\[
  \pi\colon Y:=\underline{\Spec}_X\,\reduced{\mathbb S_D(D)}\longrightarrow X
\]
for its relative spectrum.
\begin{enumerate}[label=(\alph*)]
\item\label{cor:spline-structure-flatness:gluing} The morphism
$\pi\colon Y\to X$ is finite and realizes the colimit of $\mathcal Z$ in the
category of affine $X$-schemes;\footnote{That is, $X$-schemes whose structure
morphism to $X$ is affine.} over each affine open $U\subseteq X$,
$\pi^{-1}(U)$ recovers the scheme-theoretic gluing of~\cite{stoltz2025scheme}.
\item\label{cor:spline-structure-flatness:flat} Suppose
$\pd_{\mathcal O_{X,x}}(\mathcal O_X/\mathcal I_{Z_e})_x\le1$ for every edge
object $e$ and every $x\in X$ (for instance, when each $Z_e$ is an effective
Cartier divisor). Then the locus of points $x\in X$ over which
$\pi\colon Y\to X$ fails to be flat is
\[
  \bigl\{x\in X : \pd_{\mathcal O_{X,x}} H^1(D)_x>2\bigr\}.
\]
\end{enumerate}
\end{corollary}
\begin{proof}
For~\ref{cor:spline-structure-flatness:gluing}, $\reduced{\mathbb S_D(D)}=\ker\rho_D$
is a coherent $\mathcal O_X$-submodule of $\mathcal O_X^{\operatorname{Vert}(J)}$.
Because the quotient maps $\mathcal O_X\to\mathcal O_X/\mathcal I_{Z_e}$ are
$\mathcal O_X$-algebra homomorphisms, vertexwise multiplication makes
$\reduced{\mathbb S_D(D)}$ a coherent $\mathcal O_X$-subalgebra (as in
Corollary~\ref{cor:element-labelings}\ref{prop:yoneda-operations}), realizing
the limit $\varprojlim_J D$ in quasi-coherent $\mathcal O_X$-algebras. Since
the relative spectrum functor $\underline{\Spec}_X(-)$ gives an antiequivalence
between quasi-coherent $\mathcal O_X$-algebras and affine $X$-schemes~\cite[\href{https://stacks.math.columbia.edu/tag/01SA}{Tag~01SA}]{stacks-project},
and $\reduced{\mathbb S_D(D)}$ is coherent,
$\pi\colon Y=\underline{\Spec}_X\,\reduced{\mathbb S_D(D)}\to X$ is a finite morphism with
$\pi_*\mathcal O_Y=\reduced{\mathbb S_D(D)}$ that realizes the colimit of
$\mathcal Z$ in affine $X$-schemes. Over any affine open $U=\Spec R\subseteq X$,
quasi-coherence of $\mathcal I_{Z_e}$ gives
$\Gamma(U,\mathcal O_X/\mathcal I_{Z_e})=R/\mathcal I_{Z_e}(U)$, so
$\pi^{-1}(U)=\Spec\bigl(\reduced{\mathbb S_D(D)}(U)\bigr)$ is the spectrum of
the generalized spline ring over $R$ with edge ideals $\mathcal I_{Z_e}(U)$,
recovering the scheme-theoretic gluing of~\cite{stoltz2025scheme}.

For~\ref{cor:spline-structure-flatness:flat}, fix $x\in X$ and set
$A=\mathcal O_{X,x}$. Because $\pi$ is finite, it is flat over $x$ (that is,
at every point of $\pi^{-1}(x)$) if and only if the finite $A$-module
$(\pi_*\mathcal O_Y)_x=\reduced{\mathbb S_D(D)}_x$ is flat---equivalently,
free---over $A$. The vertex stalks of $D_x$ are free and its edge stalks have
projective dimension at most one, so Proposition~\ref{prop:localization} and
Theorem~\ref{thm:free-vertex-pd}\ref{thm:free-vertex-pd:free} applied to $D_x$
show that $\reduced{\mathbb S_D(D)}_x$ is free if and only if
$\pd_A H^1(D)_x\le2$, giving the stated non-flat locus.
\end{proof}

\subsection{Determining subgraphs}

Returning to general finite diagrams, Theorem~B holds regardless of the
shape of $J$, leaving us with the task of computing
$\pd_{\mathcal O_{X,x}}H^1(D)_x$ at each point $x\in X$. Locally at $x$,
however, the computation often simplifies: an edge object whose stalk
vanishes there imposes no compatibility condition, so the limit and its
cohomology split over the components left after deleting these trivial
edges, each of which is easier to handle. The
remainder of this section makes this decomposition precise.

In~\cite[Definition~6]{stoltz2025scheme}, a subgraph $H$ of an edge-labeled
graph $G$ \emph{partially determines} $G$ when every edge with exactly one
endpoint in $H$ is trivial, that is, labeled by $R$, so that its edge module
$R/R$ vanishes. Trivial edges appear after localization, which is the sense in
which a graph is ``locally determined by'' subgraphs
in~\cite[\S4]{stoltz2025scheme}. The next definition extends this notion
to finite $J$-shaped diagrams of $\mathcal O_X$-modules.

\begin{definition}[Determining subgraphs]
\label{def:determining-subgraphs}
Let $(X,\mathcal O_X)$ be a ringed space, $D$ a finite $J$-shaped diagram of
$\mathcal O_X$-modules, and $x\in X$. An edge object $e$ of $J$ is
\textbf{trivial at $x$} if $D(e)_x=0$. Delete from the graph of $D$ every edge
object trivial at $x$ together with all arrows into it; the connected
components of the resulting graph that contain at least one arrow are the
\textbf{determining subgraphs} of $D$ at $x$.
\end{definition}

By construction, every arrow with exactly one endpoint in a determining
subgraph targets a trivial edge object, so each determining subgraph partially
determines $D_x$ in the sense of~\cite{stoltz2025scheme}.

\begin{example}[Localizing a diagram and fading out trivial edge objects]
\label{ex:determining-subgraphs}
Let $R=k[x,y]$ and consider the spline-shaped diagram $D$ of $R$-modules on the
left below, built on a triangle $u$--$v$--$w$ with a pendant edge $w$--$z$.
Localize at the maximal ideal $\mathfrak p=(x,y)$, setting $A:=R_{\mathfrak p}$
and applying $A\otimes_R -$ to obtain $D_{\mathfrak p}$. Because
$x-1,y-1\notin\mathfrak p$ become units in $A$, the two edge objects $R/(x-1)$
and $R/(y-1)$ tensor to $0$ and become trivial at $\mathfrak p$, while
$A\otimes_R R/(x)=A/(x)$ and $A\otimes_R R/(y)=A/(y)$ survive:
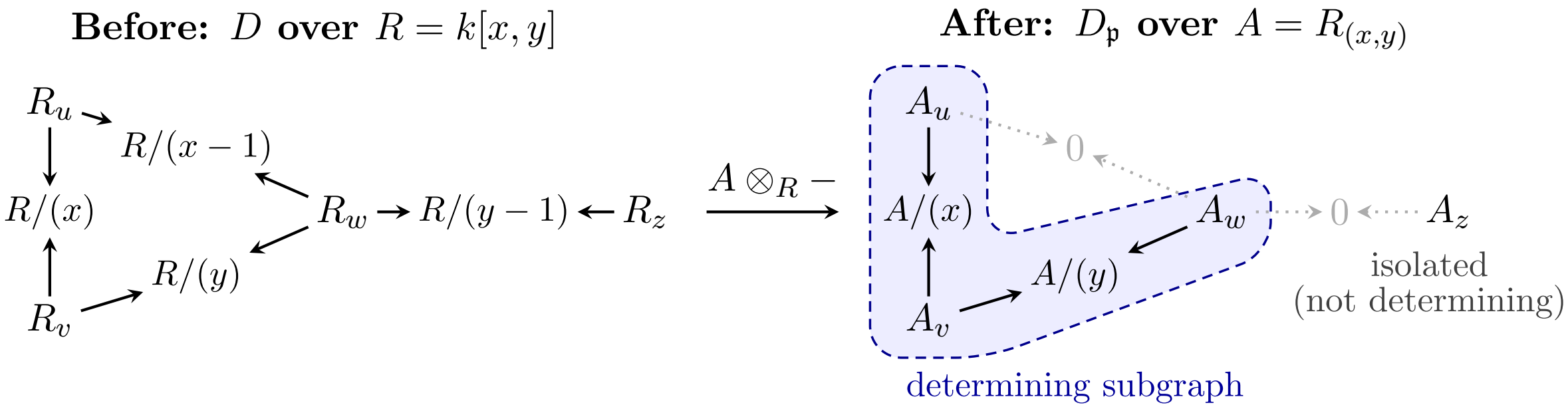
\[
\begin{tikzpicture}[>=stealth,x=0.94cm,y=0.98cm,font=\small,
  vtx/.style={inner sep=2pt},
  edgeobj/.style={inner sep=2pt,font=\footnotesize},
  trivobj/.style={inner sep=2pt,text=gray!65},
  alive/.style={->,thick,black},
  faded/.style={->,dotted,thick,gray!65}]
  \begin{scope}
    \node[font=\small\bfseries] at (2.8,2.95) {Before: $D$ over $R=k[x,y]$};
    \node[vtx]     (u1)  at (0,2.2)     {$R_u$};
    \node[vtx]     (v1)  at (0,0)       {$R_v$};
    \node[vtx]     (w1)  at (3.1,1.1)   {$R_w$};
    \node[vtx]     (z1)  at (6.3,1.1)   {$R_z$};
    \node[edgeobj] (uv1) at (0,1.1)     {$R/(x)$};
    \node[edgeobj] (vw1) at (1.55,0.45) {$R/(y)$};
    \node[edgeobj] (uw1) at (1.55,1.75) {$R/(x-1)$};
    \node[edgeobj] (wz1) at (4.7,1.1)   {$R/(y-1)$};
    \draw[alive] (u1) -- (uv1); \draw[alive] (v1) -- (uv1);
    \draw[alive] (v1) -- (vw1); \draw[alive] (w1) -- (vw1);
    \draw[alive] (u1) -- (uw1); \draw[alive] (w1) -- (uw1);
    \draw[alive] (w1) -- (wz1); \draw[alive] (z1) -- (wz1);
  \end{scope}
  \draw[->,thick] (6.95,1.1) -- node[above,font=\small] {$A\otimes_R -$} (8.35,1.1);
  \begin{scope}[shift={(9.3,0)}]
    \node[font=\small\bfseries] at (2.6,2.95) {After: $D_{\mathfrak p}$ over $A=R_{(x,y)}$};
    \path[fill=blue!7,draw=blue!55!black,densely dashed,line width=0.65pt,rounded corners=9pt]
      (-0.62,2.58) -- (0.62,2.58) -- (0.62,0.82) -- (3.62,1.50)
      -- (3.62,0.68) -- (0.62,-0.38) -- (-0.62,-0.38) -- cycle;
    \node[vtx]     (u2)  at (0,2.2)     {$A_u$};
    \node[vtx]     (v2)  at (0,0)       {$A_v$};
    \node[vtx]     (w2)  at (3.1,1.1)   {$A_w$};
    \node[vtx]     (z2)  at (5.5,1.1)   {$A_z$};
    \node[edgeobj] (uv2) at (0,1.1)     {$A/(x)$};
    \node[edgeobj] (vw2) at (1.55,0.45) {$A/(y)$};
    \node[trivobj] (uw2) at (1.55,1.75) {$0$};
    \node[trivobj] (wz2) at (4.35,1.1)  {$0$};
    \draw[alive] (u2) -- (uv2); \draw[alive] (v2) -- (uv2);
    \draw[alive] (v2) -- (vw2); \draw[alive] (w2) -- (vw2);
    \draw[faded] (u2) -- (uw2); \draw[faded] (w2) -- (uw2);
    \draw[faded] (w2) -- (wz2); \draw[faded] (z2) -- (wz2);
    \node[font=\footnotesize,text=blue!60!black] at (1.55,-0.68) {determining subgraph};
    \node[font=\footnotesize,text=black!75,align=center] at (5.3,0.35) {isolated\\[-2pt](not determining)};
  \end{scope}
\end{tikzpicture}
\]
Deleting the dotted trivial edge objects and their incoming arrows breaks the
triangle open into the path $u$--$v$--$w$, which is the single determining
subgraph of $D$ at $\mathfrak p$. The vertex $z$ is left isolated (no surviving
arrows), so it is not a determining subgraph; in
Lemma~\ref{prop:determining-summands} below, it contributes a free summand
$A_z$ to $\mathbb S_D(D)_{\mathfrak p}$ and nothing to $H^1(D)_{\mathfrak p}$.
\end{example}

\begin{lemma}[Determining summands]
\label{prop:determining-summands}
Let $(X,\mathcal O_X)$ be a ringed space, $D$ a finite $J$-shaped
diagram of $\mathcal O_X$-modules, and $x\in X$. Let $H_{x,i}$ be the
determining subgraphs of $D$ at $x$, let $V^0_x$ be the set of vertex objects
of $J$ lying in no $H_{x,i}$ (the isolated vertices of the pruned graph), and
set $D_{x,i}:=D_x|_{H_{x,i}}$. Then each $H_{x,i}$ is a full subcategory of
$J$, and
\begin{align*}
\mathbb S_D(D)_x
 &\cong
 \underbrace{\bigoplus_{v\in V^0_x}D(v)_x}
             _{\text{trivial summand}}
 \;\oplus\;
 \underbrace{\bigoplus_i \mathbb S_{D_{x,i}}(D_{x,i})}
             _{\text{determining summand}},\\
H^1(D)_x
 &\cong\bigoplus_i H^1(D_{x,i}).
\end{align*}
\end{lemma}
\begin{proof}
If $j,k\in H_{x,i}$, then $k$ is not a trivial edge object, so every arrow
$j\to k$ in $J$ survives deletion and lies in the same connected component
$H_{x,i}$. Thus each $H_{x,i}$ is a full subcategory of $J$, and
$D_{x,i}=D_x|_{H_{x,i}}$ is a finite diagram in its own right. Every
nontrivial edge object receives a surviving arrow and therefore belongs to
some $H_{x,i}$; every surviving object outside all $H_{x,i}$ is an isolated
vertex object $v\in V^0_x$ (carrying no surviving arrows, and in particular no
nonidentity endomorphism). Every remaining object of $J$ is a trivial edge
object $e$ with $D(e)_x=0$, and every deleted arrow targets one.

In the unreduced complex of $D_x$, each trivial edge object $e$ and each
completed edge over a deleted arrow into $e$ carries stalk $D(e)_x=0$ and
contributes a zero summand. Every surviving completed edge (and every
duplicate endomorphism vertex $j'$) has its endpoints in a single $H_{x,i}$,
so the unreduced complex splits as a direct sum of two-term complexes:
\[
\bigl(\mathbb V_{D_x}(D_x)\xrightarrow{\delta_{D_x}}\mathbb E_{D_x}(D_x)\bigr)
 \cong
 \Bigl(\bigoplus_{v\in V^0_x}D(v)_x\xrightarrow{\ 0\ }0\Bigr)
 \oplus
 \bigoplus_i\bigl(\mathbb V_{D_{x,i}}(D_{x,i})\xrightarrow{\delta_{D_{x,i}}}\mathbb E_{D_{x,i}}(D_{x,i})\bigr).
\]
Taking kernels and cokernels, Theorem~\ref{thm:cohomology} identifies $\ker$
with limits $\mathbb S$ and $\coker$ with $H^1$, giving
\[
\mathbb S_{D_x}(D_x)\cong\bigoplus_{v\in V^0_x}D(v)_x\oplus\bigoplus_i\mathbb S_{D_{x,i}}(D_{x,i}),
\qquad
H^1(D_x)\cong\bigoplus_i H^1(D_{x,i}).
\]
Applying Proposition~\ref{prop:localization} ($\mathbb S_{D_x}(D_x)\cong\mathbb S_D(D)_x$
and $H^1(D_x)\cong H^1(D)_x$) yields the stated decompositions.
\end{proof}

For generalized splines over a ring $R$, the trivial summand is one copy of $R_{\mathfrak p}$ for each isolated vertex after deleting the trivial edges, and Lemma~\ref{prop:determining-summands} makes the decomposition of~\cite[Theorem~4]{stoltz2025scheme} precise by indexing its determining summands over the remaining connected components: each vertex contributes once, and every nontrivial edge object is retained.

Since the projective dimension of a finite direct sum is the maximum over its summands, the criterion of Theorem~\ref{thm:extending-generalized-splines} can be checked one determining subgraph at a time: $\pd_{\mathcal O_{X,x}}H^1(D)_x\le2$ exactly when $\pd_{\mathcal O_{X,x}}H^1(D_{x,i})\le2$ for every $i$. Section~\ref{sec:spline-shaped-quotients} computes these pieces when they are cactus forests.

\section{Spline-shaped diagrams with common quotient coefficients}\label{sec:spline-shaped-quotients}

We now compute first cohomology explicitly for a class of spline-shaped
diagrams, first on single edges, cycles, and cactus forests, and then one
point at a time. Let $D$ be a finite algebraic spline-shaped diagram in an
abelian category, with labeled graph $G$. By
Lemma~\ref{lem:reduced-incidence}\ref{lem:reduced-incidence:spline},
Theorem~\ref{prop:reduced-complex}, and
Corollary~\ref{thm:failed-cosplines}, $\reduced{\mathbb S_D(D)}\cong\mathbb S_D(D)$
and $\reduced{\underline{\mathbb S_D(D)}}\cong H^1(D)$ are the kernel
and cokernel of the reduced complex
$\bigoplus_vD(v)\xrightarrow{\rho_D}\bigoplus_eD(e)$. By
Definition~\ref{def:common-quotients}, $D$ has common quotient coefficients
$(M,M/N_e)$ when every vertex object is $M$, each edge object is $M/N_e$ with
edge kernel $N_e=\ker\pi_e\subseteq M$, and both incidence morphisms of each
edge are the canonical projection $\pi_e\colon M\to M/N_e$; we write element
chases via the module embedding of Proposition~\ref{prop:module-embedding}.

\subsection{Edges, cycles, and cactus forests}

We first make the cactus-forest terminology precise. A \textbf{cactus
forest} is a graph each of whose connected components is either an isolated
vertex or assembled from single edges and cycles (including loops and pairs
of parallel edges) by joining each new piece to the preceding union at a
single vertex. Following Definition~\ref{def:determining-subgraphs}, a
finite $J$-shaped diagram $D$ of $\mathcal O_X$-modules is \textbf{locally
determined by cactus forests} if at every point $x\in X$ its determining
subgraphs are cactus forests, or equivalently, if deleting the trivial
edge objects at $x$ and the arrows into them from the graph of $D$
leaves a cactus forest. When $D$ is a diagram of $R$-modules, it suffices
to check this condition at the maximal ideals. For any primes
$\mathfrak p\subseteq\mathfrak m$ and any edge object $e$, the module
$D(e)_{\mathfrak p}$ is a localization of $D(e)_{\mathfrak m}$, so every
edge object trivial at $\mathfrak m$ remains trivial at $\mathfrak p$;
the surviving graph at $\mathfrak p$ is therefore obtained from the one at
$\mathfrak m$ by further deletions, which preserve the cactus-forest
property.

For a spline-shaped diagram, two graphs are in play: its labeled graph $G$
(Section~\ref{sec:spline-diagrams}, matching the underlying graph of
generalized and extending generalized splines in the literature) and the graph
of $D$ (Section~\ref{sec:homological-structure}, on which block decompositions,
determining subgraphs, and cactus forests were defined). The next lemma
translates between them, so that throughout this section graph-theoretic terms
can refer directly to $G$.

\begin{lemma}[The graph of a spline-shaped diagram]
\label{lem:spline-shaped-graph}
Let $D$ be a finite algebraic spline-shaped diagram with labeled graph $G$.
\begin{enumerate}[label=(\alph*)]
\item The graph of $D$ is obtained from $G$ by subdividing each edge once
(inserting the edge object $e$ on edge $e$). Its cycles and cactus property
correspond to those of $G$, and so do its blocks, except that each bridge $e$
of $G$ splits at the midpoint vertex $e$ into two bridge blocks.
\item Suppose $D$ is a diagram of $\mathcal O_X$-modules on a ringed space
$(X,\mathcal O_X)$, and let $x\in X$. The determining subgraphs of $D$ at $x$
are obtained by subdividing each edge once in the connected components of the
subgraph of $G$ formed by the edges $e$ with $D(e)_x\ne0$ and their endpoints,
and the restriction of $D_x$ to each of them is a spline-shaped diagram with
that component as labeled graph. In particular, $D$ is locally determined by
cactus forests if and only if, at every point $x\in X$, these edges form a
cactus forest.
\end{enumerate}
\end{lemma}
\begin{proof}
The graph of $D$ has the vertex and edge objects as its vertices and the
incidence morphisms as its arrows. Each edge $e$ of $G$ becomes the two arrows
$\partial_1e\to e\leftarrow\partial_2e$, so the graph of $D$ is obtained from
$G$ by subdividing each edge once. Subdividing each edge once preserves cycles
(turning a loop at $v$ into a two-cycle $v\rightrightarrows e$), the cactus
property, and blocks, except that the two halves of a bridge become separate
bridge blocks. For~(b), deleting the trivial edge objects and their incoming
arrows deletes from $G$ the edges $e$ with $D(e)_x=0$ together with both of
their incidence morphisms. Definition~\ref{def:determining-subgraphs} gives the
rest.
\end{proof}

We start with the two building blocks of a cactus forest: a single nonloop edge and a single cycle.

\begin{proposition}[A nonloop edge]
\label{prop:edge-cohomology}
Let $D$ be a spline-shaped diagram with common quotient coefficients
$(M,M/N_e)$ whose labeled graph is a single nonloop edge $e$. Then
\[
\mathbb S_D(D)\cong\reduced{\mathbb S_D(D)}\cong M\oplus N_e,\qquad H^1(D)=0.
\]
\end{proposition}
\begin{proof}
Let $u\ne v$ be the two endpoints of $e$. Since $\ker\pi_e=N_e$, a pair
$(a_u,a_v)\in M\oplus M$ lies in $\reduced{\mathbb S_D(D)}=\ker\rho_D$ if and
only if $a_v-a_u\in N_e$. For $a\in M$ and $n\in N_e$, the maps
\begin{align*}
M\oplus N_e &\longrightarrow \reduced{\mathbb S_D(D)}, & (a,n) &\longmapsto (a,a+n),\\
\reduced{\mathbb S_D(D)} &\longrightarrow M\oplus N_e, & (a_u,a_v) &\longmapsto (a_u,a_v-a_u)
\end{align*}
are mutually inverse isomorphisms, and Theorem~\ref{prop:reduced-complex}
gives $\mathbb S_D(D)\cong\reduced{\mathbb S_D(D)}$. Moreover, the potential
difference morphism
\[
\rho_D\colon M\oplus M\longrightarrow M/N_e,\qquad
(a_u,a_v)\longmapsto\pi_e(a_u)-\pi_e(a_v)
\]
is an epimorphism: because $u\ne v$, $a_u$ and $a_v$ vary independently in
$M$, so already $(a_u,0)\mapsto\pi_e(a_u)$ is epic. Thus
Corollary~\ref{thm:failed-cosplines} gives $H^1(D)\cong\coker\rho_D=0$.
\end{proof}

\begin{proposition}[A cycle]
\label{prop:cycle-cohomology}
Let $D$ be a spline-shaped diagram with common quotient coefficients
$(M,M/N_e)$ whose labeled graph is a cycle $C$, and let
$N_C=\sum_{e\in C}N_e\subseteq M$ denote the sum of the edge kernels along $C$.
Then
\[
H^1(D)\cong M/N_C.
\]
In the labeled graph, a loop is a cycle of length one, and two parallel
edges between distinct vertices form a cycle of length two.
\end{proposition}
\begin{proof}
Order the cycle consecutively as $v_1,e_1,v_2,\ldots,v_r,e_r,v_{r+1}=v_1$
(with $a_{r+1}:=a_1$ below), and write $\pi_i\colon M\twoheadrightarrow M/N_{e_i}$
for the canonical projections. Reversing an edge only negates its component of
$\rho_D$, so we may assume $\partial_1e_i=v_i$ and $\partial_2e_i=v_{i+1}$.
The potential difference morphism
\[
\rho_D\colon M^{\oplus r}\longrightarrow\bigoplus_{i=1}^rM/N_{e_i},
\qquad (a_i)_i\longmapsto\bigl(\pi_i(a_i-a_{i+1})\bigr)_i
\]
sends vertex labels $a_i\in M$ to their differences modulo $N_{e_i}$. Since
$N_{e_i}\subseteq N_C$, each edge object projects canonically onto $M/N_C$ via
$p_i\colon M/N_{e_i}\twoheadrightarrow M/N_C$, satisfying $p_i\circ\pi_i=\pi_C$,
where $\pi_C\colon M\twoheadrightarrow M/N_C$ is the canonical projection.
Summing these projections around the cycle defines an epimorphism (already
epic on the first summand $p_1$)
\[
\theta\colon\bigoplus_{i=1}^rM/N_{e_i}\longrightarrow M/N_C,
\qquad (z_i)_i\longmapsto\sum_{i=1}^r p_i(z_i).
\]
By Corollary~\ref{thm:failed-cosplines},
$H^1(D)\cong\coker\rho_D=\bigl(\bigoplus_{i=1}^r M/N_{e_i}\bigr)/\im\rho_D$.
Since $\theta$ is an epimorphism, proving $\im\rho_D=\ker\theta$ by double
containment will induce the desired isomorphism
$H^1(D)\cong\coker\rho_D\xrightarrow{\sim}M/N_C$.

First, to show $\im\rho_D\subseteq\ker\theta$, take any element
$\rho_D\bigl((a_i)_i\bigr)\in\im\rho_D$ with $(a_i)_i\in M^{\oplus r}$.
Telescoping in $M$ gives
\begin{align*}
\theta\bigl(\rho_D((a_i)_i)\bigr)
  &= \sum_{i=1}^r p_i\bigl(\pi_i(a_i-a_{i+1})\bigr)\\
  &= \pi_C\!\left(\sum_{i=1}^r(a_i-a_{i+1})\right)\\
  &= \pi_C(0) = 0,
\end{align*}
so $\rho_D\bigl((a_i)_i\bigr)\in\ker\theta$.

Conversely, to show $\ker\theta\subseteq\im\rho_D$, take any
$(z_i)_i\in\ker\theta$, and choose lifts $q_i\in M$ with $\pi_i(q_i)=z_i$. Then
\begin{align*}
0 &= \theta\bigl((z_i)_i\bigr)\\
  &= \sum_{i=1}^r p_i\bigl(\pi_i(q_i)\bigr)\\
  &= \pi_C\!\left(\sum_{i=1}^r q_i\right),
\end{align*}
so $\sum_{i=1}^r q_i\in\ker\pi_C=N_C=\sum_{i=1}^r N_{e_i}$, and we can write
$\sum_{i=1}^r q_i=\sum_{i=1}^r n_i$ with $n_i\in N_{e_i}$. Replacing each lift
by $m_i:=q_i-n_i\in M$ preserves $\pi_i(m_i)=\pi_i(q_i)=z_i$ (since
$n_i\in N_{e_i}=\ker\pi_i$) while ensuring
\[
\sum_{i=1}^r m_i = 0.
\]
Define vertex labels recursively by
\[
a_1:=0,\qquad a_{i+1}:=a_i-m_i\quad(1\le i\le r).
\]
Because $\sum_{i=1}^r m_i=0$, the cycle closes at
$a_{r+1}=-\sum_{i=1}^r m_i=0=a_1$. For each $i$, we have $a_i-a_{i+1}=m_i$ and
hence $\pi_i(a_i-a_{i+1})=\pi_i(m_i)=z_i$, showing
$(z_i)_i=\rho_D\bigl((a_i)_i\bigr)\in\im\rho_D$. This establishes
$\im\rho_D=\ker\theta$, completing the proof. (This includes a loop, $r=1$,
where $\rho_D=0$ and $\theta=\mathrm{id}_{M/N_{e_1}}$.)
\end{proof}

\begin{corollary}[Cactus forests]
\label{cor:cactus}
Let $D$ be a spline-shaped diagram with common quotient coefficients whose
labeled graph is a cactus forest. Then
\[
H^1(D)\cong\bigoplus_{C\text{ a cycle block}}M/N_C.
\]
\end{corollary}
\begin{proof}
By Corollary~\ref{cor:common-quotient-blocks},
$H^1(D)\cong\bigoplus_\beta H^1(D_\beta)$ over the blocks $\beta$ of the graph
of $D$. By Lemma~\ref{lem:spline-shaped-graph}, these blocks are the isolated
vertices of $G$ (with $H^1=0$ by Proposition~\ref{lem:vertex-cohomology}), the
two halves of each bridge edge $e$ of $G$ (whose two summands sum to
$H^1(D_e)=0$ by Corollary~\ref{cor:common-quotient-blocks} and
Proposition~\ref{prop:edge-cohomology}), and the subdivided cycle blocks $C$ of
$G$ (each contributing $H^1(D_C)\cong M/N_C$ by
Proposition~\ref{prop:cycle-cohomology}).
\end{proof}

In particular, forests have $H^1(D)=0$ under the common quotient
hypothesis.

\subsection{Diagrams locally determined by cactus forests}

When a spline-shaped diagram with common quotient coefficients is locally
determined by cactus forests, Lemma~\ref{prop:determining-summands} and
Corollary~\ref{cor:cactus} express each stalk $H^1(D)_x$ as the direct sum of
the quotients $(M/N_C)_x$ over the cycle blocks $C$ of the determining
subgraphs at $x$---and these stalkwise maps in fact assemble into a global
isomorphism of sheaves. As in Section~\ref{sec:localization-extending}, we
state these results for coherent sheaves on a ringed space with Noetherian
local stalks, specializing to finite $R$-modules via $X=\Spec R$.

\begin{theorem}[Cohomology of diagrams locally determined by cactus forests]
\label{thm:local-cactus}
Let $(X,\mathcal O_X)$ be a ringed space whose stalks are Noetherian local
rings, $M$ a coherent $\mathcal O_X$-module, and $D$ a finite algebraic
spline-shaped diagram on a nonempty labeled graph $G$. Suppose $D$ has common
quotient coefficients $(M,M/N_e)$ with each edge kernel $N_e$ coherent and is
locally determined by cactus forests. Let $\mathcal C(G)$ be the set of simple
cycles of $G$ (including loops and pairs of parallel edges), and for
$C\in\mathcal C(G)$ write
\[
N_C:=\sum_{e\in C}N_e\subseteq M,\qquad T_C:=M/N_C
\]
for its \textbf{cycle submodule} and \textbf{cycle quotient}.
\begin{enumerate}[label=(\alph*)]
\item\label{thm:local-cactus:global} Restricting to each cycle
$C\in\mathcal C(G)$ and applying Proposition~\ref{prop:cycle-cohomology}
induces an isomorphism of $\mathcal O_X$-modules
\[
\Theta\colon H^1(D)\xrightarrow{\ \sim\ }\bigoplus_{C\in\mathcal C(G)}T_C.
\]
\item\label{thm:local-cactus:local} For every point $x\in X$, set
$A=\mathcal O_{X,x}$ and let $\mathcal C_x\subseteq\mathcal C(G)$ be the set
of cycle blocks of the determining subgraphs of $D$ at $x$. Then
\[
H^1(D)_x\cong\bigoplus_{C\in\mathcal C_x}(T_C)_x,
\]
and consequently
\[
\operatorname{depth}_A H^1(D)_x
 =\min_{C\in\mathcal C_x}\operatorname{depth}_A(T_C)_x,
\qquad
\pd_A H^1(D)_x
 =\max_{C\in\mathcal C_x}\pd_A(T_C)_x,
\]
where an empty minimum is $+\infty$ and an empty maximum is $-\infty$.
\end{enumerate}
\end{theorem}
\begin{proof}
For each simple cycle $C\in\mathcal C(G)$, its subgraph open
$U_C=X_{D_C}\subseteq X_D$ (Lemma~\ref{lem:block-opens}\ref{lem:block-opens:open})
yields a canonical restriction morphism
$\operatorname{res}_C\colon H^1(D)\to H^1(D_C)$ in the abelian category of
$\mathcal O_X$-modules. Composing with the isomorphism
$H^1(D_C)\xrightarrow{\sim}T_C$ of Proposition~\ref{prop:cycle-cohomology}
(applied in $\mathcal O_X$-modules) and assembling over the finite set
$\mathcal C(G)$ defines a morphism of $\mathcal O_X$-modules
\[
\Theta\colon H^1(D)\longrightarrow\bigoplus_{C\in\mathcal C(G)}T_C.
\]

Fix $x\in X$ and inspect the stalk morphism $\Theta_x$:
\begin{itemize}
\item If a cycle $C\in\mathcal C(G)$ contains an edge $e$ with
$(M/N_e)_x=0$, then $(N_e)_x=M_x$, forcing $(N_C)_x=M_x$ and hence
$(T_C)_x=0$.
\item The remaining simple cycles of $G$ are precisely those contained in the
subgraph of surviving edges (those with $(M/N_e)_x\ne0$). By
Lemma~\ref{lem:spline-shaped-graph}, that subgraph is a cactus forest; in a
cactus forest no two simple cycles share an edge, so its simple cycles are
exactly its cycle blocks, that is, $\mathcal C_x$.
\item Dropping the zero summands $(T_C)_x=0$ ($C\notin\mathcal C_x$),
Proposition~\ref{prop:localization} and exactness of taking stalks (giving
$(N_C)_x=\sum_{e\in C}(N_e)_x$) identify $\Theta_x$ with the restriction
$H^1(D_x)\to\bigoplus_{C\in\mathcal C_x}H^1((D_x)_C)$ composed with the
isomorphisms $H^1((D_x)_C)\xrightarrow{\sim}(T_C)_x$ of
Proposition~\ref{prop:cycle-cohomology}.
\end{itemize}
By Lemma~\ref{prop:determining-summands} and Corollary~\ref{cor:cactus}, that
restriction is an isomorphism, so $\Theta_x$ is an isomorphism at every stalk
$x\in X$. This proves both the stalk decomposition
in~\ref{thm:local-cactus:local} and that $\Theta$ is an isomorphism of
sheaves, proving~\ref{thm:local-cactus:global}. The depth and
projective-dimension formulas in~\ref{thm:local-cactus:local} follow
immediately because depth takes the minimum and projective dimension takes the
maximum over a finite direct sum (with $\operatorname{depth}_A0=+\infty$ and
$\pd_A0=-\infty$).
\end{proof}

With $H^1(D)_x$ expressed in terms of the cycle quotients $(T_C)_x$, we
substitute into the two local tracks of Sections~\ref{sec:local-extending}
and~\ref{sec:localization-extending}: the depth formula feeds into the
common-quotient depth identity of Theorem~\ref{thm:common-quotient-depth}
(under its edge-depth hypothesis), and the projective-dimension formula feeds
into the free-vertex projective-dimension and local-freeness criteria of
Theorems~\ref{thm:free-vertex-pd} and~\ref{thm:extending-generalized-splines}
(when $M$ is locally free and each edge quotient has stalkwise projective
dimension at most one).

\begin{corollary}[Local cactus depth]
\label{thm:local-cactus-depth}
In the setting of Theorem~\ref{thm:local-cactus}, fix
$x\in\operatorname{Supp}M$, let $A=\mathcal O_{X,x}$, and
suppose every edge $e$ in a determining subgraph at $x$
satisfies
$\operatorname{depth}_A(M/N_e)_x\ge \operatorname{depth}_A M_x-1$.
Then
\[
\operatorname{depth}_A \mathbb S_D(D)_x
 =\min\Bigl\{\operatorname{depth}_A M_x,\
       2+\min_{C\in\mathcal C_x}\operatorname{depth}_A(T_C)_x\Bigr\}.
\]
\end{corollary}
\begin{proof}
All edge quotients outside the determining subgraphs at $x$ vanish and hence
have depth $+\infty$, so the bound
$\operatorname{depth}_A(M/N_e)_x\ge\operatorname{depth}_A M_x-1$ holds for
every edge $e$ of $G$. The stalk diagram $D_x$ therefore has common quotient
coefficients $(M_x,M_x/(N_e)_x)$ with $M_x\ne0$ (as $x\in\operatorname{Supp}M$).
Proposition~\ref{prop:localization} and Theorem~\ref{prop:reduced-complex}
identify $\mathbb S_D(D)_x\cong\mathbb S_{D_x}(D_x)\cong\reduced{\mathbb S_{D_x}(D_x)}$
and $H^1(D)_x\cong H^1(D_x)$, so chaining
Theorem~\ref{thm:common-quotient-depth} and
Theorem~\ref{thm:local-cactus}\ref{thm:local-cactus:local} gives
\begin{align*}
\operatorname{depth}_A\mathbb S_D(D)_x
  &= \operatorname{depth}_A\reduced{\mathbb S_{D_x}(D_x)}\\
  &= \min\bigl\{\operatorname{depth}_A M_x,\,2+\operatorname{depth}_A H^1(D_x)\bigr\}
    &&\text{(Theorem~\ref{thm:common-quotient-depth})}\\
  &= \min\Bigl\{\operatorname{depth}_A M_x,\,2+\min_{C\in\mathcal C_x}\operatorname{depth}_A(T_C)_x\Bigr\}
    &&\text{(Theorem~\ref{thm:local-cactus}\ref{thm:local-cactus:local}).}\qedhere
\end{align*}
\end{proof}

\begin{corollary}[Projective dimension and freeness from cycle quotients]
\label{thm:local-cactus-pd}
In the setting of Theorem~\ref{thm:local-cactus}, suppose
$M$ is locally free and $\pd_{\mathcal O_{X,x}}(M/N_e)_x\le1$ for every
edge $e$ and every point $x$.
\begin{enumerate}[label=(\alph*)]
\item\label{thm:local-cactus-pd:local}
For every point $x\in\operatorname{Supp}M$, with
$A=\mathcal O_{X,x}$,
\[
\pd_A \mathbb S_D(D)_x
 =\max\Bigl\{0,\ \max_{C\in\mathcal C_x}\pd_A(T_C)_x-2\Bigr\},
\]
with infinite projective dimensions allowed. In particular,
$\mathbb S_D(D)_x$ is free over $A$ if and only if
$\pd_A(T_C)_x\le2$ for every $C\in\mathcal C_x$;
when no cycle block survives at $x$, the inner maximum is
$-\infty$ and $\mathbb S_D(D)_x$ is free.
\item\label{thm:local-cactus-pd:global}
Globally, $\mathbb S_D(D)$ is locally free if and only if
\[
\pd_{\mathcal O_{X,x}}(T_C)_x\le2
 \quad\text{for every point }x
 \text{ and every }C\in\mathcal C_x.
\]
For a commutative Noetherian ring $R$, when $M$ is a finite projective
$R$-module with $\pd_R(M/N_e)\le1$ for every edge $e$, the module
$\mathbb S_D(D)$ is projective over $R$ (and
free over $R$ when $R=k[x_1,\ldots,x_n]$ for a field $k$) if and only if
\[
\pd_{R_{\mathfrak m}}(T_C)_{\mathfrak m}\le2
 \quad\text{for every maximal ideal }\mathfrak m
 \text{ and every }C\in\mathcal C_{\mathfrak m}.
\]
\end{enumerate}
\end{corollary}
\begin{proof}
At any $x\in\operatorname{Supp}M$, let $A=\mathcal O_{X,x}$.
The reduced vertex module is a finite direct sum of copies of the
nonzero free module $M_x$, and
$\pd_A\reduced{\mathbb E_{D_x}(D_x)}=\max_e\pd_A(M/N_e)_x\le1$.
The constant-spline summand $M_x$ makes
$\mathbb S_D(D)_x\cong\reduced{\mathbb S_{D_x}(D_x)}$ nonzero, so
Theorem~\ref{thm:free-vertex-pd}, with
Proposition~\ref{prop:localization} and Theorem~\ref{prop:reduced-complex},
and the projective-dimension formula of Theorem~\ref{thm:local-cactus}
give
\[
\pd_A \mathbb S_D(D)_x
 =\max\{0,\,\pd_A H^1(D)_x-2\}
 =\max\Bigl\{0,\ \max_{C\in\mathcal C_x}\pd_A(T_C)_x-2\Bigr\}.
\]
This maximum vanishes if and only if every cycle quotient at
$x$ has projective dimension at most two,
proving~\ref{thm:local-cactus-pd:local}. Outside
$\operatorname{Supp}M$, all coefficient modules vanish and the condition
is vacuous, so Theorem~\ref{thm:extending-generalized-splines}
yields~\ref{thm:local-cactus-pd:global}: its first part for the
coherent sheaves, and its second part, at the maximal ideals, for the
modules.
\end{proof}

\section{Extending and ordinary generalized splines}\label{sec:extending-generalized-splines}

We now return to the splines with which the paper began. Recall from
Section~\ref{sec:spline-diagrams} that the extending generalized splines of
Dilaver and Alt{\i}nok~\cite{dilaver2025extending,dilaver2026modules} on a
finite graph $G$ are given by an $R$-module $M_v$ at each vertex, an
$R$-module $M_e$ at each edge, and homomorphisms
$\varphi_{e,i}\colon M_{\partial_ie}\to M_e$, and that these are the data of
a finite algebraic spline-shaped diagram $D$ of $R$-modules whose labeled
graph is $G$. Sections~\ref{sec:vertex-labelings}
to~\ref{sec:spline-shaped-quotients} therefore apply to $D$, and this
section reads off what they say, first for extending generalized splines
and then for multivariate generalized splines.

\subsection{Extending generalized splines}

\begin{proposition}[Extending generalized splines as limits]
\label{prop:egs-dictionary}
Let $D$ be a finite algebraic spline-shaped diagram of $R$-modules, with
labeled graph $G$, vertex modules $M_v$, edge modules $M_e$, and incidence
morphisms $\varphi_{e,i}$.
\begin{enumerate}[label=(\alph*)]
\item\label{prop:egs-dictionary:limit} The reduction map $\reduction$
(given by the vertex projections) identifies the limit
$\mathbb S_D(D)$ with the reduced spline module
$\reduced{\mathbb S_D(D)}$, which is the module of extending generalized
splines on $G$.
\item\label{prop:egs-dictionary:complex} Its reduced complex is
the conventional complex
\[
0\longrightarrow\bigoplus_vM_v\xrightarrow{\ \rho_D\ }\bigoplus_eM_e\longrightarrow0,\qquad
\rho_D(s)_e=\varphi_{e,1}(s_{\partial_1e})-\varphi_{e,2}(s_{\partial_2e}),
\]
whose kernel is $\reduced{\mathbb S_D(D)}$ and whose cokernel, the module of
failed cosplines $\reduced{\underline{\mathbb S_D(D)}}$, is isomorphic to
$H^1(D)$.
\item\label{prop:egs-dictionary:quotients} Ordinary generalized
splines~\cite{gilbert2016generalized} over $R$ with edge ideals $I_e$ are
the case of common quotient coefficients $(M,M/N_e)$ with $M=R$ and
edge kernels $N_e=I_e$.
\end{enumerate}
\end{proposition}
\begin{proof}
Part~(a) is Corollary~\ref{cor:element-labelings} with $P=R$ together
with Theorem~\ref{prop:reduced-complex}; the vertex projections are
$R$-linear. Part~(b) is Lemma~\ref{lem:reduced-incidence},
Theorem~\ref{prop:reduced-complex}, and
Corollary~\ref{thm:failed-cosplines}. Part~(c) is
Definition~\ref{def:common-quotients}.
\end{proof}

\begin{corollary}[Projectivity and freeness]
\label{cor:egs-projective}
Let $R$ be a commutative Noetherian ring, and let $D$ be a finite algebraic
spline-shaped diagram of finite $R$-modules whose vertex modules are
projective and whose edge modules have projective dimension at most one.
\begin{enumerate}[label=(\alph*)]
\item\label{cor:egs-projective:global} The module $\reduced{\mathbb S_D(D)}$
of extending generalized splines is projective over $R$ if and only if
\[
\pd_{R_{\mathfrak m}}H^1(D)_{\mathfrak m}\le2
\quad\text{for every maximal ideal }\mathfrak m,
\]
and when $R=k[x_1,\ldots,x_n]$ for a field $k$, it is free over $R$ if and
only if this condition holds.
\item\label{cor:egs-projective:local} If $R$ is local and
$\reduced{\mathbb S_D(D)}\ne0$, then
\[
\pd_R\reduced{\mathbb S_D(D)}=\max\bigl\{0,\,\pd_RH^1(D)-2\bigr\}.
\]
\end{enumerate}
\end{corollary}
\begin{proof}
The vertex modules of $D$ sit at the vertex objects and the edge modules at
the edge objects, and $\reduced{\mathbb S_D(D)}\cong\mathbb S_D(D)$ by
Proposition~\ref{prop:egs-dictionary}\ref{prop:egs-dictionary:limit}.
Thus $D$ meets the module hypotheses of
Theorem~\ref{thm:extending-generalized-splines}, which
establishes part~\ref{cor:egs-projective:global}. When $R$ is local, the
projective vertex modules are free, so $D$ meets the hypotheses of
Theorem~\ref{thm:free-vertex-pd}\ref{thm:free-vertex-pd:formula}, which
establishes part~\ref{cor:egs-projective:local}.
\end{proof}

\begin{remark}[Payoff for extending generalized splines]
\label{rem:egs-payoff}
The brevity of the proof of Corollary~\ref{cor:egs-projective} reflects one of
the main payoffs of the general framework. Freeness is a central question for
generalized splines, and hence naturally for extending generalized splines as
well. Recent work of Dilaver and Alt{\i}nok~\cite{dilaver2026basis}
establishes determinantal basis criteria when the vertex modules are
principal ideals $m_vR$ and the edge modules are principal quotients
$R/r_eR$ over a GCD domain; to our knowledge, however, the extending
generalized splines literature has not previously used sheaf cohomology to
control projectivity, freeness, or projective dimension in the generality of
Corollary~\ref{cor:egs-projective}. Simply recognizing extending
generalized splines as a special case of finite spline-shaped diagrams
(Proposition~\ref{prop:egs-dictionary}) immediately transfers the machinery of
the spline site---its cohomology $H^1(D)$, Mayer--Vietoris and block
decompositions, and the homological theorems of
Sections~\ref{sec:local-extending} and~\ref{sec:localization-extending}---into
new structural results for the theory.
\end{remark}

For ordinary generalized splines over a ring $R$ with edge ideals $I_e$,
the cycle quotients are $R/I_C$ with $I_C=\sum_{e\in C}I_e$, so on a cactus
forest Corollary~\ref{cor:cactus} takes the form
\[
H^1(D)\cong\bigoplus_{C\text{ a cycle block}} R/I_C.
\]

\subsection{Multivariate generalized splines}

We now specialize to multivariate generalized splines over
$R=k[x_1,\ldots,x_n]$ (with $k$ a field throughout the rest of this
section), where principal edge ideals automatically satisfy the
projective-dimension bound required by Corollary~\ref{cor:egs-projective}.
A main motivation is Sar{\i}o{\u{g}}lan and Alt{\i}nok's
\emph{Multivariate generalized splines and syzygies on graphs}~\cite{altinok2024multivariate},
which investigates freeness through syzygies and graph decompositions.
Below, we combine spline cohomology with local determination by cactus
forests to derive freeness criteria, and then test them on three examples:
reinterpreting one of their examples, constructing a graph whose cactus
structure appears only locally, and showing that the Cohen--Macaulay
hypothesis in our height criterion cannot be dropped.

\begin{corollary}[Multivariate generalized splines]
\label{cor:multivariate}
Let $R=k[x_1,\ldots,x_n]$ for a field $k$, and let $G$ be a finite graph with
principal edge ideals $I_e$. Write $D$ for its spline-shaped diagram with
common quotient coefficients $(R,R/I_e)$
(Proposition~\ref{prop:egs-dictionary}\ref{prop:egs-dictionary:quotients}).
Then the module $\reduced{\mathbb S_D(D)}$ of generalized splines on $G$ is
free over $R$ if and only if
\[
\pd_{R_{\mathfrak m}}H^1(D)_{\mathfrak m}\le2
\quad\text{for every maximal ideal }\mathfrak m.
\]
\end{corollary}
\begin{proof}
The vertex modules of $D$ are free. For an edge ideal $I_e=(f)$,
the quotient $R/(f)$ is free if $f=0$ and zero if $f$ is a unit;
otherwise $f$ is a nonzerodivisor because $R$ is a domain, with free
resolution
\[
0\longrightarrow R\xrightarrow{\ f\ }R\longrightarrow R/(f)
 \longrightarrow0.
\]
In every case $\pd_R(R/I_e)\le1$, so $D$ meets the hypotheses of
Corollary~\ref{cor:egs-projective}\ref{cor:egs-projective:global},
which gives the stated cohomological criterion.
\end{proof}

The next corollary gives a new proof of the $k[x,y]$ case of~\cite[Corollary~4.2]{stoltz2025local}, where the argument used associated primes and depth. There the failed cospline module was bypassed; here it is constrained directly, as a module over a regular local ring of dimension two.

\begin{corollary}[Two-variable generalized splines]
\label{cor:two-variables}
Let $R=k[x,y]$ for a field $k$, and let $G$ be any finite graph with principal edge
ideals. Then its module of generalized splines is free over $R$.
\end{corollary}
\begin{proof}
Let $D$ be the spline-shaped diagram of $G$. By
Corollary~\ref{cor:multivariate}, it suffices to show
\[
\pd_{R_{\mathfrak m}}H^1(D)_{\mathfrak m}\le2
\quad\text{for every maximal ideal }\mathfrak m.
\]
Let $A=R_{\mathfrak m}$. This is a regular local ring of dimension two~\cite[\href{https://stacks.math.columbia.edu/tag/00OP}{Tag~00OP}]{stacks-project},
so its global dimension equals two~\cite[\href{https://stacks.math.columbia.edu/tag/00OC}{Tag~00OC}]{stacks-project}.
Consequently,
\[
\pd_A H^1(D)_{\mathfrak m}\le\dim A=2,
\]
which is the required bound.
\end{proof}

The two-variable conclusion holds for every finite graph. In particular, the
diamond reported as nonfree in~\cite[Example~5.4 of the arXiv version]{altinok2024multivariate}
has a free spline module by Corollary~\ref{cor:two-variables}. In more
variables, diagrams locally determined by cactus forests give explicit tests
in terms of their cycle ideals: an edge object $R/I_e$ is trivial at a
maximal ideal $\mathfrak m$ precisely when $I_e\not\subseteq\mathfrak m$, so
a cycle $C$ survives at $\mathfrak m$ only when its cycle ideal
$I_C=\sum_{e\in C}I_e$ lies in $\mathfrak m$.

\begin{corollary}[Cactus criteria for multivariate splines]
\label{cor:multivariate-cactus}
In the setting of Corollary~\ref{cor:multivariate}, suppose $D$ is
locally determined by cactus forests. For each maximal ideal $\mathfrak m$,
let $\mathcal C_{\mathfrak m}$ be the set of cycle blocks of the determining
subgraphs of $D$ at $\mathfrak m$, and for each $C\in\mathcal C_{\mathfrak m}$
write $I_{C,\mathfrak m}:=I_CR_{\mathfrak m}$ for the localized cycle ideal.
\begin{enumerate}[label=(\alph*)]
\item\label{cor:multivariate-cactus:pd}
The module $\reduced{\mathbb S_D(D)}$ of generalized splines is free over $R$
if and only if every pair $(\mathfrak m,C)$ with $C\in\mathcal C_{\mathfrak m}$
satisfies
\[
\pd_{R_{\mathfrak m}}(R_{\mathfrak m}/I_{C,\mathfrak m})\le2,
\quad\text{or equivalently}\quad
\operatorname{depth}_{R_{\mathfrak m}}(R_{\mathfrak m}/I_{C,\mathfrak m})\ge n-2.
\]
\item\label{cor:multivariate-cactus:height}
If every such quotient $R_{\mathfrak m}/I_{C,\mathfrak m}$ is
Cohen--Macaulay, then $\reduced{\mathbb S_D(D)}$ is free over $R$ if and only
if $\height(I_{C,\mathfrak m})\le2$ for every such pair $(\mathfrak m,C)$.
\item\label{cor:multivariate-cactus:regseq}
In particular, $\reduced{\mathbb S_D(D)}$ is free over $R$ whenever every
such ideal $I_{C,\mathfrak m}$ is generated by a regular sequence of length
at most two.
\end{enumerate}
\end{corollary}
\begin{proof}
The empty graph has zero spline and cohomology modules, so we may assume $G$
is nonempty. As verified in the proof of Corollary~\ref{cor:multivariate},
each principal edge quotient satisfies $\pd_R(R/I_e)\le1$; hence
Corollary~\ref{thm:local-cactus-pd}\ref{thm:local-cactus-pd:global} (with
$M=R$, $N_e=I_e$, and $\reduced{\mathbb S_D(D)}\cong\mathbb S_D(D)$ by
Proposition~\ref{prop:egs-dictionary}\ref{prop:egs-dictionary:limit}) gives
the projective-dimension criterion in~\ref{cor:multivariate-cactus:pd}.

Fix a maximal ideal $\mathfrak m$ and $C\in\mathcal C_{\mathfrak m}$, and let
$A=R_{\mathfrak m}$. Every edge of $C$ survives at $\mathfrak m$, so
$I_e\subseteq\mathfrak m$ for each $e\in C$; thus $I_{C,\mathfrak m}$ is
proper and $A/I_{C,\mathfrak m}\ne0$. Because $A$ is a regular local ring of
dimension $n$~\cite[\href{https://stacks.math.columbia.edu/tag/00OP}{Tag~00OP}]{stacks-project},
we have $\operatorname{depth}A=n$ and $\pd_A(A/I_{C,\mathfrak m})<\infty$, so
Auslander--Buchsbaum gives
\[
\pd_A(A/I_{C,\mathfrak m})=n-\operatorname{depth}_A(A/I_{C,\mathfrak m}).
\]
Hence $\pd_A(A/I_{C,\mathfrak m})\le2$ is equivalent to
$\operatorname{depth}_A(A/I_{C,\mathfrak m})\ge n-2$, completing the proof
of~\ref{cor:multivariate-cactus:pd}.

For~\ref{cor:multivariate-cactus:height}, if $A/I_{C,\mathfrak m}$ is
Cohen--Macaulay, then
\[
\operatorname{depth}_A(A/I_{C,\mathfrak m})
 =\dim(A/I_{C,\mathfrak m})
 =n-\height(I_{C,\mathfrak m}).
\]
Indeed, $A$ is regular, hence Cohen--Macaulay, and
$\dim A_{\mathfrak p}=\height\mathfrak p$, so
$\dim(A/\mathfrak p)=n-\height\mathfrak p$ for every prime $\mathfrak p$ of $A$~\cite[\href{https://stacks.math.columbia.edu/tag/00NA}{Tag~00NA}]{stacks-project};
taking the maximum over the minimal primes of $I_{C,\mathfrak m}$ gives the
second equality. Hence $\pd_A(A/I_{C,\mathfrak m})=\height(I_{C,\mathfrak m})$, and
part~\ref{cor:multivariate-cactus:pd} reduces to the stated height bound.

Finally, for~\ref{cor:multivariate-cactus:regseq}, if $I_{C,\mathfrak m}$ is
generated by a regular sequence of length $c\le2$ (automatically lying in
$\mathfrak m A$ because $I_{C,\mathfrak m}$ is proper), iterating the depth
drop modulo a regular element~\cite[\href{https://stacks.math.columbia.edu/tag/090R}{Tag~090R}]{stacks-project}
gives
\[
\operatorname{depth}_A(A/I_{C,\mathfrak m})=n-c\ge n-2,
\]
so part~\ref{cor:multivariate-cactus:pd} yields freeness.
\end{proof}

\begin{remark}[Comparison with DiPasquale's clique cochain complex]
\label{rem:dipasquale}
The projective gluing example from the introduction illustrates the structural
difference between DiPasquale's clique cochain
complex~\cite{dipasquale2017generalized}
and the two-term reduced complex of Theorem~\ref{prop:reduced-complex}. On an affine chart of $\mathbb P^3_k$ containing a point of
$Z=H_{12}\cap H_{23}\cap H_{31}$, let $R=k[x,y,z]$ be the coordinate ring and
let $I_{ij}\subset R$ denote the principal ideal defining $H_{ij}$ on that
chart. Since
the underlying graph is a triangle, DiPasquale's
construction~\cite[Definitions~2.8--2.9 of the arXiv
version]{dipasquale2017generalized} gives the cochain complex
\[
 0\longrightarrow R^3\longrightarrow
 R/I_{12}\oplus R/I_{23}\oplus R/I_{31}
 \longrightarrow R/(I_{12}+I_{23}+I_{31})\longrightarrow 0,
\]
whereas our reduced complex terminates in degree one. DiPasquale's
projective-dimension bound~\cite[Theorem~3.1 of the arXiv
version]{dipasquale2017generalized} requires the quotient associated to each
$i$-simplex (that is, each $(i+1)$-clique) to be Cohen--Macaulay of
codimension~$i$. When the three planes meet at a point, the quotient
$R/(I_{12}+I_{23}+I_{31})$ associated to the triangle ($i=2$) has codimension
three rather than two, so this hypothesis fails. In our construction, the same
quotient instead appears as $H^1(D)$ on the affine chart
(Proposition~\ref{prop:cycle-cohomology}), and localizing at the common point
gives projective dimension one by
Corollary~\ref{cor:egs-projective}\ref{cor:egs-projective:local} (and rules out
freeness via
Corollary~\ref{cor:multivariate-cactus}\ref{cor:multivariate-cactus:height}).
\end{remark}

\subsection{Examples}

\begin{example}[A three-variable cycle from the syzygy literature]
\label{ex:syzygy-cycle}
Over $R=k[x,y,z]$, consider the triangle with edge ideals
$(f),(g),(h)$, where
\[
f=x^3+yz^2,\qquad g=x^2+y^2,\qquad h=xz^2+y^3.
\]
This example from~\cite[Examples~3.2 and~5.9 of the arXiv
version]{altinok2024multivariate} has three linearly independent edge
labels but a free spline module. Because the triangle is a cactus forest
and $n=3$, Corollary~\ref{cor:multivariate-cactus}\ref{cor:multivariate-cactus:pd}
reduces freeness to checking that $\operatorname{depth}_A(A/I_{\mathfrak m})\ge1$
at every maximal ideal $\mathfrak m\supseteq I$, where $I=(f,g,h)$ is the
cycle ideal and $A=R_{\mathfrak m}$.

Substituting $g=x^2+y^2$ rewrites $f$ and $h$ as
\[
f=x\,g+y(z^2-xy),\qquad h=y\,g+x(z^2-xy),
\]
so $I=\bigl(x^2+y^2,\,x(z^2-xy),\,y(z^2-xy)\bigr)$. Setting
$J_1=(x^2+y^2,\,z^2-xy)$ and $J_2=(x,y)$, we claim that $I=J_1\cap J_2$.
The inclusion $I\subseteq J_1\cap J_2$ is immediate from the generators.
Conversely, if $p=a(x^2+y^2)+b(z^2-xy)\in J_2=(x,y)$, then
$b(z^2-xy)\in(x,y)$; modulo $(x,y)$ the factor $z^2-xy$ reduces to
$z^2\ne0$ in the domain $R/(x,y)\cong k[z]$, forcing $b\in(x,y)$ and hence
$p\in I$.

Now fix a maximal ideal $\mathfrak m\supseteq I$ and let $A=R_{\mathfrak m}$.
\begin{itemize}
\item \emph{Case $z\in\mathfrak m$.} We show that $z$ is a nonzerodivisor on
$R/I$, hence also on $A/I_{\mathfrak m}$, giving
$\operatorname{depth}_A(A/I_{\mathfrak m})\ge1$. Since $I=J_1\cap J_2$, the
map $R/I\hookrightarrow R/J_1\oplus R/J_2$ is injective, so it suffices that
$z$ is a nonzerodivisor on $R/J_2\cong k[z]$ (immediate) and on $R/J_1$.
Write $S=k[x,y]/(x^2+y^2)$. Because $z^2-xy$ is monic of degree two in $z$,
we have $R/J_1\cong S[z]/(z^2-xy)=S\oplus S\cdot z$, where multiplication by
$z$ sends $p_0+p_1z$ to $p_1xy+p_0z$. In the unique factorization domain
$k[x,y]$, both $x$ and $y$ are coprime to $x^2+y^2$, so $xy$ is a
nonzerodivisor in $S$; thus $z(p_0+p_1z)=0$ implies $p_0=p_1=0$.
\item \emph{Case $z\notin\mathfrak m$.} Because $J_1+J_2=(x,y,z^2)$ contains
the unit $z^2$ of $A$, one of $J_1A$ and $J_2A$ equals $A$, so
$I_{\mathfrak m}=J_1A\cap J_2A$ equals either $J_2A=(x,y)A$ or
$J_1A=(x^2+y^2,\,z^2-xy)A$. In either case, the proper ideal is generated by
a regular sequence of length two in $A$: both $(x,y)$ and
$(x^2+y^2,\,z^2-xy)$ are regular sequences in $R$ (as $z^2-xy$ is monic in
$z$ over $R/(x^2+y^2)$), so whichever lies in $\mathfrak m$ remains regular in $A$.
Iterating~\cite[\href{https://stacks.math.columbia.edu/tag/090R}{Tag~090R}]{stacks-project}
gives $\operatorname{depth}_A(A/I_{\mathfrak m})=3-2=1$.
\end{itemize}
In both cases $\operatorname{depth}_A(A/I_{\mathfrak m})\ge1$, so
Corollary~\ref{cor:multivariate-cactus}\ref{cor:multivariate-cactus:pd}
recovers the freeness of the spline module.
\end{example}

\begin{example}[A locally determined diamond]
\label{ex:local-diamond}
Over $R=k[x,y,z]$, let $G$ be the following diamond, labeled by principal
ideals, and let $D$ be its spline-shaped diagram:
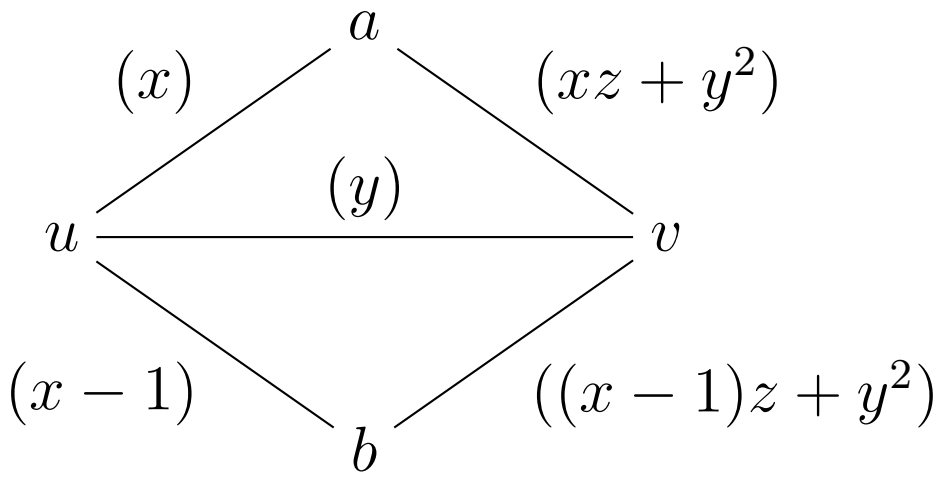
\[
\begin{tikzpicture}[every node/.style={inner sep=3pt}]
\node (u) at (-2,0) {$u$};
\node (v) at (2,0) {$v$};
\node (a) at (0,1.4) {$a$};
\node (b) at (0,-1.4) {$b$};
\draw (u)--node[above left] {$(x)$}(a);
\draw (a)--node[above right] {$(xz+y^2)$}(v);
\draw (u)--node[below left] {$(x-1)$}(b);
\draw (b)--node[below right] {$((x-1)z+y^2)$}(v);
\draw (u)--node[above] {$(y)$}(v);
\end{tikzpicture}
\]
The two triangles share the edge $uv$, so $G$ is not a cactus forest.
At any prime ideal $\mathfrak p$ of $R$, however, at least one of $x$ and
$x-1$ is a unit in $R_{\mathfrak p}$ because their difference is $1$, so at
least one of the edge objects on $ua$ and $ub$ is trivial. Deleting whichever
of $ua$ or $ub$ becomes trivial leaves a subgraph of a triangle with a
pendant edge, so every surviving subgraph is a cactus forest; by
Lemma~\ref{lem:spline-shaped-graph}, $D$ is locally determined by cactus
forests.

The diamond has three simple cycles: the outer four-cycle $(u,a,v,b,u)$
uses both $ua$ and $ub$ and so has cycle ideal $R$ (it never survives
locally), while the triangles $C_a=(u,a,v,u)$ and $C_b=(u,b,v,u)$ have cycle
ideals
\begin{align*}
I_{C_a}&=(x,xz+y^2,y)=(x,y),\\
I_{C_b}&=(x-1,(x-1)z+y^2,y)=(x-1,y).
\end{align*}
Theorem~\ref{thm:local-cactus}\ref{thm:local-cactus:global} therefore gives
\[
H^1(D)\cong R/(x,y)\oplus R/(x-1,y),
\]
whose two summands have disjoint supports. Modulo $x$ or $x-1$, the ring is
$k[y,z]$ in which $y$ is a nonzerodivisor, so $(x,y)$ and $(x-1,y)$ are
regular sequences in $R$ and remain regular sequences of length two after
localization at any maximal ideal containing them.
Corollary~\ref{cor:multivariate-cactus}\ref{cor:multivariate-cactus:regseq}
therefore proves that $\reduced{\mathbb S_D(D)}$ is free over $R$.

This example lies outside the shared-edge removal test
of~\cite[Definition~4.3 of the arXiv version]{altinok2024multivariate}.
That test would require the shared label $y$ to belong to the ideal
generated by the other labels of one of its triangles, whereas
\begin{align*}
y&\notin(x,xz+y^2)=(x,y^2),\\
y&\notin(x-1,(x-1)z+y^2)=(x-1,y^2).
\end{align*}
\end{example}

\begin{example}[Embedded primes and failure of the height bound]
\label{ex:embedded-prime}
In Corollary~\ref{cor:multivariate-cactus}\ref{cor:multivariate-cactus:height},
the Cohen--Macaulay hypothesis on the cycle quotients cannot be
replaced by the height bound $\height(I_{C,\mathfrak m})\le2$ alone.
Over $R=k[x,y,z]$, let $G$ be a
four-cycle with principal edge ideals $(x^2),(xy),(xz),(yz)$, and let $D$
be its spline-shaped diagram. Its cycle
ideal is
\[
I=(x^2,xy,xz,yz).
\]
Because $x^2\in I$ and $yz\in I$, while $I\subseteq(x,yz)$, we have
\[
\sqrt I=(x,yz)=(x,y)\cap(x,z).
\]
Both minimal primes $(x,y)$ and $(x,z)$ have height two, so at every
maximal ideal $\mathfrak m\supseteq I$ we have $\height(I_{\mathfrak m})=2$
and $\dim(R_{\mathfrak m}/I_{\mathfrak m})=3-2=1$.

The Cohen--Macaulay hypothesis of
Corollary~\ref{cor:multivariate-cactus}\ref{cor:multivariate-cactus:height}
requires $R_{\mathfrak m}/I_{\mathfrak m}$ to have depth equal to its
dimension~$1$ at every maximal ideal $\mathfrak m\supseteq I$. At any
maximal ideal $\mathfrak m'\supseteq I$
other than $\mathfrak m=(x,y,z)$, we have $x\in\mathfrak m'$ while at least
one of $y$ and $z$ is a unit in $R_{\mathfrak m'}$, collapsing
$I_{\mathfrak m'}$ to $(x,z)R_{\mathfrak m'}$ or $(x,y)R_{\mathfrak m'}$;
thus $R_{\mathfrak m'}/I_{\mathfrak m'}$ is Cohen--Macaulay everywhere
away from the origin.

The hypothesis breaks precisely at $\mathfrak m=(x,y,z)$. Indeed,
$x\notin I$ while
\[
x\cdot x=x^2\in I,\qquad
y\cdot x=xy\in I,\qquad
z\cdot x=xz\in I,
\]
so the annihilator of the nonzero class $x+I\in R/I$ is a proper ideal
containing $\mathfrak m$, and hence equals $\mathfrak m$. Because
$\mathfrak m$ has height three and strictly contains the minimal primes of
$I$, it is an embedded associated prime of $R/I$. No element outside
$\mathfrak m$ kills $x+I$, so its image in $A/I_{\mathfrak m}$ (for
$A=R_{\mathfrak m}$) remains nonzero and is annihilated by the entire
maximal ideal $\mathfrak m A$; consequently,
\[
\operatorname{depth}_A(A/I_{\mathfrak m})=0<1=\dim(A/I_{\mathfrak m}),
\]
and $A/I_{\mathfrak m}$ fails to be Cohen--Macaulay at $\mathfrak m$.

All four edge ideals lie in $\mathfrak m$, so every edge object remains
nontrivial there and the whole cycle contributes $A/I_{\mathfrak m}$. Since
$A$ is regular local of dimension three, Auslander--Buchsbaum and
Corollary~\ref{thm:local-cactus-pd}\ref{thm:local-cactus-pd:local}
(with $\reduced{\mathbb S_D(D)}\cong\mathbb S_D(D)$) give
\begin{align*}
\pd_A(A/I_{\mathfrak m})
 &=\operatorname{depth}A-\operatorname{depth}_A(A/I_{\mathfrak m})
   =3-0=3,\\
\pd_A \reduced{\mathbb S_D(D)}_{\mathfrak m}
 &=\max\{0,\,\pd_A(A/I_{\mathfrak m})-2\}
   =\max\{0,\,3-2\}=1.
\end{align*}
In summary, $I_{\mathfrak m'}$ has height two at every maximal ideal
$\mathfrak m'\supseteq I$, and the cycle quotient is Cohen--Macaulay at
every such maximal ideal except the origin, yet that single failure of
Cohen--Macaulayness at $\mathfrak m=(x,y,z)$ drops the depth from $1$ to
$0$, raises $\pd_A(A/I_{\mathfrak m})$ from $2$ to $3$, and prevents
$\reduced{\mathbb S_D(D)}$ from being free over $R$.
\end{example}

\section{Directions for future study}\label{sec:future-study}
We conclude with directions for future study, ordered by their distance from the spline-shaped diagrams and generalized splines studied here.
\begin{itemize}
    \item \emph{Beyond cactus forests.} Our homological criteria control depth and projective dimension through the stalks of $H^1(D)$, and under quotient coefficients Corollary~\ref{cor:common-quotient-blocks} splits $H^1(D)$ over the blocks of the underlying graph. Sections~\ref{sec:spline-shaped-quotients} and~\ref{sec:extending-generalized-splines} stop at cactus forests because single edges and simple cycles are the blocks whose cohomology we compute explicitly. Computing $H^1(D)$ for the next simplest biconnected blocks---such as theta graphs or $K_4$---and analyzing the non-surjective gluing extensions of Lemma~\ref{lem:cut-vertex} for general extending generalized splines would widen these explicit criteria considerably.
    \item \emph{Classical splines and graphic arrangements.} How does the single spline cohomology group $H^1(D)$ relate to the later terms and homology of the Billera--Schenck--Stillman chain complex~\cite{billera1988homology,schenck1997local}, and through them to classical spline dimension formulas? Similarly, how do the two-term criteria here compare with DiPasquale's clique-complex criteria for graphic arrangements~\cite{dipasquale2017generalized}?
    \item \emph{Other abelian categories.} Theorem~A holds for finite diagrams of any shape in any abelian category, yet we applied it only to sheaves of modules on a ringed space, including modules over a commutative ring. The spline site and its cohomology $H^1(D)$ remain unexplored in other abelian categories---for instance, left modules over a noncommutative ring (cf.~\cite{anderson2024generalized}) and graded or equivariant module categories, where Hilbert series and graded freeness are natural targets.
    \item \emph{Beyond abelian categories.} The Yoneda sheaves need only a locally small category, and whenever the ambient category has the required limits they are representable as sheaves valued in that category (Proposition~\ref{prop:representability}). This reaches well beyond abelian categories: for instance, rings and affine gluing (continuing Corollary~\ref{cor:spline-structure-flatness}), schemes, and operator-algebraic categories such as $C^*$-algebras, which have all small limits. Neither these non-abelian spline sheaves nor replacements for the homological machinery of Section~\ref{sec:homological-structure} have been explored.
    \item \emph{Base change and diagram morphisms.} Finally, the functoriality of the spline site awaits systematic study. The only base changes treated here are taking stalks and flat base change (Proposition~\ref{prop:localization}), and morphisms between diagrams of different shapes---such as the contractions of labeled graphs studied by Matherne, Ramos, and Tymoczko~\cite{matherne2026universality}---have not been examined. Understanding how the spline site and its sheaves pull back and push forward under both would clarify how spline cohomology behaves across diagram operations.
\end{itemize}

\section*{AI Declaration}
The author formulated the research program and its central ideas---including the spline site, the incidence completion and its extension to arbitrary small diagrams, and the identification of failed cosplines with spline sheaf cohomology---building on the scheme-theoretic gluing of~\cite{stoltz2025scheme} and the homological framework of~\cite{stoltz2025local}. AI systems (models in the Claude, Gemini, and GPT series) were used extensively throughout the project to explore ideas, probe for gaps and counterexamples, locate related literature, assist with exposition, and draft arguments from the author's sketches. In several instances, these systems contributed substantive mathematical steps, most notably sharpening depth and projective-dimension inequalities into exact formulas, working out arguments, and supplying examples and counterexamples. The author reviewed and independently verified every argument and reference---substantially revising or reformulating most proofs along the way---and takes full responsibility for the content of the paper.

\bibliographystyle{amsplain}
{\raggedright
\bibliography{references}

@misc{stoltz2025scheme,
  author        = {Stoltz, Kyle},
  title         = {A scheme-theoretic interpretation of generalized splines},
  year          = {2025},
  howpublished  = {preprint, arXiv:2509.05840v3},
  eprint        = {2509.05840v3},
  archivePrefix = {arXiv},
  primaryClass  = {math.CO},
  url           = {https://arxiv.org/abs/2509.05840v3}
}

@misc{stoltz2025local,
  author        = {Stoltz, Kyle},
  title         = {The local homological structure of generalized splines},
  year          = {2025},
  howpublished  = {preprint, arXiv:2512.07789},
  eprint        = {2512.07789},
  archivePrefix = {arXiv},
  primaryClass  = {math.AC},
  url           = {https://arxiv.org/abs/2512.07789}
}

@misc{matherne2026universality,
  author        = {Matherne, Jacob P. and Ramos, Eric and Tymoczko, Julianna},
  title         = {Universality theorems for generalized splines},
  year          = {2026},
  howpublished  = {preprint, arXiv:2605.24348},
  eprint        = {2605.24348},
  archivePrefix = {arXiv},
  primaryClass  = {math.CO},
  url           = {https://arxiv.org/abs/2605.24348}
}

@article{gilbert2016generalized,
  author  = {Gilbert, Simcha and Tymoczko, Julianna and Viel, Shira},
  title   = {Generalized splines on arbitrary graphs},
  journal = {Pacific Journal of Mathematics},
  volume  = {281},
  number  = {2},
  pages   = {333--364},
  year    = {2016},
  doi     = {10.2140/pjm.2016.281.333}
}

@article{anderson2024generalized,
  author  = {Anderson, Portia and Matherne, Jacob P. and Tymoczko, Julianna},
  title   = {Generalized splines on graphs with two labels and polynomial
             splines on cycles},
  journal = {The Electronic Journal of Combinatorics},
  volume  = {31},
  number  = {1},
  pages   = {Paper No.~1.29},
  year    = {2024},
  doi     = {10.37236/11155}
}

@article{dipasquale2017generalized,
  author    = {DiPasquale, Michael},
  title     = {Generalized splines and graphic arrangements},
  journal   = {Journal of Algebraic Combinatorics},
  volume    = {45},
  number    = {1},
  pages     = {171--189},
  year      = {2017},
  publisher = {Springer},
  doi       = {10.1007/s10801-016-0704-8},
  note      = {arXiv:1606.03091}
}

@article{altinok2024multivariate,
  author        = {Sar{\i}o{\u{g}}lan, Samet and Alt{\i}nok, Selma},
  title         = {Multivariate generalized splines and syzygies on graphs},
  journal       = {Journal of Algebra and Its Applications},
  volume        = {23},
  number        = {2},
  pages         = {2450039},
  year          = {2024},
  publisher     = {World Scientific},
  doi           = {10.1142/S0219498824500397},
  note          = {arXiv:2102.11563},
  eprint        = {2102.11563},
  archivePrefix = {arXiv},
  primaryClass  = {math.AC}
}

@misc{dilaver2025extending,
  author        = {Dilaver, G{\"o}k{\c{c}}en and Alt{\i}nok, Selma},
  title         = {Extending generalized splines over the integers},
  year          = {2025},
  howpublished  = {preprint, arXiv:2505.04342},
  eprint        = {2505.04342},
  archivePrefix = {arXiv},
  primaryClass  = {math.CO},
  url           = {https://arxiv.org/abs/2505.04342}
}

@article{dilaver2026modules,
  author  = {Dilaver, G{\"o}k{\c{c}}en and Alt{\i}nok, Selma},
  title   = {Generalized splines over {$\mathbb{Z}$}-modules on arbitrary graphs},
  journal = {Turkish Journal of Mathematics},
  volume  = {50},
  number  = {4},
  pages   = {593--612},
  year    = {2026},
  doi     = {10.55730/1300-0098.3671}
}

@article{billera1991dimension,
  author  = {Billera, Louis J. and Rose, Lauren L.},
  title   = {A dimension series for multivariate splines},
  journal = {Discrete \& Computational Geometry},
  volume  = {6},
  number  = {2},
  pages   = {107--128},
  year    = {1991}
}

@article{billera1992modules,
  author  = {Billera, Louis J. and Rose, Lauren L.},
  title   = {Modules of piecewise polynomials and their freeness},
  journal = {Mathematische Zeitschrift},
  volume  = {209},
  number  = {4},
  pages   = {485--497},
  year    = {1992},
  doi     = {10.1007/BF02570848}
}

@article{schenck1997local,
  author    = {Schenck, Hal and Stillman, Mike},
  title     = {Local cohomology of bivariate splines},
  journal   = {Journal of Pure and Applied Algebra},
  volume    = {117/118},
  pages     = {535--548},
  year      = {1997},
  publisher = {Elsevier},
  doi       = {10.1016/S0022-4049(97)00026-1}
}

@article{schenck1997family,
  author  = {Schenck, Hal and Stillman, Mike},
  title   = {A family of ideals of minimal regularity and the {H}ilbert
             series of {$C^r(\widehat\Delta)$}},
  journal = {Advances in Applied Mathematics},
  volume  = {19},
  number  = {2},
  pages   = {169--182},
  year    = {1997}
}

@article{schenck1997spectral,
  author  = {Schenck, Hal},
  title   = {A spectral sequence for splines},
  journal = {Advances in Applied Mathematics},
  volume  = {19},
  number  = {2},
  pages   = {183--199},
  year    = {1997},
  doi     = {10.1006/aama.1997.0534}
}

@article{ferrand2003conducteur,
  author    = {Ferrand, Daniel},
  title     = {Conducteur, descente et pincement},
  journal   = {Bulletin de la Soci{\'e}t{\'e} Math{\'e}matique de France},
  volume    = {131},
  number    = {4},
  pages     = {553--585},
  year      = {2003},
  doi       = {10.24033/bsmf.2455},
  url       = {https://www.numdam.org/articles/10.24033/bsmf.2455/}
}

@misc{riehlcontext,
  author       = {Riehl, Emily},
  title        = {Category Theory in Context},
  howpublished = {second edition, online at
                  \url{https://emilyriehl.github.io/files/context.pdf}},
  year         = {2026},
  note         = {version accessed 4 December 2026. First edition: Dover
                  Publications, Mineola, NY, 2016}
}

@article{grothendieck1960ega,
  author    = {Grothendieck, Alexandre},
  title     = {{\'E}l{\'e}ments de g{\'e}om{\'e}trie alg{\'e}brique. {I}. {L}e
               langage des sch{\'e}mas},
  journal   = {Publications Math{\'e}matiques de l'IH{\'E}S},
  volume    = {4},
  pages     = {5--228},
  year      = {1960},
  note      = {with the collaboration of J. Dieudonn{\'e}},
  doi       = {10.1007/BF02684778},
  url       = {https://www.numdam.org/item/PMIHES_1960__4__5_0}
}

@book{milne1980etale,
  author    = {Milne, James S.},
  title     = {{\'E}tale Cohomology},
  series    = {Princeton Mathematical Series},
  volume    = {33},
  publisher = {Princeton University Press},
  address   = {Princeton, NJ},
  year      = {1980}
}

@book{mitchell1965theory,
  author    = {Mitchell, Barry},
  title     = {Theory of Categories},
  series    = {Pure and Applied Mathematics},
  volume    = {17},
  publisher = {Academic Press},
  address   = {New York},
  year      = {1965}
}

@book{neeman2001triangulated,
  author    = {Neeman, Amnon},
  title     = {Triangulated Categories},
  series    = {Annals of Mathematics Studies},
  volume    = {148},
  publisher = {Princeton University Press},
  address   = {Princeton, NJ},
  year      = {2001}
}

@misc{stacks-project,
  author       = {The {Stacks Project Authors}},
  title        = {The {Stacks Project}},
  year         = {2026},
  howpublished = {\url{https://stacks.math.columbia.edu}},
  url          = {https://stacks.math.columbia.edu}
}

@book{grauert1984coherent,
  author    = {Grauert, Hans and Remmert, Reinhold},
  title     = {Coherent Analytic Sheaves},
  series    = {Grundlehren der mathematischen Wissenschaften},
  volume    = {265},
  publisher = {Springer-Verlag},
  address   = {Berlin},
  year      = {1984}
}

@article{quillen1976projective,
  author    = {Quillen, Daniel},
  title     = {Projective modules over polynomial rings},
  journal   = {Inventiones Mathematicae},
  volume    = {36},
  number    = {1},
  pages     = {167--171},
  year      = {1976},
  publisher = {Springer},
  doi       = {10.1007/BF01390008}
}

@article{suslin1976projective,
  author   = {Suslin, Andrei A.},
  title    = {Projective modules over polynomial rings are free},
  journal  = {Doklady Akademii Nauk SSSR},
  volume   = {229},
  number   = {5},
  pages    = {1063--1066},
  year     = {1976},
  language = {Russian},
  note     = {English translation: Soviet Math. Dokl. \textbf{17} (1976),
              1160--1164}
}

@article{billera1988homology,
  author  = {Billera, Louis J.},
  title   = {Homology of smooth splines: generic triangulations and a
             conjecture of {S}trang},
  journal = {Transactions of the American Mathematical Society},
  volume  = {310},
  number  = {1},
  pages   = {325--340},
  year    = {1988},
  doi     = {10.1090/S0002-9947-1988-0965757-9}
}

@article{rose1995invariants,
  author  = {Rose, Lauren L.},
  title   = {Combinatorial and topological invariants of modules of piecewise polynomials},
  journal = {Advances in Mathematics},
  volume  = {116},
  number  = {1},
  pages   = {34--45},
  year    = {1995},
  doi     = {10.1006/aima.1995.1063}
}

@article{rose2004graphs,
  author = {Rose, Lauren L.},
  title  = {Graphs, Syzygies, and Multivariate Splines},
  journal = {Discrete \& Computational Geometry},
  volume = {32},
  number = {4},
  pages  = {623--637},
  year   = {2004},
  doi    = {10.1007/s00454-004-1141-3}
}

@misc{dilaver2026basis,
  author        = {Dilaver, G{\"o}k{\c{c}}en and Alt{\i}nok, Selma},
  title         = {Basis criteria for extending generalized splines},
  year          = {2026},
  howpublished  = {preprint, arXiv:2602.04440},
  eprint        = {2602.04440},
  archivePrefix = {arXiv},
  primaryClass  = {math.CO},
  url           = {https://arxiv.org/abs/2602.04440}
}

@article{goresky1998equivariant,
  author  = {Goresky, Mark and Kottwitz, Robert and MacPherson, Robert},
  title   = {Equivariant cohomology, {K}oszul duality, and the localization
             theorem},
  journal = {Inventiones Mathematicae},
  volume  = {131},
  number  = {1},
  pages   = {25--83},
  year    = {1998},
  doi     = {10.1007/s002220050197}
}

@book{grothendieck1986recoltes,
  author    = {Grothendieck, Alexandre},
  title     = {R{\'e}coltes et {S}emailles: {R}{\'e}flexions et
               t{\'e}moignage sur un pass{\'e} de math{\'e}maticien},
  publisher = {Gallimard},
  address   = {Paris},
  year      = {2022},
  note      = {English translation of Part~I by Roy Lisker,
               \url{https://www.fermentmagazine.org/rands/recoltes1.html}}
}

@article{braden2001moment,
  author  = {Braden, Tom and MacPherson, Robert},
  title   = {From moment graphs to intersection cohomology},
  journal = {Mathematische Annalen},
  volume  = {321},
  number  = {3},
  pages   = {533--551},
  year    = {2001},
  doi     = {10.1007/s002080100232}
}

@article{friedman2015sheaves,
  author    = {Friedman, Joel},
  title     = {Sheaves on graphs, their homological invariants, and a proof
               of the {H}anna {N}eumann conjecture: with an appendix by
               {W}arren {D}icks},
  journal   = {Memoirs of the American Mathematical Society},
  volume    = {233},
  number    = {1100},
  pages     = {xii+106},
  year      = {2015},
  doi       = {10.1090/memo/1100}
}

@article{yuzvinsky1987cohen,
  author    = {Yuzvinsky, Sergey},
  title     = {Cohen--{M}acaulay rings of sections},
  journal   = {Advances in Mathematics},
  volume    = {63},
  number    = {2},
  pages     = {172--195},
  year      = {1987}
}

@article{brun2007cohomology,
  author    = {Brun, Morten and Bruns, Winfried and R{\"o}mer, Tim},
  title     = {Cohomology of partially ordered sets and local cohomology of section rings},
  journal   = {Advances in Mathematics},
  volume    = {208},
  number    = {1},
  pages     = {210--235},
  year      = {2007},
  doi       = {10.1016/j.aim.2006.02.005}
}

@phdthesis{shepard1985cellular,
  author = {Shepard, Allen D.},
  title  = {A Cellular Description of the Derived Category of a Stratified
            Space},
  school = {Brown University},
  year   = {1985}
}

@phdthesis{curry2014sheaves,
  author = {Curry, Justin M.},
  title  = {Sheaves, Cosheaves and Applications},
  school = {University of Pennsylvania},
  year   = {2014},
  note   = {arXiv:1303.3255}
}

@article{curry2016dualities,
  author  = {Curry, Justin M.},
  title   = {Dualities between cellular sheaves and cosheaves},
  journal = {Journal of Pure and Applied Algebra},
  volume  = {222},
  number  = {4},
  pages   = {966--993},
  year    = {2018},
  doi     = {10.1016/j.jpaa.2017.06.001},
  note    = {arXiv:1607.06942}
}
}

\end{document}